\documentclass[11pt,reqno]{amsart}

\usepackage[margin=1in]{geometry}
\usepackage{amsmath,amssymb,amsthm}
\usepackage{microtype}
\usepackage[hidelinks,pdfdisplaydoctitle=true,
  pdfauthor={P. M. Aronow, Patrick Lopatto, Enzo Marinari, and Giorgio Parisi},
  pdftitle={The local overlap law for the Edwards--Anderson model in high dimension}]{hyperref}
\usepackage{zref-clever}

\zcsetup{
  cap = true,
  abbrev = false,
}

\allowdisplaybreaks[2]
\numberwithin{equation}{section}

\newtheorem{theorem}{Theorem}[section]
\newtheorem{proposition}[theorem]{Proposition}
\newtheorem{lemma}[theorem]{Lemma}
\newtheorem{corollary}[theorem]{Corollary}

\theoremstyle{definition}
\newtheorem{remark}[theorem]{Remark}

\AddToHook{env/proposition/begin}{\zcsetup{countertype={theorem=proposition}}}
\AddToHook{env/lemma/begin}{\zcsetup{countertype={theorem=lemma}}}
\AddToHook{env/corollary/begin}{\zcsetup{countertype={theorem=corollary}}}
\AddToHook{env/remark/begin}{\zcsetup{countertype={theorem=remark}}}

\newcommand{\E}{\mathbb{E}}
\newcommand{\Pprob}{\mathbb{P}}
\newcommand{\R}{\mathbb{R}}
\newcommand{\Z}{\mathbb{Z}}
\newcommand{\N}{\mathbb{N}}
\newcommand{\T}{\mathbb{T}}
\newcommand{\one}{\mathbf{1}}

\newcommand{\A}{\mathcal{A}}
\newcommand{\M}{\mathcal{M}}
\newcommand{\PP}{\mathcal{P}}
\newcommand{\LL}{\mathcal{L}}
\newcommand{\HH}{\mathcal{H}}
\newcommand{\I}{\mathcal{I}}
\newcommand{\Ra}{\mathcal{R}}
\newcommand{\Qa}{\mathcal{Q}}
\newcommand{\Xsp}{\mathcal{X}}
\newcommand{\Ssemi}{\mathcal{S}}
\newcommand{\Tgauge}{\mathcal{T}}

\newcommand{\dd}{\mathrm{d}}
\newcommand{\e}{\mathrm{e}}
\newcommand{\eps}{\varepsilon}
\newcommand{\br}[1]{\langle #1 \rangle}
\newcommand{\Br}[1]{\big\langle #1 \big\rangle}
\newcommand{\norm}[1]{\lVert #1 \rVert}
\newcommand{\wconv}{\Longrightarrow}

\newcommand{\SK}{\mathrm{SK}}
\newcommand{\op}{\mathrm{op}}
\newcommand{\sg}{\mathrm{SG}}

\DeclareMathOperator{\law}{Law}
\DeclareMathOperator{\RPC}{RPC}
\DeclareMathOperator{\Var}{Var}
\DeclareMathOperator{\Cov}{Cov}
\DeclareMathOperator{\supp}{supp}
\DeclareMathOperator{\diam}{diam}
\DeclareMathOperator{\Tr}{Tr}
\DeclareMathOperator{\sech}{sech}
\DeclareMathOperator{\Lip}{Lip}

\begin{document}
\title[The local overlap law in high dimension]{The local overlap law for the\\
Edwards--Anderson model in high dimension}
\author[Aronow, Lopatto, Marinari, and Parisi]{P.~M. Aronow, Patrick Lopatto, Enzo Marinari, and Giorgio Parisi}
\date{}

\begin{abstract}
We consider the Edwards--Anderson spin glass with a Gaussian external field on both $\Z^d$ and the discrete torus.
We show that at every positive temperature, the overlaps in a finite subset of the sites converge as $d \to \infty$ to the Ruelle probability cascade given by the Parisi measure of the Sherrington--Kirkpatrick model, provided that the size of the subset diverges and its diameter stays bounded.
We also show that the mean squared covariance of two nearby spins converges to one third of the variance of the Parisi measure. When this variance is positive, the spin glass susceptibility grows faster than every power of $d$.
\end{abstract}

\maketitle
\setcounter{tocdepth}{1}
\tableofcontents

\section{Introduction}\label{s:intro}

We consider the Edwards--Anderson model, a canonical model of a short-range spin glass \cite{EA}.
Let $\T_L^d = (\Z / L\Z)^d$ be the $d$-dimensional discrete torus with side length $L \ge 3$ and fix an inverse temperature $\beta > 0$.
We define the Edwards--Anderson Hamiltonian with a Gaussian external field, along with its Gibbs measure on $\{-1, 1\}^{\T_L^d}$, by
\begin{equation}\label{e:ea}
  \HH(\sigma) = \frac{\beta}{\sqrt{2d}} \sum_{ x \sim y} g_{xy} \sigma_x \sigma_y + \sum_{x \in \T_L^d} H_x \sigma_x, \qquad
  G(\sigma) = Z^{-1} \exp \HH(\sigma),
\end{equation}
where the first sum is over unordered pairs $\{x, y\}$ of neighboring sites in $\T_L^d$, and $Z$ is the partition function. The couplings $g_{xy} = g_{yx}$ are independent standard Gaussian random variables, and the external fields $H_x$ are independent $\mathcal{N}(0, \gamma)$ random variables with $\gamma > 0$, independent of the couplings.

We are interested in the behavior of the Gibbs measure \eqref{e:ea} as $d \to \infty$, both on finite tori and in infinite-volume limits on $\Z^d$. In the mean-field Sherrington--Kirkpatrick (SK) model \cite{Parisi79,Parisi83,SK}, replica symmetry is broken at low temperature, and for every positive temperature and nonzero constant external field the overlaps of independent replicas are described asymptotically by the Ruelle probability cascade of the Parisi measure \cite[Theorem~1.2]{ALoverlap}. Whether short-range spin glasses in high dimension have the same replica symmetry breaking behavior has long been debated (see, e.g., \cite{NRS}).
In \cite{NS96,NS}, Newman and Stein considered the Edwards--Anderson model at zero external field and argued that this behavior cannot occur in any dimension. In \cite{NS}, they also predicted that in this case, the overlap in a \emph{window}, meaning a subset of the spins, concentrates on at most two values when the window is large but much smaller than the full system.
Marinari, Parisi, Ricci-Tersenghi, and Ruiz-Lorenzo \cite{MPRR} computed window overlaps numerically in three dimensions, also at zero external field, and found the behavior predicted by replica symmetry breaking.

For a nonzero external field, even the existence of a spin glass phase is disputed. Replica symmetry breaking theory predicts that there is one in high dimension at low temperature and weak field, as in the SK model \cite{AT}, and the droplet picture \cite{BM87,FH86,FH88} predicts that there is none in any dimension. In this paper, we study the overlaps of windows in this setting as $d \to \infty$, at every positive temperature and for Gaussian external fields of every positive variance. We ask whether the overlap of a window that occupies a vanishing fraction of the volume has the Parisi distribution, and over what distances the overlaps of distinct windows agree.

Our results concern finitely many deterministic windows whose sizes grow to infinity while the Euclidean diameter of their union remains bounded as $d \to \infty$. Such windows exist, since for every $m \ge 1$, the ball of radius $\sqrt{m}$ in $\Z^d$ contains at least $\binom{d}{m}$ sites, which can be seen by counting the number of ways to distribute $m$ $1$'s among $d$ coordinates. We show in \zcref{t:windows,t:infinite} that the overlap arrays of the windows converge jointly to identical copies of a single random array, distributed as the Ruelle probability cascade of the Parisi measure. In particular, if replica symmetry is broken in the corresponding SK model, then it is also broken locally in the Edwards--Anderson model in high dimension.

\subsection{Notation}
For each $d \ge 1$, we extend the disorder and the Gibbs measure $G$ periodically from $\T_L^d$ to $\Z^d$, and let $L \to \infty$. A subsequential weak limit of their joint law is called a \emph{periodic limit} on $\Z^d$. Such limits exist by compactness. A periodic limit is the joint law of the disorder on $\Z^d$ and a random probability measure $\Gamma = \Gamma_d$ on $\{-1, 1\}^{\Z^d}$, which we call its Gibbs measure, since by \zcref{l:periodic} below it is almost surely a Gibbs measure for the limiting disorder. The conditional law of $\Gamma$ given the disorder is the corresponding periodic metastate (see \cite{AW,NSMeta,NS}).

We draw independent replicas $\sigma^1, \sigma^2, \dots$ from the same realization of $\Gamma$, or from $G$ for fixed disorder on the torus. Expectation with respect to the Gibbs measure is denoted by $\br{\cdot}$, expectation over the disorder (and, in infinite volume, over the choice of $\Gamma$ given the disorder) by $\E$, and the joint expectation over disorder and replicas by $\E \br{\cdot}$. We write $\Pprob$ and $\Var$ for the probability and variance corresponding to $\E$. Throughout, we set $\N = \{1, 2, \dots\}$. Let $|x - y|_2$ denote the Euclidean norm of $x - y$ for $x, y \in \Z^d$, and of a shortest integer representative of $x - y$ for $x, y \in \T_L^d$. The diameter $\diam(A)$ of a finite set $A$ in either lattice is defined as the maximum of $|x - y|_2$ over $x, y \in A$. For a nonempty finite window $A$ in either lattice and replica indices $a, b \in \N$, we set
\begin{equation}\label{e:windows}
  u_x^{ab} = \sigma_x^a \sigma_x^b, \qquad
  W_A^{ab} = \frac{1}{|A|} \sum_{x \in A} u_x^{ab}, \qquad
  R_x^{ab} = \frac{1}{2d} \sum_{y \sim x} u_y^{ab},
\end{equation}
and we call $W_A^{ab}$ and $R_x^{ab}$ the window overlap of $A$ and the neighborhood overlap at $x$, and $W_A = (W_A^{ab})_{a, b \in \N}$ and $R_x = (R_x^{ab})_{a, b \in \N}$ the corresponding overlap arrays. Weak convergence of bounded arrays, written $\wconv$, refers to convergence in distribution in the product topology.
We say that $X_{d, \alpha} \wconv X$ uniformly over $\alpha \in I_d$ if, for every bounded continuous function $F$ of finitely many entries, the expectation of $F(X_{d, \alpha})$ converges to that of $F(X)$ as $d \to \infty$, uniformly over $\alpha \in I_d$.

Set $t = \beta^2$. Let $\mu = \mu_{t, \gamma}$ be the Parisi measure of the SK model on $N$ spins with bond variance $t / N$ and centered Gaussian external field of variance $\gamma$ (see \eqref{e:sk} below), which is the unique minimizer of the Parisi functional of this model \cite{AC}. Given a probability measure $\zeta$ on $[0, 1]$, we define its moments $m_j(\zeta)$ for all integers $j \ge 1$, and the moments and variance of $\mu$, by
\begin{equation}\label{e:moments_def}
  m_j(\zeta) = \int q^j \, \zeta(\dd q), \qquad m_j = m_j(\mu), \qquad v = m_2 - m_1^2.
\end{equation}
Let $\RPC(\zeta)$ denote the law of the overlap array of a Ruelle probability cascade in which the overlap of two replicas has distribution $\zeta$, with the diagonal entries of the array set equal to $1$. Such an array $R$ is ultrametric, meaning that $R^{12} \ge \min(R^{13}, R^{23})$ almost surely. If $v > 0$, then the overlap of two replicas under $\RPC(\mu)$ is random, and we say that replica symmetry is broken. We recall the Parisi functional, the uniqueness of the minimizer, and the definition of $\RPC(\zeta)$ in \zcref{s:cascade}.

\subsection{Main results}\label{s:main_results}

In the following theorems, all windows use the same replicas $\sigma^1, \sigma^2, \dots$, and laws of overlap arrays are taken under the joint expectation $\E \br{\cdot}$. We assume that $\gamma > 0$, since when $\gamma = 0$ the Gibbs measure is invariant under a global spin flip and the law of $W_A^{12}$ is symmetric, but $\mu$ is supported on $[0, 1]$.\footnote{We do not consider constant external fields, since the concavity argument in \zcref{s:gauge} requires a symmetric law for the field, and the proof of the local Ghirlanda--Guerra identities in \zcref{s:identities} requires a Gaussian law.}

\begin{theorem}\label{t:windows}
Fix $t, \gamma > 0$ and an integer $k \ge 1$. For each $d \ge 1$, choose a side length $L \ge 3$ and nonempty deterministic windows $A_1, \dots, A_k \subset \T_L^d$, which may depend on $d$ in an arbitrary way. Suppose that
\begin{equation}\label{e:window_hyp}
  \lim_{d \to \infty} \min_{1 \le \ell \le k} |A_\ell| = \infty \qquad \text{and} \qquad
  \sup_{d \ge 1} \diam\Bigl( \bigcup_{\ell = 1}^k A_\ell \Bigr) < \infty.
\end{equation}
Then as $d \to \infty$,
\begin{equation}\label{e:joint}
  (W_{A_1}, \dots, W_{A_k}) \wconv (\Ra, \dots, \Ra), \qquad \law(\Ra) = \RPC(\mu).
\end{equation}
In particular, $R_x \wconv \Ra$ uniformly over $L \ge 3$ and $x \in \T_L^d$.
\end{theorem}

\begin{theorem}\label{t:infinite}
Fix $t, \gamma > 0$ and an integer $k \ge 1$.
For each $d \ge 1$, take a periodic limit on $\Z^d$, and let $A_1, \dots, A_k \subset \Z^d$ be nonempty deterministic finite windows such that \eqref{e:window_hyp} holds.
Then \eqref{e:joint} holds as $d \to \infty$. In particular, $R_x \wconv \Ra$ uniformly over periodic limits and $x \in \Z^d$.
\end{theorem}

To describe the behavior of the overlap distribution for a single realization of the Gibbs measure, we introduce the following random probability measures. For a window $A$, the \emph{conditional overlap distribution} $\nu_A$ of $A$ is the random probability measure on $[-1, 1]$ defined as the conditional law of the overlap $W_A^{12}$ given the Gibbs measure. We have $\nu_A = G^{\otimes 2}(W_A^{12} \in \cdot)$ on $\T_L^d$, and $\nu_A = \Gamma^{\otimes 2}(W_A^{12} \in \cdot)$ in a periodic limit on $\Z^d$. We let $\Qa_\mu$ be a random probability measure on $[-1, 1]$ such that
\begin{equation}\label{e:qmu}
  \E\biggl[ \prod_{j = 1}^r \Qa_\mu(f_j) \biggr] = \E\biggl[ \prod_{j = 1}^r f_j\bigl( \Ra^{2j - 1, 2j} \bigr) \biggr], \qquad \Qa_\mu(f) = \int f \, \dd \Qa_\mu,
\end{equation}
for all integers $r \ge 1$ and all bounded Borel functions $f_1, \dots, f_r$ on $[-1, 1]$, where $\Ra$ has law $\RPC(\mu)$. Since the overlaps of disjoint pairs of replicas are conditionally independent given the Gibbs measure, the identity \eqref{e:qmu} holds with $\nu_A$ and $W_A$ in place of $\Qa_\mu$ and $\Ra$, and with $\E \br{\cdot}$ on the right side. Taking $r = 1$, we see that $\E \Qa_\mu = \mu$. The existence of $\Qa_\mu$ follows from de Finetti's theorem, applied to the exchangeable sequence $(\Ra^{2j - 1, 2j})_{j \ge 1}$, and \eqref{e:qmu} determines its law (see the proof of \zcref{c:quenched}).

For a continuous function $f \colon [-1, 1] \to \R$, let $\Var_\mu(f)$ denote its variance with respect to $\mu$.

\begin{corollary}\label{c:quenched}
Fix $t, \gamma > 0$ and an integer $k \ge 1$. Let $A_1, \dots, A_k$ be deterministic windows satisfying \eqref{e:window_hyp}, either in tori $\T_L^d$ as in \zcref{t:windows} or in periodic limits on $\Z^d$ as in \zcref{t:infinite}. Then, as $d \to \infty$, the conditional overlap distributions $\nu_{A_1}, \dots, \nu_{A_k}$ converge jointly in distribution, as random probability measures with the weak topology, to $(\Qa_\mu, \dots, \Qa_\mu)$. Moreover,
\begin{equation}\label{e:support}
  \supp \Qa_\mu = \supp \mu \qquad \text{almost surely.}
\end{equation}
If $A$ is one of the windows and $f \colon [-1, 1] \to \R$ is continuous, then setting $X = f(W_A^{12})$, we have
\begin{equation}\label{e:split}
  \lim_{d \to \infty} \Var\bigl(\br{X}\bigr) = \frac{1}{3} \Var_\mu(f) \qquad \text{and} \qquad
  \lim_{d \to \infty} \E\bigl[\br{X^2} - \br{X}^2\bigr] = \frac{2}{3} \Var_\mu(f).
\end{equation}
\end{corollary}

\begin{corollary}\label{c:bands}
Fix $t, \gamma > 0$, and let $A$ be one of the windows of \zcref{c:quenched}. Let $n \ge 1$ be an integer, let $I_1, \dots, I_n$ be open intervals such that $\mu(I_j) > 0$ for all $1 \le j \le n$, and let $\eps > 0$. Then there exists $c > 0$, depending only on $t$, $\gamma$, $\eps$, and the intervals, such that
\begin{equation}\label{e:bands}
  \Pprob\Bigl( \min_{1 \le j \le n} \nu_A(I_j) > c \Bigr) \ge 1 - \eps
\end{equation}
for all sufficiently large $d$ (depending only on $t$, $\gamma$, $\eps$, the intervals, the sequence of windows, and the corresponding sequence of tori or periodic limits).
\end{corollary}

When $v > 0$, \zcref{c:bands}, applied to two intervals at a positive distance apart, shows that the overlap of the window does not concentrate under a typical realization of the Gibbs measure.

Our third main result determines the limiting second moments of the two-point spin correlation and the spin covariance at bounded Euclidean distance. Further, it shows that the spin glass susceptibility grows faster than every power of $d$ when $v > 0$. Write
\begin{equation}\label{e:chi}
  c_{xy} = \br{\sigma_x \sigma_y} - \br{\sigma_x} \br{\sigma_y}, \qquad
  \chi_{\sg}(d, L) = \sum_{z \in \T_L^d} \E[c_{0z}^2]
\end{equation}
for the spin covariance (in finite or infinite volume) and the spin glass susceptibility on $\T_L^d$. In infinite volume, we write $c_{xy}(\Gamma)$ to indicate the Gibbs measure $\Gamma$ of the periodic limit.

\begin{theorem}\label{t:spins}
Fix $t, \gamma > 0$ and $\rho \ge 1$. Uniformly over all periodic limits on $\Z^d$, all tori with $L \ge 3$, and all pairs of distinct sites $x, y$ with $|x - y|_2 \le \rho$,
\begin{equation}\label{e:pairs}
  \lim_{d \to \infty} \E\bigl[\br{\sigma_x \sigma_y}^2\bigr] = m_2 \qquad \text{and} \qquad
  \lim_{d \to \infty} \E[c_{xy}^2] = \frac{v}{3}.
\end{equation}
If $v > 0$, then for every $p > 0$,
\begin{equation}\label{e:infchi}
  \lim_{d \to \infty} \inf_{L \ge 3} \frac{\chi_{\sg}(d, L)}{d^p} = \infty \qquad \text{and} \qquad
  \lim_{d \to \infty} \inf_{\Gamma} \frac{1}{d^p} \sum_{z \in \Z^d} \E\bigl[c_{0z}(\Gamma)^2\bigr] = \infty,
\end{equation}
where the second infimum ranges over the Gibbs measures $\Gamma$ of all periodic limits on $\Z^d$.
\end{theorem}

For the SK model with a centered Gaussian external field, Chen \cite{ChenAT} proved that replica symmetry breaking occurs if and only if the de Almeida--Thouless instability condition \cite{AT} holds, which in our normalization is \eqref{e:at} below. Let $Z_0 \sim \mathcal{N}(0, 1)$, and given $t, \gamma > 0$, let $q = q(t, \gamma)$ be the unique solution in $(0, 1)$ of
\begin{equation}\label{e:q}
  q = \E\bigl[\tanh^2\bigl( \sqrt{\gamma + t q}\, Z_0 \bigr)\bigr].
\end{equation}
Combined with our theorems, Chen's result gives the following dichotomy.

\begin{corollary}\label{c:at}
Fix $t, \gamma > 0$. If
\begin{equation}\label{e:at}
  t \, \E\bigl[\sech^4\bigl( \sqrt{\gamma + t q}\, Z_0 \bigr)\bigr] > 1,
\end{equation}
then $v > 0$. In particular, both limits in \eqref{e:split} for $f(x) = x$ are strictly positive for every window $A$ to which \zcref{c:quenched} applies.

If the left side of \eqref{e:at} is at most $1$, then $\mu = \delta_q$, the window overlaps $W_A^{12}$ in \zcref{t:windows,t:infinite} converge to $q$ in $L^2$, and the global overlap $W_{\T_L^d}^{12}$ on $\T_L^d$ converges to $q$ in $L^2$ uniformly over all $L \ge 3$.
\end{corollary}

For every $\gamma > 0$, the condition \eqref{e:at} holds when $t$ is sufficiently large, since $q \le 1$ and $t \, \E[\sech^4(\sqrt{\gamma + t}\, Z_0)]$ is of order $\sqrt{t}$ as $t \to \infty$.

\begin{remark}\label{r:extension}
The restrictions to bounded Euclidean diameter in \eqref{e:window_hyp} and to bounded Euclidean distance in \eqref{e:pairs} are not essential. They come from our estimate for the difference of the neighborhood overlaps at two adjacent sites, which we prove in \zcref{s:torus} without a rate of convergence. Our proof applies on some scale $\rho_d \to \infty$ but gives no information about its rate of growth. With substantially more work, our method gives a quantitative estimate, and with it the conclusions of \zcref{t:infinite,t:windows,c:quenched} for windows whose union has graph diameter at most $\exp(a (\log d)^{21/20})$, and the limits \eqref{e:pairs} for pairs of sites at graph distance at most $\exp(a (\log d)^{21/20})$, for every $a > 0$. This scale grows faster than every power of $d$. In particular, the global overlap array $W_{\T_L^d}$ then converges in distribution to $\RPC(\mu)$ as $d \to \infty$, uniformly over $3 \le L \le \exp(a (\log d)^{21/20})$. The exponent $21/20$ was chosen for convenience, and we did not attempt to optimize it. For the sake of brevity, we do not provide details of this extension here; we have instead opted to include a Lean formalization (see \zcref{s:suppmaterial} below).
\end{remark}

\begin{remark}\label{r:physics}
In the regime \eqref{e:at}, our results establish replica symmetry breaking locally for every periodic limit on $\Z^d$ as $d \to \infty$. By \zcref{c:bands}, the limiting overlap distribution reflects fluctuations of the overlap under a typical realization of $\Gamma$ and not only an average over Gibbs measures. Moreover, the overlaps of distinct windows agree asymptotically at bounded Euclidean distance, and at graph distance up to $\exp(a (\log d)^{21/20})$ for every $a > 0$ by the extension in \zcref{r:extension}, which is proved in our Lean formalization.

In contrast, the droplet picture \cite{BM87,FH86,FH88} predicts that an external field destroys the spin glass phase and leaves a unique pure state with a finite correlation length. Our results show that in the regime \eqref{e:at}, the expected squared spin covariances do not vanish at bounded Euclidean distance as $d \to \infty$. By the same extension, if the correlation length is finite, it must grow faster than $\exp(a (\log d)^{21/20})$ in graph distance for every $a > 0$.

Because our control extends up to a $d$-dependent scale, and not to $|x - y|_2 \to \infty$ at fixed $d$, our results are consistent with both global replica symmetry breaking and a unique pure state whose correlation length is finite for each $d$ but diverges rapidly as $d \to \infty$. Newman and Stein \cite{NS96,NSMeta} showed that at fixed $d$, the distribution of the global overlap averaged over the metastate does not depend on the disorder. Global replica symmetry breaking therefore requires a nontrivial metastate (see \cite{NRS}), while a unique pure state corresponds to a trivial one. Determining which picture holds remains open.
\end{remark}

\subsection{Related work}\label{s:related}

Georges, M\'ezard, and Yedidia \cite{GMY} studied the Edwards--Anderson model in high dimension by expanding the free energy in powers of $1/d$, with the SK model as the leading order. At high temperature, when $0 < t < \log 2$ with a constant field, Hachem established in \cite[Corollary~3 and Lemma~8]{Hachem} both the replica-symmetric formula for the free energy and local overlap concentration for a class of models that includes the nearest-neighbor Edwards--Anderson model on the torus. In \cite{ALhigh}, it was proved that at all positive temperatures and constant external field strengths, the free energy of the Edwards--Anderson model converges as $d \to \infty$ to the SK Parisi formula, uniformly over $L \ge 3$. At zero external field, a quantitative rate of convergence was recently obtained in \cite{MMP}, and an analogue of \zcref{t:windows} was shown in \cite[Theorem~1.1]{Goel}.

Parisi \cite{Parisi96} and Marinari, Parisi, Ricci-Tersenghi, Ruiz-Lorenzo, and Zuliani \cite{MPRRZ} predicted, using replica symmetry breaking theory, that in finite-dimensional spin glasses the disorder-averaged distribution of the overlap in a large window agrees with that of the global overlap. In fixed dimension, Arguin and Damron \cite{ArgDam} studied bond overlaps in large windows of the infinite system, and proved that they are stochastically stable at every positive temperature. Arguin, Newman, and Stein \cite{ANS} argued that if the infinite-volume Gibbs measures are mixtures of infinitely many pure states, then the weights of these states are described by a Ruelle probability cascade.

Rigorous results identifying the law of a window overlap have previously been obtained in the Kac limit, where one first takes the thermodynamic limit at fixed dimension and then lets the interaction range tend to infinity, keeping the energy variance per spin bounded. 
Franz and Toninelli \cite[Theorem~2]{FT} added generic perturbation terms to the Hamiltonian and showed that the law of a window overlap on the scale of the interaction range converges to that of the global overlap in the corresponding mean-field model. In our model, the interaction range remains equal to $1$ and the degree grows with the dimension $d$. In contrast to \cite{FT}, we identify the joint law of arbitrarily many replicas, and we do not add perturbation terms to the Hamiltonian.

In the mean-field SK model, the Parisi formula for the free energy was proved by Talagrand \cite{Talagrand}, following work of Guerra \cite{Guerra}. The overlap array is characterized in terms of the Parisi measure by means of the Ghirlanda--Guerra identities \cite{GG}, Panchenko's ultrametricity theorem \cite{PanUltra}, and the uniqueness of an ultrametric array satisfying these identities given its two-replica law \cite{BR,PanIntro} (see \zcref{t:classification}). More recently, the global overlap array for mixed even $p$-spin models was identified in \cite{ALoverlap} through a one-spin cavity reweighting argument.

For the Gaussian Edwards--Anderson model in zero field, the \emph{link overlap} is the average of $u_x^{ab} u_y^{ab}$ over nearest-neighbor bonds $\{x, y\}$. In fixed dimension, Contucci and Giardin\`a \cite{CG} proved the case $f(q) = q$ of the Ghirlanda--Guerra identities \eqref{e:gg} for this overlap by averaging over intervals of $\beta^2$. Chatterjee \cite[Theorem~1.2]{Chatterjee} obtained the same identities without averaging for every $\beta > 0$ at which the limiting free energy is differentiable. He also proved them for the global overlap of the SK model with a Gaussian external field, when the field strength is nonzero and the limiting free energy is differentiable in it \cite[Theorem~1.1]{Chatterjee}. The characterization of the overlap array in \zcref{t:classification} requires \eqref{e:gg} for all bounded measurable functions $f$. Contucci, Mingione, and Starr \cite[Theorem~3.1 and Section~5]{CMS} proved these identities for the link overlap, and deduced ultrametricity, after adding generic perturbation terms to the Hamiltonian. We prove them in the limit for the local overlaps, without perturbation terms.

In our proof, we condition the Gaussian disorder on one or two replicas, and its conditional law is then strongly log-concave (see \zcref{s:strategy}). Conditioning on one replica in this way was used at zero external field in \cite{ALquant,MMP}, where the conditioning is removed using the invariance of the model under spin flips. A constant external field breaks this invariance, and for multi-species models with such fields, permutations of the spins are used instead in \cite{BoMo}. Since the external field in our model is random with a symmetric law, we can again use spin flips.

Lastly, the variance decomposition \eqref{e:split} was predicted in the mean-field setting by M\'ezard, Parisi, Sourlas, Toulouse, and Virasoro \cite{MPSTV}, and studied further in \cite{ALoverlap,GG,GuerraOverlap}.

\subsection{Proof strategy}\label{s:strategy}

Our main theorems rest on two facts about the torus $\T_L^d$, which we prove uniformly over $L \ge 3$ so that we can pass directly to periodic limits on $\Z^d$. First, the neighborhood overlap array $R_x$ at a single site converges in distribution to $\RPC(\mu)$ as $d \to \infty$. Second, if $U$ is a bounded function of finitely many replicas, then exchanging the spins at two adjacent sites in all of the  replicas changes $\E\br{U}$ by an  $o(1)$ error. The justification of the first fact takes up most of the paper. We prove it by a cavity argument whose two main inputs are (i) the concavity of the free energy as a function of the variances of the couplings, and (ii) a version of the Ghirlanda--Guerra identities for local overlaps. We discuss the second fact at the end of this subsection, and we use it there to reduce the overlaps of windows to $R_x$ at a single site.

\subsubsection*{Variance profiles}

The cavity method of M\'ezard, Parisi, and Virasoro \cite{MPV}, in the rigorous form given by Aizenman, Sims, and Starr \cite{ASS}, tracks how the free energy of a mean-field spin glass changes when a new spin is added. Since a lattice has no natural place for an additional vertex, we remove vertices instead. This leads to models that are no longer defined on a lattice, so we work in the following more general setting.

Let $V$ be a finite vertex set of size $N$. We define a variance profile on $V$ to be a symmetric matrix $K = (K_{ij})_{i, j \in V}$ with nonnegative entries and zero diagonal. In the corresponding spin glass model, the coupling $J_{ij} = \sqrt{t K_{ij}}\, g_{ij}$ between $i$ and $j$ has variance $t K_{ij}$, and the external fields are as before. We denote its partition function by $Z_K$ and its free energy per vertex by $p_K(t, \gamma) = N^{-1} \E \log Z_K$. The local overlap array $R_i$ at a vertex $i$ has entries $R_i^{ab} = \sum_{j \ne i} K_{ij} \sigma_j^a \sigma_j^b$. Taking $K_{xy} = (2d)^{-1} \one_{\{x \sim y\}}$ on $\T_L^d$ recovers the Edwards--Anderson model, for which the local overlap array at $x$ is the neighborhood overlap array $R_x$.

In \zcref{t:matrix}, we consider variance profiles whose row sums $r_i = \sum_j K_{ij}$ are uniformly bounded. We assume that the averages of $(r_i - 1)^2$ and $\sum_j K_{ij}^2$ over $i \in V$ tend to zero as $N \to \infty$, so that a typical row of $K$ consists of many small entries whose sum is close to $1$. Let $P(t, \gamma)$ be the minimum of the Parisi functional $\PP_{t, \gamma}$ of the SK model, which we recall in \zcref{s:cascade}. Under these assumptions, we show that $p_K(t, \gamma)$ converges to $P(t, \gamma)$, and that the local overlap array converges to $\RPC(\mu)$ at a typical vertex, meaning at all but $o(N)$ vertices. Note that the Edwards--Anderson model on $\T_L^d$ satisfies the assumptions as $d \to \infty$, since $r_x = 1$ and $\sum_y K_{xy}^2 = 1 / (2d)$ for all sites $x$. By symmetry, the convergence of $R_x$ then holds at every site $x$, uniformly over $L \ge 3$.

\subsubsection*{The cavity argument}

Our main idea is to compare an upper bound and a lower bound on $p_K(t, \gamma)$. The upper bound $p_K(t, \gamma) \le P(t, \gamma) + o(1)$ is proved by a comparison with the SK model. For the lower bound, we use the cavity argument, which bounds $p_K(t, \gamma)$ from below by an expression in the local overlaps that is itself at least $P(t, \gamma) - o(1)$. It follows that this expression must converge to $P(t, \gamma)$. This is only possible if the local overlap array at a typical vertex converges to $\RPC(\mu)$.

In the cavity argument, we remove the vertices of $V$ one at a time, in a uniformly random order. Consider the removal of a vertex $i$ from a profile $K$. The neighbors of $i$ lose bonds, and we add the missing variance to the bonds between them. This gives the variance profile $K^{[i]}$ on $V \setminus \{i\}$ with entries
\[
  K^{[i]}_{jk} = K_{jk} + K_{ij} K_{ik}, \qquad j \ne k,
\]
whose row sums are close to those of $K$ if $r_i$ is close to $1$ and the entries $K_{ij}$ are small.

Let $Z_K^{(i)}$ and $\br{\cdot}^{(i)}$ be the partition function and the expectation in the cavity system, where $i$ is deleted and no variance is added. We will show below that $\E \log Z$ is a concave function of the bond variances. Therefore, passing from the cavity system to $K^{[i]}$ increases $\E \log Z$ by at most the first-order term in the added variances, which gives the one-step bound
\[
  \E \log Z_K - \E \log Z_{K^{[i]}}
  \ge \E \log \frac{Z_K}{Z_K^{(i)}} - \frac{t}{4} \Bigl( r_i^2 - \E\Br{(R_i^{12})^2}^{(i)} \Bigr),
\]
where the last term comes from this first-order term (see \zcref{l:onestep}). As we will see in \zcref{l:cavity_step}, the right side depends only on the law of $R_i$ in the cavity system. When this law is $\RPC(\zeta)$ for some probability measure $\zeta$ on $[0, 1]$, the right side is equal to the Parisi functional $\PP_{t, \gamma}(\zeta)$ by the definition \eqref{e:parisi}, and is therefore at least $P(t, \gamma)$. This is the reason for our choice of $K^{[i]}$.

By the local Ghirlanda--Guerra identities discussed below, the law of $R_i$ at a typical vertex $i$ is close to $\RPC(\zeta)$ for some $\zeta$ (which may depend on $i$), both in the full system and when $i$ is deleted. By the one-step bound, passing from $K$ to $K^{[i]}$ then decreases $\E \log Z$ by at least $\PP_{t, \gamma}(\zeta) - o(1)$. Summing over all $N$ removals and dividing by $N$, we find that $p_K(t, \gamma)$ is at least the average of $\PP_{t, \gamma}(\zeta)$ over the removals, up to an error of $o(1)$. Each term in this average is at least $P(t, \gamma)$, which gives the lower bound on $p_K(t, \gamma)$. On the other hand, the upper bound on $p_K(t, \gamma)$ mentioned above shows that the average is at most $P(t, \gamma) + o(1)$. Therefore, $\PP_{t, \gamma}(\zeta)$ is close to its minimum $P(t, \gamma)$ for most removals. Since the minimizer $\mu$ is unique \cite{AC}, we conclude that $\zeta$ is close to $\mu$ for these removals.

For this argument, we need the profiles that remain after many removals to satisfy the assumptions of \zcref{t:matrix}. This is typically the case until only a small fraction of the vertices is left, since each removal increases the sum of the squares of the entries only slightly on average. We also need to return to $K$ itself, since we have only identified $\zeta$ for most of these profiles. To do this, we choose such a profile $K'$ that is obtained from $K$ by removing $o(N)$ vertices, and we show that the law of $R_i^{12}$ at a typical vertex, which determines $\zeta$, is nearly the same for $K$ and $K'$.

\subsubsection*{Concavity in the bond variances}

We require the joint concavity of $\E \log Z$ in the bond variances, which we use for the one-step bound, the upper bound on $p_K(t, \gamma)$, and the comparison of adjacent sites below. To prove it, let the bond variances move along a segment, parametrized by $\theta \in [0, 1]$, and let $\Phi(\theta)$ be the corresponding value of $\E \log Z$. Let $\omega = (g, H / \sqrt{\gamma})$ be the standardized disorder, and write $\HH_\omega$ and $Z(\omega)$ for the corresponding Hamiltonian and partition function. At each spin configuration, the derivative of $\HH_\omega$ in $\theta$ is a linear function of $\omega$, and we let $X_-$ be half the difference between its values at two replicas $\sigma^1$ and $\sigma^2$. Gaussian integration by parts and symmetry give
\begin{equation}\label{e:Phi2}
  -\Phi''(\theta) = 2 \E\Br{ \norm{\nabla_\omega X_-}_2^2 - \Var(X_- \mid \sigma^1, \sigma^2) }.
\end{equation}
If $\omega$ were still a standard Gaussian vector after conditioning on $\sigma^1$ and $\sigma^2$, then the right side would be zero. Instead, conditioning on replicas makes the law of $\omega$ more log-concave, which implies that the right side is nonnegative. For a single replica, this can be seen from the conditional density. Since $\sigma^1$ is equal to $\tau$ with probability $\exp(\HH_\omega(\tau) - \log Z(\omega))$ given $\omega$, the density of $\omega$ given $\sigma^1 = \tau$ is proportional to
\[
  \exp\Bigl( -\frac{\norm{\omega}_2^2}{2} + \HH_\omega(\tau) - \log Z(\omega) \Bigr),
\]
where $\HH_\omega(\tau)$ is linear in $\omega$ and $\log Z(\omega)$ is convex. This law is strongly log-concave with parameter $1$. The same is true given two replicas, and the Brascamp--Lieb variance inequality \cite[Theorem~4.1]{BL} shows that the conditional variance of $X_-$ is at most $\norm{\nabla_\omega X_-}_2^2$. It follows that $-\Phi''(\theta) \ge 0$, and hence $\Phi$ is concave.

In the SK model, the upper bound on the free energy is proved by Guerra's interpolation \cite{Guerra}, which requires the covariance of the Hamiltonian to be a function of the global overlap. This is not the case for a sparse variance profile, and we instead let $\bar K$ be the average of $K$ over all $N!$ permutations of $V$. By concavity and symmetry, we have $p_K(t, \gamma) \le p_{\bar K}(t, \gamma)$. The off-diagonal entries of $\bar K$ are all equal and its row sums tend to $1$, as in the SK model, and Guerra's bound gives $p_{\bar K}(t, \gamma) \le P(t, \gamma) + o(1)$.

\subsubsection*{Local Ghirlanda--Guerra identities}

We now turn to the second input, which is that the local overlap array at a typical vertex $i$ asymptotically satisfies the Ghirlanda--Guerra identities. We show that for all $n \ge 2$ and all continuous functions $F$ and $f$,
\[
  n \E\br{F(R_i) f(R_i^{1, n + 1})}
  = \E\br{F(R_i)} \, \E\br{f(R_i^{12})}
  + \sum_{a = 2}^n \E\br{F(R_i) f(R_i^{1a})} + o(1),
\]
where $F(R_i)$ depends only on the overlaps of the first $n$ replicas. In the limit, the conditional law of $R_i^{1, n + 1}$ given the overlaps of the first $n$ replicas is the average of the law of $R_i^{12}$ and the point masses at $R_i^{12}, \dots, R_i^{1n}$. By Panchenko's ultrametricity theorem \cite{PanUltra}, an array that satisfies these identities is ultrametric, and its law is then determined by the law of a single overlap (see \zcref{t:classification}). The identities therefore imply that the law of $R_i$ is close to $\RPC(\zeta)$ for some $\zeta$, as claimed above.

In mean-field models, the Ghirlanda--Guerra identities are usually proved for the global overlap by adding small multi-spin perturbations to the Hamiltonian and averaging over their strengths. We prove them instead for the local overlap array at a typical vertex, without perturbations. To explain our approach, we begin with the case $f(q) = q$. By symmetry, the conditional law of the average $\sum_{j \ne i} K_{ij} H_j \sigma_j^1$ given $\sigma^1$ does not depend on $\sigma^1$, and by the Brascamp--Lieb inequality, its variance is at most $\gamma \sum_j K_{ij}^2$. At a typical vertex, this average is therefore close to a constant and asymptotically uncorrelated with $F(R_i)$. On the other hand, for fixed replicas, its covariance with the Hamiltonian at $\sigma^a$ is $\gamma R_i^{1a}$, and Gaussian integration by parts gives
\[
  \E\Bigl\langle F(R_i) \sum_{j \ne i} K_{ij} H_j \sigma_j^1 \Bigr\rangle
  = \gamma \Bigl( \sum_{a = 1}^n \E\br{F(R_i) R_i^{1a}} - n \E\br{F(R_i) R_i^{1, n + 1}} \Bigr),
\]
where $R_i^{11} = r_i$ and the last term comes from the partition function. When $F = 1$, the right side is $\gamma (r_i - \E\br{R_i^{12}})$. Since the left side is approximately $\E\br{F(R_i)}$ times its value for $F = 1$, we obtain the identities for $f(q) = q$.

For nonlinear functions $f$, we use a shift of the disorder instead of integration by parts. Suppose that we add $\lambda K_{ij} \sigma_j^1$ to $H_j$ for all $j \ne i$, where $\lambda \in \R$ is fixed. The Hamiltonian at $\sigma^a$ then increases by $\lambda R_i^{1a}$, and the Gibbs weight of $\sigma^a$ is multiplied by the nonlinear function $\e^{\lambda R_i^{1a}}$ of the overlap, up to normalization. However, the weights of all the replicas change at once, which leads to products such as $\e^{\lambda R_i^{12}} \e^{\lambda R_i^{13}}$, while the Ghirlanda--Guerra identities are linear in $f$. To avoid these products, we modify the shift so that it changes only the weights of the replicas that disagree with $\sigma^1$ at $i$, and we make such disagreements rare. We may then neglect the terms where two or more replicas disagree with $\sigma^1$ at $i$, and each of the remaining terms contains the exponential of a single overlap.

Fix the replicas $\sigma^1, \dots, \sigma^n$. For all $j \ne i$, we add $(\lambda / 2) K_{ij} \sigma_j^1$ to $H_j$, and we subtract $(\lambda / 2) K_{ij} \sigma_i^1 \sigma_j^1$ from $J_{ij}$ to cancel the effect on the replicas that agree with $\sigma^1$ at $i$. The Hamiltonian at a configuration $\sigma$ increases by
\[
  \frac{\lambda}{2} \bigl( 1 - \sigma_i^1 \sigma_i \bigr) \sum_{j \ne i} K_{ij} \sigma_j^1 \sigma_j,
\]
which is zero when $\sigma_i = \sigma_i^1$ and equal to $\lambda$ times the local overlap of $\sigma^1$ and $\sigma$ at $i$ when $\sigma_i \ne \sigma_i^1$. To make disagreements at $i$ rare, we use the field at $i$. Let $\Psi \ge 0$ be a function on $\R$ that is supported near a large constant $h$, and write $\Psi = \Psi(H_i \sigma_i^1)$. When $\Psi \ne 0$, the field $H_i$ is strong and has the same sign as $\sigma_i^1$, and another replica disagrees with $\sigma^1$ at $i$ only with probability of order $\e^{-2h}$.

We now compute the change in $\E\br{F(R_i) \Psi}$ under the shift in two ways. First, for $a \ge 2$, the shift multiplies the Gibbs weight of $\sigma^a$ by $\e^{\lambda \iota_a R_i^{1a}} = 1 + \iota_a f(R_i^{1a})$, up to normalization, where $\iota_a$ is the indicator of the event $\{\sigma_i^a \ne \sigma_i^1\}$ and $f(q) = \e^{\lambda q} - 1$. To first order in $\e^{-2h}$, we may keep only the terms where a single replica disagrees with $\sigma^1$ at $i$, and we find, after a calculation, that this change is approximately
\begin{equation}\label{e:expansion}
  \sum_{a = 2}^n \E\Br{F(R_i) \Psi \iota_a f(R_i^{1a})} - n \E\Br{F(R_i) \Psi \iota_{n + 1} f(R_i^{1, n + 1})}.
\end{equation}
The sum comes from the Gibbs weights of $\sigma^2, \dots, \sigma^n$. The last term comes from the partition function, which appears in the denominator of all $n$ weights and whose change we write as an average over an additional replica $\sigma^{n + 1}$.

Second, the Cameron--Martin formula shows that this change is equal to
\[
  \E\Br{F(R_i) \Psi \bigl( \e^{\lambda S - \lambda^2 \Var(S) / 2} - 1 \bigr)},
\]
where $S$ is a linear combination of the last two of the three local fields
\[
  H_i \sigma_i^1, \qquad \sum_{j \ne i} J_{ij} \sigma_i^1 \sigma_j^1, \qquad \sum_{j \ne i} K_{ij} H_j \sigma_j^1.
\]
Unlike the third, the first two are not close to constants, but we show below that at a typical vertex $i$, functions of $R_i$ are asymptotically uncorrelated with Lipschitz functions of these fields. This decorrelation estimate allows us to take $\E\br{F(R_i)}$ out of this expectation. The remaining factor is the change in $\E\br{\Psi}$, which is approximately $-\E\br{\Psi \iota_2 f(R_i^{12})}$ by \eqref{e:expansion} with $n = 1$ and $F = 1$. Apart from the factors $\Psi \iota_a$, equating the two results gives the Ghirlanda--Guerra identities. To remove these factors, note that when $\iota_a = 1$, we have $\Psi = \Psi(-H_i \sigma_i^a)$, and the spin $\sigma_i^a$ is opposite to a strong field. Since $\sigma_i^1$ is unlikely to be opposite to this field as well, we may replace $\Psi \iota_a$ by $\Psi(-H_i \sigma_i^a)$ to first order in $\e^{-2h}$. This is a function of the first local field computed with $\sigma^a$ in place of $\sigma^1$. By the decorrelation estimate, we can replace it by its expectation, which is the same for all $a$. Dividing by this expectation, and letting $N \to \infty$ and then $h \to \infty$, we obtain the identities for $f(q) = \e^{\lambda q} - 1$, and by density for all continuous functions $f$.

To prove the decorrelation estimate, note that the local fields are linear functions of the gauged disorder, which is obtained by multiplying $J_{ij}$ by $\sigma_i^1 \sigma_j^1$ and $H_j$ by $\sigma_j^1$. By symmetry, the gauged disorder has the law of the original disorder conditioned on $\sigma^1$ being the all-plus configuration. We saw above that this law is strongly log-concave, and hence Lipschitz functions of the gauged disorder satisfy Gaussian concentration. The main difficulty is that the overlaps also depend on the disorder and could follow the fluctuations of the local fields. We rule this out using the fact that each local overlap is an average over many vertices. Consider the sum over $i \in V$ of the absolute values of the covariances between $F(R_i)$ and a function of the local fields at $i$. Since $R_i^{ab} = \sum_j K_{ij} \sigma_j^a \sigma_j^b$, this sum is the expectation of a function of the gauged disorder and the vectors $(\sigma_j^a \sigma_j^b)_{j \in V}$. If we replace these vectors by fixed sign vectors, then we obtain a centered Lipschitz function of the gauged disorder. The sum is at most the expected maximum of these functions over all choices of the sign vectors. A union bound shows only that this maximum is at most of order $N$. However, the functions depend on the sign vectors only through their images under $K$. Since the entries of $K$ are small, these images are close to zero for most sign vectors, and Talagrand's comparison inequality bounds the maximum by a constant times $\sum_{i \in V} \bigl( \sum_j K_{ij}^2 \bigr)^{1/2}$, which is $o(N)$ by our assumptions on $K$.

We can also use $\Psi$ to show that deleting a typical vertex $i$ hardly changes the law of $R_i$, as claimed above. By the decorrelation estimate, $\E\br{F(R_i)}$ is close to $\E\br{F(R_i) \Psi} / \E\br{\Psi}$ at a typical vertex. When $\Psi \ne 0$ and $h$ is large, all of the replicas in $F(R_i)$ are likely to have the same spin at $i$, and by symmetry we may suppose that this spin is $1$. The other spins then form the cavity system, except that the field at each vertex $j$ is $H_j + J_{ij}$ instead of $H_j$. These fields are independent with variances $\gamma + t K_{ij}$ instead of $\gamma$, and since $\sum_j K_{ij}^2$ is small, their joint law is close to that of the original fields. The law of $R_i$ is therefore close to its law in the cavity system.

To compare $K$ with the profile $K'$ from the cavity argument, we take $n = 1$ and $F = 1$ in the two computations above and remove the factor $\Psi \iota_2$ in the same way. Up to a small error, this expresses $\E\br{f(R_i^{12})}$ as a ratio of averages of functions of the local fields alone. By the Brascamp--Lieb inequality, the vector of these averages over $i \in V$ is a Lipschitz function of the bond amplitudes $\sqrt{t K_{ij}}$, with a constant that does not depend on $N$. Since we removed only $o(N)$ vertices, the squares of the changes in the amplitudes sum to $o(N)$, and the averages change little at a typical vertex.

\subsubsection*{Spatial variation and window overlaps}

\zcref[S]{t:matrix} gives only the limit law of $R_x$ at a single site $x$. To pass to windows, we show that the spins at two adjacent sites can be exchanged with little effect on the model. This implies that the neighborhood overlaps at nearby sites are nearly equal, and that a window overlap is close to the average of the neighborhood overlaps at its sites.

Fix two adjacent sites $x$ and $y$. Let $U$ be a function of finitely many replicas with values in $[-1, 1]$, and let $U^\pi$ be the same function evaluated after exchanging the spins at $x$ and $y$ in every replica. To compare $\E\br{U}$ and $\E\br{U^\pi}$, we interpolate between $K$ and the profile $K^\pi$ obtained from $K$ by exchanging $x$ and $y$. For $\theta \in [0, 1]$, let $\E\br{U}_\theta$ and $\Phi(\theta)$ be the values of $\E\br{U}$ and $\E \log Z$ at the bond variances $(1 - \theta) t K + \theta t K^\pi$. Then $\E\br{U}_0 = \E\br{U}$ and $\E\br{U}_1 = \E\br{U^\pi}$. By symmetry, we have $\Phi(1) = \Phi(0)$ and $\Phi'(1) = -\Phi'(0)$. Since $\Phi$ is concave, it is nearly constant if $\Phi'(0)$ is small. To show that the same is true of $\E\br{U}_\theta$, we bound its derivative in terms of $\Phi''(\theta)$.

This derivative is a sum of expected conditional covariances, given $\sigma^1$ and $\sigma^2$, between $X_-$ and Gibbs averages of $U$. Let $\psi$ be one of these averages. We apply the Brascamp--Lieb inequality to $X_- + \varkappa \psi$ for $\varkappa \in \R$. The gradient of $\psi$ may be large, since a small change in the disorder can have a large effect on the Gibbs measure. In the directions where this happens, however, $\log Z(\omega)$ has a large second derivative, which makes the conditional law of $\omega$ more concentrated. The two effects compensate each other in the Brascamp--Lieb inequality, and we find, after a calculation, that
\[
  \Var(X_- + \varkappa \psi \mid \sigma^1, \sigma^2) \le \norm{\nabla_\omega X_-}_2^2 + C \varkappa^2
\]
for some constant $C$ that depends only on the number of replicas. Expanding the variance and optimizing over $\varkappa$, we find
\[
  \Cov(X_-, \psi \mid \sigma^1, \sigma^2)^2 \le C \bigl( \norm{\nabla_\omega X_-}_2^2 - \Var(X_- \mid \sigma^1, \sigma^2) \bigr).
\]
By \eqref{e:Phi2}, the expectation of the difference on the right side is $-\Phi''(\theta) / 2$, and we obtain
\[
  \Big| \frac{\dd}{\dd\theta} \E\br{U}_\theta \Big| \le C \bigl( -\Phi''(\theta) \bigr)^{1/2}.
\]
Integrating over $\theta$ and using the Cauchy--Schwarz inequality, we find that $|\E\br{U} - \E\br{U^\pi}|$ is at most $C (2 \Phi'(0))^{1/2}$.

It remains to show that $\Phi'(0)$ tends to zero. Since the derivative of $\E \log Z$ in the variance of the bond $\{j, k\}$ is $(1 - \E[\br{\sigma_j \sigma_k}^2]) / 2$, the symmetries of the torus give
\[
  \Phi'(0) = t (M_1 - M_2) + \frac{t (1 - M_1)}{2d}, \qquad
  M_1 = \E\br{u_x^{12} R_x^{12}}, \qquad M_2 = \E\br{(R_x^{12})^2},
\]
where $M_1$ and $M_2$ do not depend on $x$. The limit of $M_2$ is determined by the convergence of $R_x$ to $\RPC(\mu)$. The limit of $M_1$ is determined by the free energy, since $\partial_t \, p_K(t, \gamma) = (1 - M_1) / 4$ and $p_K(t, \gamma)$ is a concave function of $t$ whose limit $P(t, \gamma)$ is differentiable in $t$. Since \zcref{t:matrix} also applies to the SK model, the two limits are the same as in that model, where they agree because every local overlap $R_i^{12}$ is equal to the global overlap up to $O(N^{-1})$. We conclude that exchanging the spins at two adjacent sites changes $\E\br{U}$ by $o(1)$.

We now return to the overlaps. Since $R_x^{ab}$ is the average of $u_y^{ab}$ over the neighbors $y$ of $x$, we may exchange the spins at $x$ and $y$ and average over $y$ to replace $u_x^{ab}$ by $R_x^{ab}$ in $\E\br{u_x^{ab} u_z^{a'b'}}$ and $\E\br{u_x^{ab} R_z^{a'b'}}$ for all $x \ne z$, at a cost of $o(1)$. When $x$ and $z$ are adjacent, we have $\E\br{u_x^{12} u_z^{12}} = M_1$ by symmetry, and expanding the square gives
\[
  \E\Br{(R_x^{12} - R_z^{12})^2} = 2 (M_2 - M_1) + o(1) = o(1).
\]
The same then holds for any two sites at bounded Euclidean distance, which can be joined by a path of bounded length. A similar expansion shows that the difference between a window overlap $W_A^{12}$ and the average of $R_x^{12}$ over $x \in A$ tends to zero in $L^2$ as $|A| \to \infty$ and $d \to \infty$. It follows that the overlap arrays of the windows in \zcref{t:windows} are all close in $L^2$ to the neighborhood overlap array $R_x$ at a single site, whose limit law is $\RPC(\mu)$. This proves \zcref{t:windows}.

Since these estimates are uniform over $L \ge 3$, they pass to periodic limits on $\Z^d$, which proves \zcref{t:infinite}. We deduce \zcref{c:quenched,c:bands,t:spins} by computing moments of the overlaps of several replicas using the Ghirlanda--Guerra identities for $\RPC(\mu)$, and \zcref{c:at} then follows from Chen's theorem \cite{ChenAT}. The susceptibility in \zcref{t:spins} grows faster than every power of $d$ when $v > 0$, since for every $m \ge 1$, there are at least $\binom{d}{m}$ sites at distance $\sqrt{m}$ from the origin, and each contributes approximately $v / 3$.

\subsection{Outline}\label{s:outline}

In \zcref{s:cascade}, we review Ruelle probability cascades and the Parisi functional. \zcref[S]{s:matrix} introduces variance profiles and states \zcref{t:matrix}, whose proof occupies \zcref{s:gauge,s:identities,s:free}. In \zcref{s:gauge}, we prove the concavity of the expected log partition function in the bond variances (\zcref{l:concavity}) and use it to bound the free energy from above (\zcref{l:upper}) and to control the effect of exchanging two spins (\zcref{p:perm}). In \zcref{s:identities}, we prove the decorrelation estimate (\zcref{l:factor}) and the local Ghirlanda--Guerra identities (\zcref{l:approx_gg}), and in \zcref{s:free}, we carry out the cavity argument. Finally, in \zcref{s:torus}, we return to the torus and prove the results of \zcref{s:main_results}.

\subsection{Supplementary material}\label{s:suppmaterial}
Lean proofs of the main results and the extension in \zcref{r:extension} will be available at \url{https://github.com/pmaronow/parisi-ea-lean}.

\subsection*{AI methodology}
This project grew out of the authors' common interest in using artificial intelligence to better understand the physics of disordered systems.
The authors used large language models to develop the mathematical ideas, revise the exposition, and search the literature. AI agents also assisted with the Lean formalization.

\subsection*{Contribution statement}
Initial results were obtained by EM and
GP, with assistance from Claude Fable 5.1 and 5.2 and GPT-6 Astra. Building on their
preliminary draft, PA and PL rewrote and strengthened some results, with assistance from
Claude Fable 5.2, Claude Opus 5.5, GPT-6 Astra, GPT-6.2 Astra, and GPT-6.3 Astra. PL manually verified the final statements and proofs. PA produced the Lean formalization using Claude Haiku 5.5, Claude Opus 5.5, Claude Fable 5.2, GPT-6 Luna, and GPT-6.3 Astra.

\subsection*{Funding}
PL was partially supported by NSF grant DMS-2450004. EM has been supported by the Italian Ministry of University and Research (MUR) through the first Fondo Italiano per la Scienza (FIS) call in 2021 (FIS783, SMaC -- Statistical Mechanics and Complexity).

\section{Cascades and the Parisi functional}\label{s:cascade}

\subsection{Overlap arrays and Ruelle probability cascades}

A symmetric random array $R = (R^{ab})_{a, b \in \N}$ is a \emph{Gram--de Finetti array} if its finite principal blocks are almost surely positive semidefinite and its distribution is invariant under finite simultaneous permutations of its rows and columns. Whenever its diagonal entries are bounded by $C_0 \ge 1$, all entries of the array lie in $[-C_0, C_0]$, because $|R^{ab}| \le (R^{aa} R^{bb})^{1/2}$.

We say that a random array $R$ satisfies the \emph{Ghirlanda--Guerra identities} if
\begin{equation}\label{e:gg}
  n \, \E\bigl[ F f(R^{1, n + 1}) \bigr]
  = \E[F] \, \E\bigl[f(R^{12})\bigr] + \sum_{a = 2}^n \E\bigl[ F f(R^{1a}) \bigr]
\end{equation}
for all integers $n \ge 2$, all bounded measurable functions $F$ of the off-diagonal overlaps $(R^{ab})_{1 \le a < b \le n}$ among the first $n$ replicas, and all bounded measurable functions $f$ of a single overlap.

Let $\M$ be the space of Borel probability measures on $[0, 1]$ equipped with the weak topology. We will use the following classification theorem for overlap arrays, which combines Talagrand's positivity principle (ensuring $R^{12} \ge 0$ almost surely), Panchenko's ultrametricity theorem \cite{PanUltra}, the uniqueness of ultrametric arrays satisfying the Ghirlanda--Guerra identities \cite{BR}, \cite[Theorem~11]{PanIntro}, and their construction via Ruelle probability cascades \cite{Ruelle} (see \cite[Chapter~2]{PanBook}).

\begin{theorem}\label{t:classification}
Let $R$ be a Gram--de Finetti array with all diagonal entries equal to $1$ that satisfies the Ghirlanda--Guerra identities \eqref{e:gg}. Then $\zeta = \law(R^{12})$ belongs to $\M$, and $\zeta$ determines the law of $R$. Conversely, for every $\zeta \in \M$ there exists such an array $R$ with $\law(R^{12}) = \zeta$. We denote its law by $\RPC(\zeta)$. The map $\zeta \mapsto \RPC(\zeta)$ is continuous, where laws of arrays carry the weak topology of probability measures on $[-1, 1]^{\N \times \N}$ with the product topology.
\end{theorem}

\begin{proof}
By the Dovbysh--Sudakov representation \cite[Theorem~1]{PanIntro}, the off-diagonal entries of $R$ have the same joint law as the inner products of independent samples from a random measure on the unit ball of a separable Hilbert space. The identities \eqref{e:gg} involve only these entries. Therefore, Talagrand's positivity principle \cite[Theorem~7]{PanIntro} implies that $\zeta \in \M$, and $\zeta$ determines the joint law of the off-diagonal entries by \cite[Theorem~11]{PanIntro}. Since the diagonal entries of $R$ are equal to $1$ by assumption, we obtain the first two statements.

If $\zeta$ has finite support, then the array constructed below satisfies \eqref{e:gg} and has $\law(R^{12}) = \zeta$ (see \cite[Chapter~2]{PanBook}), which gives the third statement. For general $\zeta \in \M$, we choose $\zeta^{(k)} \in \M$ with finite support such that $\zeta^{(k)} \to \zeta$. The argument in the next paragraph then shows that every limit point of $\RPC(\zeta^{(k)})$ is the law of an array with the required properties.

To prove the continuity, we fix a sequence $\zeta^{(k)} \to \zeta$ in $\M$ and let $\Lambda$ be a limit point of $\RPC(\zeta^{(k)})$ in the compact space of laws of arrays with entries in $[-1, 1]$. The Gram--de Finetti property, the requirement that the diagonal entries equal $1$, and \eqref{e:gg} for continuous $F$ and $f$ are closed conditions, so they hold under $\Lambda$. Using the monotone class theorem, first in $F$ and then in $f$, we extend \eqref{e:gg} to bounded measurable $F$ and $f$. Since $\law(R^{12})$ is continuous in the law of $R$, the uniqueness statement gives $\Lambda = \RPC(\zeta)$.
\end{proof}

We now recall the explicit construction of $\RPC(\zeta)$ via Ruelle probability cascades \cite{PanBook,Ruelle} when $\zeta \in \M$ has finite support $0 \le q_0 < q_1 < \dots < q_r \le 1$, which we will use in \zcref{l:evaluation} to evaluate the cavity functional. Define the values of the distribution function
\begin{equation}\label{e:cdf_vals}
  \zeta_\ell = \zeta([0, q_\ell]), \qquad 0 \le \ell \le r,
\end{equation}
so that $0 < \zeta_0 < \dots < \zeta_{r - 1} < \zeta_r = 1$. Consider a rooted tree of depth $r$ whose leaves are indexed by $\alpha \in \N^r$. For each vertex of depth $\ell < r$, we assign to its outgoing edges, in decreasing order, the points of a Poisson point process on $(0, \infty)$ with intensity $\zeta_\ell x^{-1 - \zeta_\ell} \, \dd x$, independently across vertices. We take the product of the edge weights along the path from the root to each leaf $\alpha$ and normalize by the sum over all leaves. This defines the \emph{cascade weights} $(w_\alpha)_{\alpha \in \N^r}$, with a single leaf of weight $1$ when $r = 0$. For two leaves $\alpha, \alpha' \in \N^r$, let $\alpha \wedge \alpha'$ denote the length of their common prefix. Conditionally on the weights, let $\alpha^1, \alpha^2, \dots$ be independent leaves sampled according to $(w_\alpha)$. Then the array $R$ with off-diagonal entries $R^{ab} = q_{\alpha^a \wedge \alpha^b}$ and diagonal entries equal to $1$ has law $\RPC(\zeta)$.

\subsection{The cavity functional}

Fix $t > 0$ and $\gamma \ge 0$. Let $R$ be a Gram--de Finetti array with law $\Lambda$ whose diagonal entries are bounded. Let $(Z_a)_{a \in \N}$ be a sequence that is centered Gaussian conditionally on $R$, with covariance $\Cov(Z_a, Z_b \mid R) = t R^{ab} + \gamma$, so that the joint law of $(R, (Z_a)_{a \in \N})$ is determined by $\Lambda$. Following \cite{ArgChat,PanParisi}, we define a functional of $\Lambda$ as the limit of the expected logarithm of averages of $2 \cosh Z_a$. As we will see in \zcref{l:cavity_step}, it expresses the expected change in the log partition function when a single spin is added to a cavity system. We suppress $t$ and $\gamma$ in the notation.

\begin{lemma}\label{l:cavity_func}
Fix $t > 0$, $\gamma \ge 0$, and $C_0 \ge 1$, and let $\Lambda$ be the law of a Gram--de Finetti array whose diagonal entries are bounded by $C_0$. Then the limit
\begin{equation}\label{e:I_limit_rep}
  \I(\Lambda) = \lim_{n \to \infty} \E \log \biggl( \frac{1}{n} \sum_{a = 1}^n 2 \cosh Z_a \biggr),
\end{equation}
which we call the \emph{cavity functional}, exists and satisfies $\log 2 \le \I(\Lambda) \le \log 2 + (\gamma + t C_0) / 2$. Moreover, $\I$ is continuous on the set of these laws, equipped with the weak topology of probability measures on $[-C_0, C_0]^{\N \times \N}$ with the product topology.
\end{lemma}

\begin{proof}
Since the law of $R$ is invariant under finite simultaneous permutations of rows and columns, the sequence $(Z_a)_{a \in \N}$ is exchangeable. For $n \ge m$, expanding the square yields
\[
  \E\biggl[ \biggl( \frac{1}{m} \sum_{a = 1}^m 2 \cosh Z_a - \frac{1}{n} \sum_{a = 1}^n 2 \cosh Z_a \biggr)^2 \biggr]
  = 4 \Bigl( \frac{1}{m} - \frac{1}{n} \Bigr) \E\bigl[ \cosh^2 Z_1 - \cosh Z_1 \cosh Z_2 \bigr]
  \le \frac{C}{m},
\]
where $C > 0$ depends only on $\gamma + t C_0$. In the inequality, we used that $\E[\cosh^2 Z_1 \mid R] \le \e^{2(t R^{11} + \gamma)}$. Now observe that every average inside the logarithm in \eqref{e:I_limit_rep} is at least $2$, and on $[2, \infty)$ the logarithm has Lipschitz constant $1/2$. Applying the Cauchy--Schwarz inequality, we see that the sequence of expectations in \eqref{e:I_limit_rep} is Cauchy, uniformly over all laws $\Lambda$ satisfying the hypothesis of the lemma. Therefore, the limit $\I(\Lambda)$ exists and satisfies $\I(\Lambda) \ge \log 2$. On the other hand, since $\E[2 \cosh Z_a \mid R] = 2 \e^{(t R^{aa} + \gamma)/2}$, applying Jensen's inequality conditionally on $R$ gives the upper bound.

It remains to check continuity. Recall that the limit in \eqref{e:I_limit_rep} is uniform in $\Lambda$. It therefore suffices to show that for every $n \ge 1$, the expectation of $Y_n = \log(n^{-1} \sum_{a = 1}^n 2 \cosh Z_a)$ depends continuously on $\Lambda$. Given $R$, the vector $(Z_a)_{a \le n}$ is centered Gaussian with covariance matrix $(t R^{ab} + \gamma)_{a, b \le n}$, and we may write it as the square root of this matrix applied to a standard Gaussian vector. The square root is continuous on the positive semidefinite matrices, and we have $0 \le Y_n \le \log 2 + \sum_{a = 1}^n |Z_a|$. By dominated convergence, we see that $\E[Y_n \mid R]$ is a bounded continuous function of $(R^{ab})_{a, b \le n}$, which completes the proof.
\end{proof}

\subsection{The Parisi functional and Guerra's bound}

We now define the Parisi functional in terms of the cavity functional. We will show in \zcref{l:evaluation} that this definition agrees with the usual one. Recall the moments $m_j(\zeta)$ from \eqref{e:moments_def}. For $\zeta \in \M$, let
\begin{equation}\label{e:parisi}
  \PP_{t, \gamma}(\zeta) = \I(\RPC(\zeta)) - \frac{t}{4}\bigl(1 - m_2(\zeta)\bigr), \qquad
  P(t, \gamma) = \min_{\zeta \in \M} \PP_{t, \gamma}(\zeta).
\end{equation}
Since $\RPC(\zeta)$ has diagonal entries equal to $1$, \zcref{l:cavity_func} applies with $C_0 = 1$. Together with \zcref{t:classification} and the continuity of $m_2$, this shows that $\PP_{t, \gamma}$ is continuous on the compact space $\M$, so the minimum in \eqref{e:parisi} is attained.

Let $\zeta \in \M$ have finite support $q_0 < \dots < q_r$, define $\zeta_\ell$ by \eqref{e:cdf_vals}, set $q_{r + 1} = 1$, and let $Z_0$ be a standard Gaussian. We define functions $\Xsp_\ell$ on $\R$ recursively by $\Xsp_{r + 1}(h) = \log(2 \cosh h)$ and
\begin{equation}\label{e:parisi_rec}
  \Xsp_\ell(h) = \frac{1}{\zeta_\ell} \log \E \exp\Bigl(\zeta_\ell \Xsp_{\ell + 1}\bigl(h + \sqrt{t(q_{\ell + 1} - q_\ell)}\, Z_0\bigr)\Bigr), \qquad \ell = r, \dots, 0,
\end{equation}
and we set $\Xsp_\zeta(h) = \E \Xsp_0(h + \sqrt{t q_0}\, Z_0)$. This is the Parisi recursion for the covariance function $t q^2 / 2$ of the SK model with bond variance $t / N$. By \cite[Theorem~1]{Guerra}, for every $h \in \R$ and all finitely supported $\zeta, \zeta' \in \M$,
\begin{equation}\label{e:parisi_lip}
  |\Xsp_\zeta(h) - \Xsp_{\zeta'}(h)| \le C \int_0^1 |\zeta([0, q]) - \zeta'([0, q])| \, \dd q,
\end{equation}
where $C$ depends only on $t$. We therefore extend $\zeta \mapsto \Xsp_\zeta(h)$ uniquely by continuity to all $\zeta \in \M$ with respect to the $L^1$ distance between distribution functions; as in Auffinger and Chen \cite{AC}, $\Xsp_\zeta(h) - \log 2$ coincides with the value at time $0$ and position $h$ of the solution of the Parisi PDE for $\zeta$ and this covariance function.

\begin{lemma}\label{l:evaluation}
Fix $t > 0$ and $\gamma \ge 0$, and let $H \sim \mathcal{N}(0, \gamma)$.
\begin{enumerate}
\item[(a)] For every $\zeta \in \M$, we have
\begin{equation}\label{e:Iphi}
  \I(\RPC(\zeta)) = \E\bigl[\Xsp_\zeta(H)\bigr], \qquad
  \PP_{t, \gamma}(\zeta) = \E\bigl[\Xsp_\zeta(H)\bigr] - \frac{t}{2} \int_0^1 q \, \zeta([0, q]) \, \dd q.
\end{equation}
\item[(b)] The value $P(t, \gamma)$ is the infimum of $\PP_{t, \gamma}$ over the finitely supported measures in $\M$.
\item[(c)] The functional $\PP_{t, \gamma}$ has a unique minimizer in $\M$.
\end{enumerate}
\end{lemma}

\begin{proof}
We first prove (a) when $\zeta \in \M$ has finite support $0 \le q_0 < \dots < q_r \le 1$. Let $(w_\alpha)$ and $\alpha^1, \alpha^2, \dots$ be as in the construction of $\RPC(\zeta)$. Independently of them and of $H$, we attach to the vertices of the tree independent centered Gaussian variables with variance $t q_0$ at the root and $t(q_{\ell + 1} - q_\ell)$ at depth $\ell + 1$ for $0 \le \ell \le r - 1$. We denote by $z_\alpha$ the sum of these variables along the path from the root to the leaf $\alpha$, so that $\E[z_\alpha z_{\alpha'}] = t q_{\alpha \wedge \alpha'}$. Let $g_a$, $a \in \N$, be standard Gaussians, independent of each other and of all the variables above. Then the variables $Z_a = H + z_{\alpha^a} + \sqrt{t(1 - q_r)}\, g_a$ are centered Gaussian with covariance $t R^{ab} + \gamma$ given the weights and the leaves, so that $R$ and $(Z_a)$ have the joint law in the definition of $\I(\RPC(\zeta))$. Observe that, conditionally on $(w_\alpha)$, $(z_\alpha)$, and $H$, the variables $2 \cosh Z_a$ are independent and identically distributed. By \eqref{e:parisi_rec} with $\ell = r$ and $\zeta_r = 1$, their mean is $\sum_\alpha w_\alpha \exp \Xsp_r(H + z_\alpha)$, which is almost surely finite since its expectation is $2 \e^{(\gamma + t) / 2}$. By the conditional law of large numbers and the uniform $L^2$ bound from the proof of \zcref{l:cavity_func}, which provides uniform integrability in $n$, we have
\begin{equation}\label{e:I_cascade}
  \I(\RPC(\zeta)) = \E \log \sum_{\alpha \in \N^r} w_\alpha \exp \Xsp_r(H + z_\alpha).
\end{equation}

The right side of \eqref{e:I_cascade} can be computed recursively \cite{ASS} (see \cite[Theorem~2.9]{PanBook}). One applies the steps $\ell = r - 1, \dots, 0$ of \eqref{e:parisi_rec}, starting from $\Xsp_r$, and then averages over the variable at the root and the independent field $H$. The result is $\E[\Xsp_\zeta(H)]$, which proves the first identity in \eqref{e:Iphi} for finitely supported $\zeta$.

We now extend this identity to all $\zeta \in \M$. Its left side is continuous in $\zeta$ by \zcref{t:classification,l:cavity_func}. By construction, the bound \eqref{e:parisi_lip} holds for all $\zeta, \zeta' \in \M$, and weak convergence in $\M$ implies convergence of distribution functions in $L^1$. Therefore, the right side is also continuous. Since the two sides agree on the finitely supported measures, which are dense in $\M$, they agree on all of $\M$. The second identity in \eqref{e:Iphi} follows from the first and \eqref{e:parisi}, since
\[
  \int_0^1 q \, \zeta([0, q]) \, \dd q = \int_{[0, 1]} \frac{1 - q^2}{2} \, \zeta(\dd q) = \frac{1 - m_2(\zeta)}{2}.
\]

Part (b) follows from the continuity of $\PP_{t, \gamma}$ noted after \eqref{e:parisi} and the density of finitely supported measures in $\M$.

For (c), \cite[Theorem~2]{AC} shows that the map $\zeta \mapsto \Xsp_\zeta(h)$ is strictly convex on $\M$ for every $h \in \R$. Because $m_2$ is linear in $\zeta$, averaging over $H$ implies that $\PP_{t, \gamma}$ is strictly convex as well, and its minimizer is therefore unique.
\end{proof}

The second identity in \eqref{e:Iphi} identifies $\PP_{t, \gamma}(\zeta)$ with the standard Parisi functional of the SK model with bond variance $t / N$, averaged over the external field. In particular, $P(t, \gamma)$ is the value of the Parisi formula, and the unique minimizer of $\PP_{t, \gamma}$ is the Parisi measure $\mu = \mu_{t, \gamma}$ of \zcref{s:intro}.

Finally, we record Guerra's broken replica symmetry bound \cite[Theorem~3]{Guerra} (see also \cite[Chapter~3]{PanBook}) in the present normalization. For an integer $N \ge 1$, parameters $t > 0$ and $\gamma \ge 0$, and $\sigma \in \{-1, 1\}^N$, we define the SK Hamiltonian and partition function by
\begin{equation}\label{e:sk}
  \HH_{\SK}(\sigma) = \sqrt{\frac{t}{N}} \sum_{1 \le i < j \le N} g_{ij} \sigma_i \sigma_j
  + \sum_{i = 1}^N H_i \sigma_i, \qquad
  Z_{\SK} = \sum_{\sigma \in \{-1, 1\}^N} \exp \HH_{\SK}(\sigma),
\end{equation}
where the random variables $g_{ij} \sim \mathcal{N}(0, 1)$ and $H_i \sim \mathcal{N}(0, \gamma)$ are mutually independent.

\begin{lemma}\label{l:guerra}
For every integer $N \ge 1$ and all $t > 0$ and $\gamma \ge 0$, the SK partition function \eqref{e:sk} satisfies
\begin{equation}\label{e:guerra}
  \frac{1}{N} \E \log Z_\SK \le P(t, \gamma).
\end{equation}
\end{lemma}

\begin{proof}
For a constant external field, this is \cite[Theorem~3]{Guerra} with $t = \beta^2$. The external fields appear only in the one-body term and are not interpolated, so the same argument carries through directly for independent centered Gaussian fields (as remarked in \cite{ChenAT}). We therefore have $N^{-1} \E \log Z_\SK \le \PP_{t, \gamma}(\zeta)$ for every finitely supported $\zeta \in \M$, where we used \eqref{e:Iphi} to rewrite Guerra's bound. Taking the infimum over $\zeta$ and using \zcref{l:evaluation}(b), we conclude that \eqref{e:guerra} holds.
\end{proof}

\section{A theorem for variance profiles}\label{s:matrix}

In this section, we introduce variance profiles and state \zcref{t:matrix}, which will be proved in \zcref{s:free}.

Let $V$ be a finite vertex set of cardinality $N \ge 1$, and let $K = (K_{ij})_{i, j \in V}$ be a symmetric matrix with nonnegative entries and zero diagonal. We say that such a matrix is a \emph{variance profile} on $V$. We define the row sums $r_i$, their average $\bar{r}$, the squared row norms $b_i$, their average $b(K)$, and the mean squared deviation $\delta(K)$ of the row sums from $1$ by
\begin{equation}\label{e:profile_stats}
  r_i = \sum_{j \in V} K_{ij}, \quad
  \bar{r} = \frac{1}{N} \sum_{i \in V} r_i, \quad
  b_i = \sum_{j \in V} K_{ij}^2, \quad
  b(K) = \frac{1}{N} \sum_{i \in V} b_i, \quad
  \delta(K) = \frac{1}{N} \sum_{i \in V} (r_i - 1)^2.
\end{equation}
We consider sequences of profiles with $N \to \infty$, which we also denote by $K$, such that for some $C_0 \ge 1$ independent of $N$,
\begin{equation}\label{e:K}
  \max_{i \in V} r_i \le C_0, \qquad \lim_{N \to \infty} \delta(K) = 0, \qquad \lim_{N \to \infty} b(K) = 0.
\end{equation}
In particular, \eqref{e:K} implies $\lim_{N \to \infty} \bar{r} = 1$, since $|\bar r - 1| \le \delta(K)^{1/2}$ by the Cauchy--Schwarz inequality.

For parameters $t > 0$ and $\gamma \ge 0$, we define the Hamiltonian, couplings, and free energy associated with $K$ by
\begin{equation}\label{e:matrix}
  \HH_K(\sigma) = \sum_{\{i, j\} \subset V} J_{ij} \sigma_i \sigma_j + \sum_{i \in V} H_i \sigma_i, \qquad
  J_{ij} = \sqrt{t K_{ij}}\, g_{ij}, \qquad
  p_K(t, \gamma) = \frac{1}{N} \E \log Z_K,
\end{equation}
where the first sum ranges over unordered pairs of distinct vertices, and the partition function $Z_K$ is the sum of $\exp \HH_K(\sigma)$ over $\sigma \in \{-1, 1\}^V$. The variables $g_{ij} = g_{ji} \sim \mathcal{N}(0, 1)$, one for each such pair, and $H_i \sim \mathcal{N}(0, \gamma)$ are mutually independent. Let $G$ be the Gibbs measure of $\HH_K$, which assigns probability $\exp(\HH_K(\sigma)) / Z_K$ to $\sigma$. As in the introduction, $\br{\cdot}$ denotes expectation under $G$ and its products over replicas.

For each $i \in V$, we also consider the \emph{cavity system at vertex $i$}, which is obtained from the full system by deleting vertex $i$ and all edges incident to it. We write $\HH_K^{(i)}$, $Z_K^{(i)}$, and $G^{(i)}$ for its Hamiltonian, partition function, and Gibbs measure, and $\br{\cdot}^{(i)}$ for expectation under $G^{(i)}$. When $N = 1$, we set $Z_K^{(i)} = 1$. The \emph{cavity disorder} at $i$ consists of the remaining couplings and fields, and the \emph{cavity replicas} are independent samples from $G^{(i)}$ given the cavity disorder. For replicas of either the full system or the cavity system at vertex $i$, we define the local overlap array
\begin{equation}\label{e:local_R}
  R_i^{ab} = \sum_{j \ne i} K_{ij} \sigma_j^a \sigma_j^b, \qquad a, b \in \N.
\end{equation}
Observe that $R_i = (R_i^{ab})_{a, b \in \N}$ is a Gram--de Finetti array with diagonal entries equal to $r_i$, since it is the Gram matrix of the vectors $(\sqrt{K_{ij}}\, \sigma_j^a)_{j \ne i}$, which are independent and identically distributed given the disorder. We denote by $\LL_i$ and $\LL_i^{(i)}$ the laws of $R_i$ under $\E \br{\cdot}$ and $\E \br{\cdot}^{(i)}$, respectively. Given a probability measure $\Lambda$ on arrays and a bounded measurable test function $F$, we write $\Lambda(F) = \int F \, \dd \Lambda$.

Recall the notation $u_i^{ab} = \sigma_i^a \sigma_i^b$ from \eqref{e:windows}, and let $Q_{ij} = \E[\br{\sigma_i \sigma_j}^2]$ for $i, j \in V$, so that $Q_{ii} = 1$. Since the replicas are independent given the disorder, we have $\E\br{u_i^{12} u_j^{12}} = Q_{ij}$. We will also need the averages
\begin{equation}\label{e:Ms}
  M_1 = \frac{1}{N} \sum_{i \in V} \E\br{u_i^{12} R_i^{12}} = \frac{1}{N} \Tr(K Q), \qquad
  M_2 = \frac{1}{N} \sum_{i \in V} \E\br{(R_i^{12})^2} = \frac{1}{N} \Tr(K^2 Q).
\end{equation}

\begin{theorem}\label{t:matrix}
Let $K$ be a sequence of variance profiles on finite vertex sets $V$ with $N = |V| \to \infty$ satisfying \eqref{e:K} for some constant $C_0 \ge 1$. For all $t > 0$ and $\gamma \ge 0$,
\begin{equation}\label{e:pressuregoal}
  \lim_{N \to \infty} p_K(t, \gamma) = P(t, \gamma),
\end{equation}
where $P(t, \gamma)$ is the minimum of the SK Parisi functional in \eqref{e:parisi}. If $\gamma > 0$, then
\begin{equation}\label{e:arraygoal}
  \lim_{N \to \infty} \frac{1}{N} \sum_{i \in V}
  \Bigl( \big| \LL_i(F) - \RPC(\mu_{t, \gamma})(F) \big|
  + \big| \LL_i^{(i)}(F) - \RPC(\mu_{t, \gamma})(F) \big| \Bigr) = 0
\end{equation}
for every integer $n \ge 1$ and every continuous function $F$ of the entries $(R^{ab})_{1 \le a, b \le n}$ of an array with entries in $[-C_0, C_0]$, and
\begin{equation}\label{e:momentgoal}
  \lim_{N \to \infty} (M_1 - M_2) = 0 \qquad \text{and} \qquad \lim_{N \to \infty} M_2 = m_2(\mu_{t, \gamma}).
\end{equation}
\end{theorem}

For each $i \in V$, we define the \emph{cavity field} at $i$ by $Y_i(\sigma) = \sum_{j \ne i} J_{ij} \sigma_j$ (for spin configurations $\sigma$ on $V$ or on $V \setminus \{i\}$).

\begin{lemma}\label{l:cavity_step}
Let $K$ be a variance profile on $V$, and let $t > 0$, $\gamma \ge 0$, and $i \in V$. Then
\begin{equation}\label{e:Ii_eval}
  \E \log \frac{Z_K}{Z_K^{(i)}} = \E \log \Br{2 \cosh(H_i + Y_i)}^{(i)} = \I(\LL_i^{(i)}).
\end{equation}
\end{lemma}

\begin{proof}
Writing $\HH_K(\sigma) = \HH_K^{(i)}(\sigma) + \sigma_i (H_i + Y_i(\sigma))$ and summing the Gibbs weights over $\sigma_i \in \{-1, 1\}$, we obtain
\[
  Z_K = Z_K^{(i)} \Br{2 \cosh(H_i + Y_i)}^{(i)},
\]
which gives the first identity in \eqref{e:Ii_eval}.

To prove the second identity, let $\sigma^1, \sigma^2, \dots$ be cavity replicas. The incident disorder $H_i$, $(J_{ij})_{j \ne i}$ is independent of the cavity disorder and the cavity replicas. Conditionally on the latter, the variables $H_i + Y_i(\sigma^a)$, $a \in \N$, are therefore centered Gaussian with covariance $t R_i^{ab} + \gamma$. Since $R_i$ has law $\LL_i^{(i)}$ under $\E \br{\cdot}^{(i)}$, the pair $(R_i, (H_i + Y_i(\sigma^a))_{a \in \N})$ has the joint law of $(R, (Z_a)_{a \in \N})$ in the definition of $\I(\LL_i^{(i)})$. Conditionally on the entire disorder, the variables $2 \cosh(H_i + Y_i(\sigma^a))$ are independent and identically distributed with mean $\br{2 \cosh(H_i + Y_i)}^{(i)}$. The second identity now follows from \eqref{e:I_limit_rep}, the law of large numbers, and uniform integrability, as in the proof of \zcref{l:evaluation}.
\end{proof}

\section{Gauge transformations and concavity in the bond variances}\label{s:gauge}

In this section, we prove that the expected log partition function is concave in the bond variances. We then use the formula for its second derivative to bound the effect of a change in the bond variances on expectations of functions of the replicas. In \zcref{s:perm}, we apply these results to permutations of the vertices to bound the free energy from above and to control the effect of exchanging two spins.

Throughout this section, fix a finite vertex set $V$ of cardinality $N \ge 1$ and a parameter $\gamma > 0$. Write $\binom{V}{2}$ for the collection of unordered pairs $e = \{i, j\} \subset V$ with $i \ne j$, and set $\chi_e(\sigma) = \sigma_i \sigma_j$ for $\sigma \in \{-1, 1\}^V$. Given a vector of bond variances $s = (s_e) \in [0, \infty)^{\binom{V}{2}}$, we define the Hamiltonian
\[
  \HH(\sigma) = \sum_e \sqrt{s_e}\, g_e \chi_e(\sigma) + \sum_{i \in V} H_i \sigma_i,
\]
where the first sum runs over all $e \in \binom{V}{2}$, and the standard Gaussian couplings $g_e$ and centered Gaussian fields $H_i$ of variance $\gamma$ are mutually independent. We define $Z$, $G$, and $\br{\cdot}$ as in \zcref{s:matrix}, write $\br{\cdot}_s$ when the dependence on $s$ matters, and set
\[
  \Phi(s) = \E \log Z, \qquad q_e = q_e(s) = \E\bigl[\br{\chi_e}^2\bigr].
\]
The model \eqref{e:matrix} is the case $s_{\{i, j\}} = t K_{ij}$, for which $\Phi(s) = N p_K(t, \gamma)$ and $q_{\{i, j\}} = Q_{ij}$ for all distinct $i, j \in V$. We write $\Var_G$ and $\Cov_G$ for the variance and the covariance matrix under $G$, $\mathrm{Id}$ for the identity matrix, and $(\cdot)_+$ for the positive part.

\subsection{Conditioning on replicas}\label{s:gauge_cond}

We will use the Brascamp--Lieb variance inequality \cite[Theorem~4.1]{BL}. Suppose that a probability density on a Euclidean space is proportional to $\e^{-\mathcal V}$, where $\mathcal V$ is twice continuously differentiable and satisfies $\nabla^2 \mathcal V \succeq c \, \mathrm{Id}$ for a constant $c > 0$. Then for every smooth function $f$ with square-integrable gradient,
\begin{equation}\label{e:bl}
  \Var(f) \le \E\bigl[\nabla f^{\mathsf T} (\nabla^2 \mathcal V)^{-1} \nabla f\bigr] \le c^{-1} \E\bigl[\norm{\nabla f}_2^2\bigr],
\end{equation}
where the variance and the expectations are taken under this density. By mollification, \eqref{e:bl} extends to every Lipschitz function $f$, whose gradient exists almost everywhere by Rademacher's theorem.

Write $\omega = (g, H / \sqrt{\gamma})$ for the standardized disorder, which is a standard Gaussian vector in $\R^{\binom{V}{2}} \times \R^V$, and use the notation $\HH_\omega$, $Z(\omega)$, and $G_\omega$ when we want to emphasize the dependence on $\omega$. Notice that $\HH_\omega(\sigma)$ is linear in $\omega$, with constant gradient $\nabla_\omega \HH(\sigma)$ whose coordinates are $\sqrt{s_e}\, \chi_e(\sigma)$ and $\sqrt{\gamma}\, \sigma_i$. Differentiating twice, we see that $\log Z$ is smooth in $\omega$ with positive semidefinite Hessian
\[
  \nabla_\omega^2 \log Z = \Sigma, \qquad \Sigma = \Cov_{G_\omega}(\nabla_\omega \HH).
\]
For each spin configuration $\tau \in \{-1, 1\}^V$, define the gauge transformation
\[
  \Tgauge_\tau \omega = \bigl( (\chi_e(\tau) g_e)_e, \, (\tau_i H_i / \sqrt{\gamma})_{i \in V} \bigr).
\]
This definition is chosen so that $\HH_{\Tgauge_\tau \omega}(\sigma) = \HH_\omega(\tau \sigma)$, where $\tau \sigma$ is the coordinatewise product of $\tau$ and $\sigma$. In particular, we have $Z(\Tgauge_\tau \omega) = Z(\omega)$ and
\[
  G_{\Tgauge_\tau \omega}(\sigma) = G_\omega(\tau \sigma).
\]
Note that $\Tgauge_\tau$ is a linear involution that preserves the standard Gaussian law, since it only changes signs.

Throughout this section, the replicas $\sigma^1, \sigma^2, \dots$ are defined on the same probability space as the disorder, and $\Pprob$ denotes the joint law. Given $\omega$, the replicas are independent samples from $G_\omega$. The next lemma describes the law of $\omega$ given one or two replicas, and the law of the disorder after the gauge transformation by $\sigma^1$ (as in the zero-field SK setting of \cite{ALquant}).

\begin{lemma}\label{l:gauge}
Let $\tau, \tau' \in \{-1, 1\}^V$, and let $\tau^+$ be the configuration with all spins equal to $+1$.
\begin{enumerate}
\item[(a)] Given $\sigma^1 = \tau$, the conditional law of $\omega$ has density proportional to $G_\omega(\tau)$ with respect to the standard Gaussian measure. Given $(\sigma^1, \sigma^2) = (\tau, \tau')$, the conditional law of $\omega$ has density proportional to $G_\omega(\tau) G_\omega(\tau')$ with respect to the same measure. The densities of these two laws with respect to Lebesgue measure are proportional to $\e^{-\mathcal V}$ for smooth functions $\mathcal V$ with
\[
  \nabla^2 \mathcal V = \mathrm{Id} + \Sigma \qquad \text{and} \qquad \nabla^2 \mathcal V = \mathrm{Id} + 2 \Sigma,
\]
respectively. In particular, both laws satisfy \eqref{e:bl} with $c = 1$.
\item[(b)] The gauged disorder $\hat\omega = \Tgauge_{\sigma^1} \omega$ has density $\omega \mapsto 2^N G_\omega(\tau^+)$ with respect to the standard Gaussian measure. In particular, its law is the conditional law of $\omega$ given $\sigma^1 = \tau^+$ and satisfies \eqref{e:bl} with $c = 1$.
\end{enumerate}
\end{lemma}

\begin{proof}
The first two claims in part (a) hold by the definition of the joint law. Up to additive constants, the negative logarithms of the two densities with respect to Lebesgue measure are
\[
  \frac{\norm{\omega}_2^2}{2} - \log G_\omega(\tau) \qquad \text{and} \qquad \frac{\norm{\omega}_2^2}{2} - \log G_\omega(\tau) - \log G_\omega(\tau').
\]
Since $-\log G_\omega(\sigma) = \log Z(\omega) - \HH_\omega(\sigma)$ and $\HH_\omega(\sigma)$ is linear in $\omega$, the Hessian of $-\log G_\omega(\sigma)$ is the Hessian $\Sigma$ of $\log Z$ for all $\sigma \in \{-1, 1\}^V$. The two functions above therefore have Hessians $\mathrm{Id} + \Sigma$ and $\mathrm{Id} + 2 \Sigma$. Because $\Sigma$ is positive semidefinite, these are at least $\mathrm{Id}$, which proves part (a).

For part (b), let $f$ be a bounded measurable function of $\omega$. Summing over the value $\tau$ of $\sigma^1$ and replacing $\omega$ by $\Tgauge_\tau \omega$ in each term, we find
\[
  \E\br{f(\Tgauge_{\sigma^1} \omega)} = \sum_\tau \E\bigl[f(\Tgauge_\tau \omega) G_\omega(\tau)\bigr] = \sum_\tau \E\bigl[f(\omega) G_{\Tgauge_\tau \omega}(\tau)\bigr] = 2^N \E\bigl[f(\omega) G_\omega(\tau^+)\bigr].
\]
The remaining claims follow from part (a) with $\tau = \tau^+$.
\end{proof}

\subsection{Joint concavity}\label{s:concavity}

We now show that $\Phi$ is concave on the closed orthant $[0, \infty)^{\binom{V}{2}}$, where derivatives in $s_e$ at points with $s_e = 0$ are taken from the right. (For concavity of the limiting mean-field free energy in $t$ at zero field, see Auffinger and Chen \cite{AClegendre}.) The derivative of $\br{\chi_e}$ in $g_e$ is $\sqrt{s_e}\, (1 - \br{\chi_e}^2)$. By Gaussian integration by parts, we have
\begin{equation}\label{e:ibp}
  \E\bigl[g_e \br{\chi_e}\bigr] = \sqrt{s_e}\, (1 - q_e)
\end{equation}
for all $e \in \binom{V}{2}$ and $s \in [0, \infty)^{\binom{V}{2}}$.

Let $s, s' \in [0, \infty)^{\binom{V}{2}}$. We will compute the first two derivatives of $\Phi$ along the segment $s(\theta) = (1 - \theta) s + \theta s'$ with $\theta \in [0, 1]$, and we denote them by $\dot\Phi$ and $\ddot\Phi$. More generally, dots denote derivatives in $\theta$. If $s_e = s'_e = 0$, then the bond $e$ vanishes along the whole segment, and we omit it from all sums over $e$. For the other bonds, we have $s_e(\theta) > 0$ on $(0, 1)$, and the amplitude $a_e = s_e(\theta)^{1/2}$ is smooth there. For $\theta \in (0, 1)$, the $\theta$-derivative of the Hamiltonian with bond variances $s(\theta)$ is
\[
  X(\sigma) = \sum_e \dot a_e g_e \chi_e(\sigma).
\]
For $\tau, \tau' \in \{-1, 1\}^V$, we let $\E_{\tau, \tau'}$ and $\Var_{\tau, \tau'}$ denote the conditional expectation and variance of functions of $\omega$ given $(\sigma^1, \sigma^2) = (\tau, \tau')$ at the bond variances $s(\theta)$. We also set ${p_{\tau, \tau'} = \Pprob(\sigma^1 = \tau, \, \sigma^2 = \tau')}$ and
\[
  X_- = \frac{X(\tau) - X(\tau')}{2} = \xi \cdot \omega, \qquad
  \xi_e = \frac{\dot a_e}{2} \bigl( \chi_e(\tau) - \chi_e(\tau') \bigr),
\]
where the field coordinates of $\xi$ are zero.

\begin{lemma}\label{l:concavity}
The function $\Phi$ is concave on $[0, \infty)^{\binom{V}{2}}$. Its first partial derivatives are continuous on $[0, \infty)^{\binom{V}{2}}$ and satisfy
\begin{equation}\label{e:derivs}
  \partial_{s_e} \Phi = \frac{1}{2} (1 - q_e).
\end{equation}
Moreover, for all $s, s' \in [0, \infty)^{\binom{V}{2}}$, the function $\theta \mapsto \Phi((1 - \theta) s + \theta s')$ is continuously differentiable on $[0, 1]$ with derivative $\nabla \Phi((1 - \theta) s + \theta s') \cdot (s' - s)$.
\end{lemma}

\begin{proof}
Fix $e \in \binom{V}{2}$. When $s_e > 0$, the derivative of $\log Z$ in $s_e$ is $g_e \br{\chi_e} / (2 \sqrt{s_e})$. We may pass this derivative inside the expectation, and \eqref{e:derivs} then follows from \eqref{e:ibp}. The Gibbs average $\br{\chi_e}_s$ is bounded by one and continuous in $s$, and we have
\[
  |\log Z| \le N \log 2 + \sum_e \sqrt{s_e}\, |g_e| + \sum_{i \in V} |H_i|.
\]
By dominated convergence, $q_e$ and $\Phi$ are therefore continuous on the closed orthant. In particular, the right side of \eqref{e:derivs} has a limit as $s_e \to 0$, and by the mean value theorem, this limit is the right derivative of $\Phi$ at $s_e = 0$.

Next, let $s$ and $s'$ be points of the closed orthant. Since $a_e^2 = s_e(\theta)$, we have
\[
  2 a_e \dot a_e = s'_e - s_e, \qquad a_e \ddot a_e = -\dot a_e^2.
\]
We also have
\[
  \partial_\theta \log Z = \br{X}, \qquad \partial_\theta^2 \log Z = \Var_G(X) + \sum_e \ddot a_e g_e \br{\chi_e}.
\]
We may differentiate under the expectation, since on every compact subinterval of $(0, 1)$, these derivatives are bounded uniformly in $\theta$ by a polynomial in the $|g_e|$.

Using \eqref{e:ibp}, \eqref{e:derivs}, and the relations for $a_e$ above, we obtain
\begin{equation}\label{e:segderivs}
  \dot\Phi = \sum_e a_e \dot a_e (1 - q_e) = \nabla \Phi(s(\theta)) \cdot (s' - s), \qquad
  \ddot\Phi = \E\bigl[\Var_G(X)\bigr] - \sum_e \dot a_e^2 (1 - q_e)
\end{equation}
for $\theta \in (0, 1)$, where $q_e = q_e(s(\theta))$. The right side of the first identity is continuous on $[0, 1]$ by the continuity of $\nabla \Phi$, and the mean value theorem extends this identity to the endpoints, which is the last claim of the lemma.

It remains to show that $\ddot\Phi \le 0$ on $(0, 1)$. Fix $\theta \in (0, 1)$. We first show that $\E_{\tau, \tau'} X_- = 0$ for all $\tau, \tau' \in \{-1, 1\}^V$. The gauge transformation $\Tgauge_{\tau \tau'}$ is an involution with $\tau \tau' \tau = \tau'$, so it exchanges $G_\omega(\tau)$ and $G_\omega(\tau')$ and leaves their product invariant. Since it also preserves the standard Gaussian measure, \zcref{l:gauge}(a) implies that it preserves the conditional law of $\omega$ given $(\sigma^1, \sigma^2) = (\tau, \tau')$. Finally, it multiplies $g_e$ by $\chi_e(\tau \tau')$, which exchanges $X(\tau)$ and $X(\tau')$ and negates $X_-$. We conclude that $\E_{\tau, \tau'} X_- = 0$.

Since $(\chi_e(\tau) - \chi_e(\tau'))^2 = 2 (1 - \chi_e(\tau) \chi_e(\tau'))$ and the replicas $\sigma^1$ and $\sigma^2$ are independent given the disorder, we have
\[
  \E\bigl[\Var_G(X)\bigr] = \frac{1}{2} \E\Br{\bigl(X(\sigma^1) - X(\sigma^2)\bigr)^2} = 2 \sum_{\tau, \tau'} p_{\tau, \tau'} \E_{\tau, \tau'}[X_-^2], \qquad
  \sum_e \dot a_e^2 (1 - q_e) = 2 \sum_{\tau, \tau'} p_{\tau, \tau'} \norm{\xi}_2^2.
\]
Since $\E_{\tau, \tau'} X_- = 0$, it follows from \eqref{e:segderivs} and the identities above that
\begin{equation}\label{e:secondvar}
  -\ddot\Phi = 2 \sum_{\tau, \tau'} p_{\tau, \tau'} \bigl( \norm{\xi}_2^2 - \Var_{\tau, \tau'} X_- \bigr).
\end{equation}

By \zcref{l:gauge}(a), the law of $\omega$ given $(\sigma^1, \sigma^2) = (\tau, \tau')$ satisfies \eqref{e:bl} with $c = 1$. Since $X_-$ has constant gradient $\xi$, we have $\Var_{\tau, \tau'} X_- \le \norm{\xi}_2^2$, and \eqref{e:secondvar} shows that $\ddot\Phi \le 0$ on $(0, 1)$. Since $s$ and $s'$ were arbitrary, we conclude that $\Phi$ is concave on the closed orthant.
\end{proof}

We now use \eqref{e:secondvar} to bound the change of a Gibbs average along a segment of bond variances. Given a real-valued function $U$ of $n$ spin configurations, we write $\norm{U}_\infty$ for the maximum of $|U|$, and define
\[
  J_U(s) = \E\br{U(\sigma^1, \dots, \sigma^n)}_s.
\]

\begin{lemma}\label{l:spincontrol}
Let $n \ge 2$, and let $U$ be a real function of $n$ spin configurations. Then for all $s, s' \in [0, \infty)^{\binom{V}{2}}$,
\begin{equation}\label{e:spincontrol}
  |J_U(s') - J_U(s)|^2 \le n^2 (n - 1) \norm{U}_\infty^2 \, \bigl( \nabla \Phi(s) - \nabla \Phi(s') \bigr) \cdot (s' - s).
\end{equation}
\end{lemma}

\begin{proof}
Fix $s, s' \in [0, \infty)^{\binom{V}{2}}$ and $\theta \in (0, 1)$. We use the notation introduced before \zcref{l:concavity} and differentiate under the expectation as in its proof. Since $\partial_\theta G(\sigma) = G(\sigma) (X(\sigma) - \br{X})$ and $\br{U} \br{X} = \br{U X(\sigma^{n + 1})}$ for an independent replica $\sigma^{n + 1}$, we obtain
\[
  \dot J_U = \sum_{a = 1}^n \E\Br{U \bigl( X(\sigma^a) - X(\sigma^{n + 1}) \bigr)}.
\]

Fix $a \in \{1, \dots, n\}$, and condition on $(\sigma^a, \sigma^{n + 1}) = (\tau, \tau')$. The triple $(\omega, \sigma^a, \sigma^{n + 1})$ has the same law as $(\omega, \sigma^1, \sigma^2)$, and we may use the notation $p_{\tau, \tau'}$, $\E_{\tau, \tau'}$, $\Var_{\tau, \tau'}$, $X_-$, and $\xi$ for this pair. Given $\omega$, $\sigma^a$, and $\sigma^{n + 1}$, the replicas $\sigma^b$ with $b \le n$ and $b \ne a$ are independent with law $G_\omega$. Let $\psi$ be the average of $U$ over these $n - 1$ replicas, with $\sigma^a = \tau$ held fixed. Then $\psi$ is a smooth function of $\omega$, and we have
\[
  \E\Br{U \bigl( X(\sigma^a) - X(\sigma^{n + 1}) \bigr)}
  = 2 \sum_{\tau, \tau'} p_{\tau, \tau'} \E_{\tau, \tau'}[X_- \psi].
\]

Differentiating the Gibbs weights of the $n - 1$ replicas $\sigma^b$ ($b \le n$, $b \ne a$), we find that for every vector $\upsilon \in \R^{\binom{V}{2}} \times \R^V$,
\[
  \upsilon \cdot \nabla \psi
  = \Bigl\langle U \sum_{b \le n, \, b \ne a} \bigl( \upsilon \cdot \nabla_\omega \HH(\sigma^b) - \br{\upsilon \cdot \nabla_\omega \HH} \bigr) \Bigr\rangle,
\]
where the outer Gibbs average is over these $n - 1$ replicas (with $\sigma^a = \tau$ held fixed) and the inner bracket is a single-replica average. The $n - 1$ summands are independent under $G_\omega^{\otimes (n - 1)}$, have mean zero, and each have variance $\upsilon^{\mathsf T} \Sigma \upsilon$. Applying the Cauchy--Schwarz inequality, we obtain
\begin{equation}\label{e:gradpsi}
  |\upsilon \cdot \nabla \psi|^2 \le (n - 1) \norm{U}_\infty^2 \, \upsilon^{\mathsf T} \Sigma \upsilon.
\end{equation}

We now bound $\E_{\tau, \tau'}[X_- \psi]$ by applying \eqref{e:bl} to the smooth function $X_- + \psi$. Since $X_- + \psi$ has bounded gradient $\xi + \nabla \psi$, \zcref{l:gauge}(a) and \eqref{e:bl} yield
\begin{align*}
  \Var_{\tau, \tau'}(X_- + \psi)
  &\le \E_{\tau, \tau'}\bigl[ (\xi + \nabla \psi)^{\mathsf T} (\mathrm{Id} + 2 \Sigma)^{-1} (\xi + \nabla \psi) \bigr] \\
  &= \E_{\tau, \tau'}\Bigl[ \sup_\upsilon \bigl\{ 2 \upsilon \cdot \xi + 2 \upsilon \cdot \nabla \psi - \norm{\upsilon}_2^2 - 2 \upsilon^{\mathsf T} \Sigma \upsilon \bigr\} \Bigr] \\
  &\le \norm{\xi}_2^2 + \frac{1}{2} (n - 1) \norm{U}_\infty^2.
\end{align*}
The equality above is obtained by completing the square. For the second inequality, we bounded $2 \upsilon \cdot \xi - \norm{\upsilon}_2^2 \le \norm{\xi}_2^2$ and used \eqref{e:gradpsi} together with the arithmetic--geometric mean inequality to obtain $2 \upsilon \cdot \nabla \psi \le 2 \upsilon^{\mathsf T} \Sigma \upsilon + (n - 1) \norm{U}_\infty^2 / 2$.

Recall from the proof of \zcref{l:concavity} that $\E_{\tau, \tau'} X_- = 0$. The left side of the previous display is therefore equal to $\Var_{\tau, \tau'} X_- + 2 \E_{\tau, \tau'}[X_- \psi] + \Var_{\tau, \tau'} \psi$. The last term is nonnegative, which implies that
\[
  2 \E_{\tau, \tau'}[X_- \psi] \le \norm{\xi}_2^2 - \Var_{\tau, \tau'} X_- + \frac{1}{2} (n - 1) \norm{U}_\infty^2.
\]
We multiply this bound by $p_{\tau, \tau'}$ and sum over $\tau, \tau' \in \{-1, 1\}^V$ and $1 \le a \le n$. By \eqref{e:secondvar}, it follows that
\[
  2 \dot J_U \le -n \ddot\Phi + n (n - 1) \norm{U}_\infty^2, \qquad \theta \in (0, 1).
\]

By \zcref{l:concavity}, we have $\dot\Phi = \nabla \Phi(s(\theta)) \cdot (s' - s)$, and both $\nabla \Phi$ and, by dominated convergence, $J_U$ are continuous on the closed orthant. Integrating the previous inequality over $\theta \in [\eps, 1 - \eps]$ and letting $\eps \to 0$, we obtain
\[
  2 \bigl( J_U(s') - J_U(s) \bigr) \le n \bigl( \nabla \Phi(s) - \nabla \Phi(s') \bigr) \cdot (s' - s) + n (n - 1) \norm{U}_\infty^2.
\]
We apply this bound to $\varkappa U$ for $\varkappa \in \R$ and use $J_{\varkappa U} = \varkappa J_U$. The right side minus the left side is then a nonnegative quadratic polynomial in $\varkappa$, so its discriminant is nonpositive, which is \eqref{e:spincontrol}.
\end{proof}

\subsection{Permutations of the vertices}\label{s:perm}

For distinct $x, y \in V$, let $\pi$ be the transposition of $x$ and $y$. For a configuration $\sigma$, a function $U$ of $n$ configurations, and bond variances $s$, we set
\[
  \sigma^\pi = (\sigma_{\pi(i)})_{i \in V}, \qquad
  U^\pi(\sigma^1, \dots, \sigma^n) = U\bigl( (\sigma^1)^\pi, \dots, (\sigma^n)^\pi \bigr), \qquad
  s^\pi_{\{i, j\}} = s_{\{\pi(i), \pi(j)\}}.
\]
The Hamiltonian with variances $s^\pi$, evaluated at $\sigma$, coincides with the Hamiltonian with variances $s$, evaluated at $\sigma^\pi$, after the disorder is relabeled by $g_{\{i, j\}} \mapsto g_{\{\pi(i), \pi(j)\}}$ and $H_i \mapsto H_{\pi(i)}$. This relabeling preserves the law of the disorder, which gives
\[
  \Phi(s^\pi) = \Phi(s), \qquad J_U(s^\pi) = \E\br{U^\pi}_s, \qquad q_{\{i, j\}}(s^\pi) = q_{\{\pi(i), \pi(j)\}}(s),
\]
where the last identity is the case $n = 2$ and $U = \chi_{\{i, j\}}(\sigma^1) \chi_{\{i, j\}}(\sigma^2)$ of the second one. The same argument (replacing $\pi$ by $\pi^{-1}$ when $\pi$ is not an involution) shows that $\Phi$ is invariant under the permutation of the coordinates of $s$ induced by every permutation of $V$.

\begin{lemma}\label{l:upper}
Let $K$ be a variance profile on a vertex set of size $N \ge 2$. For all $t, \gamma > 0$,
\begin{equation}\label{e:upper}
  p_K(t, \gamma) \le P(t, \gamma) + \frac{t}{4} \bigl( \bar{r} - (1 - 1/N) \bigr)_+.
\end{equation}
\end{lemma}

\begin{proof}
Let $s_{\{i, j\}} = t K_{ij}$, and let $\bar s$ be the average of the $N!$ vectors obtained from $s$ by permuting $V$. Since the permutations of $V$ act transitively on $\binom{V}{2}$, every entry of $\bar s$ is the average entry $t \bar r / (N - 1)$ of $s$. The function $\Phi$ is concave by \zcref{l:concavity} and invariant under these permutations. Therefore, Jensen's inequality implies that $\Phi(s) \le \Phi(\bar s)$.

Let $s^\SK$ have all entries equal to $t / N$. This corresponds to the SK model of \zcref{l:guerra}, which states that $\Phi(s^\SK) \le N P(t, \gamma)$. By \eqref{e:derivs}, we have $0 \le \partial_{s_e} \Phi \le 1/2$ on the closed orthant. All coordinates of $\bar s - s^\SK$ equal $t (\bar r / (N - 1) - 1/N)$, and integrating the derivative from \zcref{l:concavity} along the segment from $s^\SK$ to $\bar s$ gives
\[
  \Phi(\bar s) - \Phi(s^\SK) \le \frac{1}{2} \binom{N}{2} t \Bigl( \frac{\bar r}{N - 1} - \frac{1}{N} \Bigr)_+ = \frac{N t}{4} \bigl( \bar{r} - (1 - 1/N) \bigr)_+.
\]
Since $\Phi(s) = N p_K(t, \gamma)$ and $\Phi(s) \le \Phi(\bar s)$, dividing by $N$ gives \eqref{e:upper}.
\end{proof}

\begin{proposition}\label{p:perm}
Let $K$ be a variance profile on a vertex set $V$ of size $N \ge 2$, let $t, \gamma > 0$, and let $x, y \in V$ be distinct. Then the quantity
\begin{equation}\label{e:transdef}
  D_{xy} = \sum_{j \notin \{x, y\}} (K_{xj} - K_{yj}) (Q_{xj} - Q_{yj})
\end{equation}
is nonnegative. Moreover, if $\pi$ is the transposition of $x$ and $y$, then for all $n \ge 2$ and all real functions $U$ of $n$ spin configurations,
\begin{equation}\label{e:edgecontrol}
  \big| \E\br{U} - \E\br{U^\pi} \big| \le n \norm{U}_\infty \sqrt{(n - 1) t D_{xy}}.
\end{equation}
\end{proposition}

\begin{proof}
Let $s_{\{i, j\}} = t K_{ij}$ and $s' = s^\pi$. Only the pairs $\{x, j\}$ and $\{y, j\}$ with $j \notin \{x, y\}$ change variance, and
\[
  s'_{\{x, j\}} - s_{\{x, j\}} = t (K_{yj} - K_{xj}) = s_{\{y, j\}} - s'_{\{y, j\}}.
\]
We have $q_{\{i, j\}}(s) = Q_{ij}$, $q_{\{x, j\}}(s') = Q_{yj}$, and $q_{\{y, j\}}(s') = Q_{xj}$. By \eqref{e:derivs}, we obtain
\[
  \bigl( \nabla \Phi(s) - \nabla \Phi(s') \bigr) \cdot (s' - s)
  = t \sum_{j \notin \{x, y\}} (K_{xj} - K_{yj}) (Q_{xj} - Q_{yj})
  = t D_{xy}.
\]
The left side is nonnegative, since $\Phi$ is concave by \zcref{l:concavity}. This shows that $D_{xy} \ge 0$, and \eqref{e:edgecontrol} follows from \zcref{l:spincontrol}, as $J_U(s) = \E\br{U}$ and $J_U(s') = \E\br{U^\pi}$.
\end{proof}

\section{Local identities and stability}\label{s:identities}

In this section, we prove that the local overlap array at a typical vertex asymptotically satisfies the Ghirlanda--Guerra identities, and that its law is nearly the same in the cavity system. We then use \zcref{t:classification} to conclude that the limits of these laws are of the form $\RPC(\zeta)$. We also show that the law of a single local overlap is stable under small changes of the bond amplitudes, which will be used in \zcref{s:free}. The main step is the decorrelation estimate, \zcref{l:factor}, which shows that functions of the local overlaps at a typical vertex are asymptotically uncorrelated with functions of three local fields.

Throughout this section, we fix $t, \gamma > 0$ and $C_0 \ge 1$, and $K$ denotes a variance profile on $V$ of cardinality $N$ with $\max_{i \in V} r_i \le C_0$ (or a sequence of such profiles with $N \to \infty$ when asymptotic notation is used). Let $\Lip(f)$ denote the Lipschitz constant of a map $f$ between Euclidean spaces, with respect to the Euclidean norms. We denote by $C$ a positive constant that depends only on $t$, $\gamma$, $C_0$, and, where it appears, the integer $n$, and whose value may change from one occurrence to the next. For real quantities $u_i$ and $v_i$ depending on $i \in V$ and $N$, we write $u_i \simeq v_i$ if
\[
  \lim_{N \to \infty} \frac{1}{N} \sum_{i \in V} |u_i - v_i| = 0.
\]

For an integer $n \ge 1$, let $R_i^{(n)} = (R_i^{ab})_{1 \le a < b \le n}$, whose entries lie in $[-C_0, C_0]$. For a real-valued function $F \colon [-C_0, C_0]^{\binom{n}{2}} \to \R$ (a constant if $n = 1$), we set $F_i = F(R_i^{(n)})$, where the overlaps are computed from the replicas under consideration. We regard $F$ as a function of an array through its entries $(R^{ab})_{1 \le a < b \le n}$, so that $\LL_i(F) = \E\br{F_i}$.

\subsection{Gauge-transformed local fields}\label{s:factor}

For $i \in V$, recalling the cavity field $Y_i(\sigma) = \sum_{j \ne i} J_{ij} \sigma_j$ from \zcref{s:matrix}, we call the coordinates of
\[
  \Xi_i^1 = \Bigl( H_i \sigma_i^1, \, \sigma_i^1 Y_i(\sigma^1), \, \sum_{j \in V} K_{ij} H_j \sigma_j^1 \Bigr) \in \R^3
\]
the \emph{local fields} at $i$. For a Lipschitz function $\phi \colon \R^3 \to \R$, we set $\bar\phi_i^K = \E\br{\phi(\Xi_i^1)}$. Let $a_{ij} = \sqrt{t K_{ij}}$ for $i, j \in V$, so that $J_{ij} = a_{ij} g_{ij}$.

Recall the standardized disorder $\omega = (g, H / \sqrt{\gamma})$ from \zcref{s:gauge_cond}. We index the coordinates of $y \in \R^{\binom{V}{2}} \times \R^V$ by pairs $e \in \binom{V}{2}$ and by vertices $j \in V$, and we write $y_{ij} = y_{\{i, j\}}$. The gauged disorder $\hat\omega = \Tgauge_{\sigma^1} \omega$ has coordinates $\hat\omega_{ij} = \sigma_i^1 \sigma_j^1 g_{ij}$ and $\hat\omega_j = \sigma_j^1 H_j / \sqrt{\gamma}$, and we denote its law under $\E\br{\cdot}$ by $\hat\Pprob_K$. We observe that $\Xi_i^1 = \Xi_i^K(\hat\omega)$ for the linear map
\[
  \Xi_i^K(y) = \Bigl( \sqrt{\gamma}\, y_i, \, \sum_{j \ne i} a_{ij} y_{ij}, \, \sqrt{\gamma} \sum_{j \in V} K_{ij} y_j \Bigr),
\]
and we set $\phi_K(y) = (\phi(\Xi_i^K(y)))_{i \in V}$, so that $(\bar\phi_i^K)_{i \in V} = \int \phi_K \, \dd\hat\Pprob_K$. We first verify that
\begin{equation}\label{e:lipK}
  \Lip(\phi_K) \le C \Lip(\phi).
\end{equation}
By linearity of $\Xi_i^K$, it suffices to bound $\sum_i \norm{\Xi_i^K(y)}_2^2$ by a constant multiple of $\norm{y}_2^2$. The bound for the first coordinates is immediate. For the second, we apply the Cauchy--Schwarz inequality in each row, using $\sum_j a_{ij}^2 = t r_i \le t C_0$ and the fact that each pair appears in two rows. The bound for the third coordinates follows from $\norm{K}_\op \le C_0$, which holds by the Schur test since the row sums of $K$ are at most $C_0$. This establishes \eqref{e:lipK}.

\begin{lemma}\label{l:factor}
Let $n \ge 2$. For every Lipschitz function $F$ on $[-C_0, C_0]^{\binom{n}{2}}$ and every Lipschitz function $\phi \colon \R^3 \to \R$,
\begin{equation}\label{e:factor}
  \frac{1}{N} \sum_{i \in V} \big| \E\br{(F_i - \LL_i(F)) \, \phi(\Xi_i^1)} \big| \le C \Lip(F) \Lip(\phi) \sqrt{b(K)}.
\end{equation}
\end{lemma}

\begin{proof}
Choose signs $\eps_i \in \{-1, 1\}$ such that $\eps_i \E\br{(F_i - \LL_i(F)) \, \phi(\Xi_i^1)} = |\E\br{(F_i - \LL_i(F)) \, \phi(\Xi_i^1)}|$ for all $i \in V$. Let $\Ssemi$ be the set of families $\eta = (\eta^{ab})_{1 \le a < b \le n}$ of sign vectors $\eta^{ab} \in \{-1, 1\}^V$. For $\eta \in \Ssemi$, $i \in V$, and $y \in \R^{\binom{V}{2}} \times \R^V$, we set
\[
  F_i(\eta) = F\bigl( ((K \eta^{ab})_i)_{a < b} \bigr), \qquad
  X_\eta(y) = \sum_{i \in V} \eps_i F_i(\eta) \bigl( \phi_K(y)_i - \bar\phi_i^K \bigr),
\]
where $F_i(\eta)$ is defined since $|(K \eta^{ab})_i| \le r_i \le C_0$. Each $X_\eta$ is Lipschitz and, by the definition of $\bar\phi_i^K$, centered under $\hat\Pprob_K$.

Let $u = (u^{ab})_{a < b}$ be the family of spin products $u^{ab} = (\sigma_i^a \sigma_i^b)_{i \in V}$. We have $(K u^{ab})_i = R_i^{ab}$ because $K$ has zero diagonal, and hence $F_i(u) = F_i$. Since also $\phi(\Xi_i^1) = \phi_K(\hat\omega)_i$ and $\E\br{(F_i - \LL_i(F)) \, \phi(\Xi_i^1)} = \E\br{F_i (\phi(\Xi_i^1) - \bar\phi_i^K)}$, summing over $i \in V$ with the signs $\eps_i$ gives
\begin{equation}\label{e:tomax}
  \sum_{i \in V} \big| \E\br{(F_i - \LL_i(F)) \, \phi(\Xi_i^1)} \big| = \E\br{X_u(\hat\omega)} \le \int \max_{\eta \in \Ssemi} X_\eta \, \dd\hat\Pprob_K.
\end{equation}

Let $z^{ab}$, $1 \le a < b \le n$, be independent standard Gaussian vectors in $\R^V$, and set
\[
  \mathcal{Z}_\eta = \Lip(\phi_K) \Lip(F) \sum_{a < b} z^{ab} \cdot K \eta^{ab}, \qquad \eta \in \Ssemi.
\]
Let $\eta, \eta' \in \Ssemi$. The Cauchy--Schwarz inequality bounds $\Lip(X_\eta - X_{\eta'})$ by $\Lip(\phi_K)$ times the Euclidean norm of $(F_i(\eta) - F_i(\eta'))_{i \in V}$, and the Lipschitz property of $F$ yields
\[
  \Lip(X_\eta - X_{\eta'})^2 \le \Lip(\phi_K)^2 \Lip(F)^2 \sum_{a < b} \norm{K (\eta^{ab} - \eta'^{ab})}_2^2 = \E\bigl[ (\mathcal{Z}_\eta - \mathcal{Z}_{\eta'})^2 \bigr].
\]
By \zcref{l:gauge}, the negative logarithm of the density of $\hat\Pprob_K$ has Hessian at least $\mathrm{Id}$. By \cite[Theorem~5.2.11]{Vershynin}, the sub-Gaussian norm of $X_\eta(\hat\omega) - X_{\eta'}(\hat\omega)$ is therefore bounded by an absolute constant times the $L^2$ norm of $\mathcal{Z}_\eta - \mathcal{Z}_{\eta'}$. Applying Talagrand's comparison inequality \cite[Corollary~8.5.6]{Vershynin} to the centered process $(X_\eta(\hat\omega))_{\eta \in \Ssemi}$ and the Gaussian process $\mathcal{Z}$, we find that the right side of \eqref{e:tomax} is bounded by an absolute constant times the expected maximum of $\mathcal{Z}$.

Since $K$ is symmetric, the maximum of $\mathcal{Z}_\eta$ over $\eta$ is attained by choosing each $\eta^{ab}$ to have the signs of the coordinates of $K z^{ab}$, and $(K z^{ab})_i$ is a centered Gaussian of variance $b_i$. We obtain
\[
  \E\Bigl[ \max_{\eta \in \Ssemi} \mathcal{Z}_\eta \Bigr] = \Lip(\phi_K) \Lip(F) \sum_{a < b} \E \norm{K z^{ab}}_1 \le \binom{n}{2} \Lip(\phi_K) \Lip(F) \sum_{i \in V} b_i^{1/2}.
\]
Together with the bound $\sum_i b_i^{1/2} \le N \sqrt{b(K)}$, which follows from the Cauchy--Schwarz inequality, and \eqref{e:lipK}, this implies \eqref{e:factor}.
\end{proof}

We next show that the local-field averages $\bar\phi_i^K$ are stable under small perturbations of the bond amplitudes. Let $\widetilde K$ be a second variance profile on $V$ for each $N$, set $\tilde a_{ij} = \sqrt{t \widetilde K_{ij}}$ and $\Delta_{ij} = \tilde a_{ij} - a_{ij}$ for $i, j \in V$, and let $\norm{\Delta}_2$ be the Euclidean norm of $(\Delta_e)_{e \in \binom{V}{2}}$, where $\Delta_e = \Delta_{ij}$ for $e = \{i, j\}$. A tilde on a quantity of \zcref{s:matrix} or of this section denotes the same quantity for $\widetilde K$, as in $\tilde r_i$, $\widetilde Q_{ij}$, and $\widetilde\LL_i$, except that quantities with the profile as an argument or index are written with $\widetilde K$ in place of $K$, as in $b(\widetilde K)$ and $\hat\Pprob_{\widetilde K}$. Several statements below assume that
\begin{equation}\label{e:twoprofiles}
  K \text{ and } \widetilde K \text{ satisfy \eqref{e:K} with the same constant } C_0, \qquad \norm{\Delta}_2^2 = o(N).
\end{equation}

\begin{lemma}\label{l:stable}
Suppose that \eqref{e:twoprofiles} holds. Then $\bar\phi_i^K \simeq \bar\phi_i^{\widetilde K}$ for every Lipschitz function $\phi \colon \R^3 \to \R$.
\end{lemma}

\begin{proof}
We interpolate between the two profiles. For $\theta \in [0, 1]$, consider the model with bond amplitudes $a_e + \theta \Delta_e$ (that is, with bond variances $s_e = (a_e + \theta \Delta_e)^2$) and the same fields. Let $G_\theta$ be its Gibbs measure and $\E_\theta\br{\cdot}$ the corresponding joint expectation. We write $\hat\Pprob_\theta$ for the law of $\hat\omega = \Tgauge_{\sigma^1} \omega$ in this model. In particular, we have $\hat\Pprob_0 = \hat\Pprob_K$ and $\hat\Pprob_1 = \hat\Pprob_{\widetilde K}$.

We first show that
\begin{equation}\label{e:stablestep}
  \Big\| \int \phi_K \, \dd\hat\Pprob_{\widetilde K} - (\bar\phi_i^K)_{i \in V} \Big\|_2 \le \Lip(\phi_K) \norm{\Delta}_2.
\end{equation}
Since $(\bar\phi_i^K)_{i \in V} = \int \phi_K \, \dd\hat\Pprob_0$, it suffices to bound the derivative of $\int \upsilon \cdot \phi_K \, \dd\hat\Pprob_\theta$ in $\theta$ for every unit vector $\upsilon \in \R^V$. We extend $\Delta$ by zero to the field coordinates. The bond coordinates of $\Tgauge_\sigma \omega$ are $\chi_e(\sigma) g_e$, and the derivative of the Hamiltonian in $\theta$ at a configuration $\sigma$ is therefore $\Delta \cdot \Tgauge_\sigma \omega$. Differentiating the Gibbs weights, we obtain
\[
  \frac{\dd}{\dd\theta} \int \upsilon \cdot \phi_K \, \dd\hat\Pprob_\theta = \E\Bigl[ \Cov_{G_\theta}\bigl( \upsilon \cdot \phi_K(\Tgauge_\sigma \omega), \, \Delta \cdot \Tgauge_\sigma \omega \bigr) \Bigr],
\]
where the covariance is over a configuration $\sigma$ sampled from $G_\theta$ for fixed $\omega$.

When $\sigma$ is sampled in this way, the law of $\Tgauge_\sigma \omega$ is $\hat\Pprob_\theta$, which satisfies \eqref{e:bl} with $c = 1$ by \zcref{l:gauge}. The two functions in the covariance therefore have variance at most $\Lip(\phi_K)^2$ and $\norm{\Delta}_2^2$ under $\E_\theta\br{\cdot}$. By the law of total variance, the same bounds hold for their expected Gibbs variances. Using the Cauchy--Schwarz inequality, we see that the derivative is at most $\Lip(\phi_K) \norm{\Delta}_2$ in absolute value, and \eqref{e:stablestep} follows by integrating over $\theta \in [0, 1]$.

It remains to replace $\phi_K$ by $\phi_{\widetilde K}$ under the law $\hat\Pprob_{\widetilde K}$. Suppose that $\hat\omega$ has this law, and let $d_i$ be the Euclidean norm of $(\Delta_{ij})_{j \in V}$, so that the sum of $d_i^2$ over $i \in V$ is $2 \norm{\Delta}_2^2$. We need to bound the difference $\Xi_i^{\widetilde K}(\hat\omega) - \Xi_i^K(\hat\omega)$. The first coordinate of this difference is $0$. Since $\widetilde K_{ij} - K_{ij} = t^{-1} \Delta_{ij} (\tilde a_{ij} + a_{ij})$, the other two coordinates are
\[
  \sum_{j \ne i} \Delta_{ij} \hat\omega_{ij}, \qquad \frac{\sqrt{\gamma}}{t} \sum_{j \in V} \Delta_{ij} (\tilde a_{ij} + a_{ij}) \hat\omega_j.
\]

The first of these has variance bounded by $d_i^2$, by \eqref{e:bl}. Applying \eqref{e:ibp} with $s_e = t \widetilde K_{ij}$, we see that its mean is the sum of $\Delta_{ij} \tilde a_{ij} (1 - \widetilde Q_{ij})$ over $j \ne i$, and the Cauchy--Schwarz inequality bounds the square of this mean by $t C_0 d_i^2$. For the third coordinate of $\Xi_i^{\widetilde K}(\hat\omega) - \Xi_i^K(\hat\omega)$, note that $\hat\omega_j^2 = H_j^2 / \gamma$ does not depend on $\sigma^1$ and hence has mean $1$ under $\hat\Pprob_{\widetilde K}$. Using the Cauchy--Schwarz inequality, $(\tilde a_{ij} + a_{ij})^2 \le 2 t (\widetilde K_{ij} + K_{ij})$, and $r_i, \tilde r_i \le C_0$, we see that the second moment of this coordinate is at most $4 \gamma C_0 d_i^2 / t$. Combining the second-moment bounds for both coordinates via Jensen's inequality and the Lipschitz property of $\phi$, and summing over $i \in V$, we obtain
\[
  \sum_{i \in V} \Big| \int \bigl( \phi(\Xi_i^{\widetilde K}) - \phi(\Xi_i^K) \bigr) \, \dd\hat\Pprob_{\widetilde K} \Big|^2 \le C \Lip(\phi)^2 \norm{\Delta}_2^2.
\]
Using \eqref{e:stablestep}, \eqref{e:lipK}, and the triangle inequality, we find that the Euclidean norm of $(\bar\phi_i^K - \bar\phi_i^{\widetilde K})_{i \in V}$ is at most $C \Lip(\phi) \norm{\Delta}_2 = o(N^{1/2})$. The lemma now follows from the Cauchy--Schwarz inequality.
\end{proof}

\subsection{Shifting the disorder}\label{s:typical}

In this subsection, we prove the Ghirlanda--Guerra identities for the local overlap laws at a typical vertex, following the argument outlined in \zcref{s:strategy}. We will shift the disorder in a direction that depends on the first replica. At a given vertex $i$, the shift is chosen to leave the Hamiltonian at a configuration $\sigma$ unchanged whenever $\sigma_i = \sigma_i^1$.

Fix $\lambda \in \R$ and $i \in V$. In this subsection, the constants $C$ may also depend on $\lambda$. We define
\[
  S = \frac{1}{2} \Bigl( \frac{\Xi_{i, 3}^1}{\gamma} - \frac{\Xi_{i, 2}^1}{t} \Bigr), \qquad
  \varpi_i = \frac{r_i}{4 t} + \frac{b_i}{4 \gamma},
\]
where $\Xi_{i, 1}^1$, $\Xi_{i, 2}^1$, and $\Xi_{i, 3}^1$ are the coordinates of $\Xi_i^1$. For fixed replicas, $\varpi_i$ is the variance of $S$, and $\e^{\lambda S - \lambda^2 \varpi_i / 2}$ is the factor in the Cameron--Martin formula for the shift described in \zcref{s:strategy}. For $a \ge 2$, let $\iota_a$ be the indicator of the event $\{\sigma_i^a \ne \sigma_i^1\}$. Let $\varrho$ be the average of $\e^{\lambda \iota_2 R_i^{12}}$ over the replica $\sigma^2$, with the disorder and $\sigma^1$ held fixed. Since $|R_i^{12}| \le C_0$, we have $\e^{-|\lambda| C_0} \le \varrho \le \e^{|\lambda| C_0}$. We suppress the dependence of $S$ and $\iota_a$ on $i$, and that of $\varrho$ on $i$ and $\lambda$.

\begin{lemma}\label{l:shift}
Let $n \ge 1$, let $F$ be a bounded measurable function on $[-C_0, C_0]^{\binom{n}{2}}$, and let $\psi \colon \R \to \R$ be a bounded measurable function. Then
\begin{equation}\label{e:shift}
  \E\Br{F_i \, \psi(\Xi_{i, 1}^1) \, \e^{\lambda S}}
  = \e^{\lambda^2 \varpi_i / 2} \, \E\Bigl\langle F_i \, \psi(\Xi_{i, 1}^1) \, \varrho^{-n} \prod_{a = 2}^n \e^{\lambda \iota_a R_i^{1a}} \Bigr\rangle.
\end{equation}
Further, $\E\br{\e^{2 \lambda S}} \le C$.
\end{lemma}

\begin{proof}
The left side of \eqref{e:shift} is the sum over $\sigma^1, \dots, \sigma^n \in \{-1, 1\}^V$ of the expectations
\[
  \E\Bigl[ F_i \, \psi(H_i \sigma_i^1) \, \e^{\lambda S} \prod_{a = 1}^n G(\sigma^a) \Bigr].
\]
In each of these terms, the configurations are deterministic. Therefore, $F_i$ is a constant, and $S$ is a linear function of the couplings $J_{ij}$ and the fields $H_j$ with $j \ne i$. We have
\[
  \Cov(H_j, S) = \frac{1}{2} K_{ij} \sigma_j^1, \qquad
  \Cov(J_{ij}, S) = -\frac{1}{2} K_{ij} \sigma_i^1 \sigma_j^1, \qquad
  \Var(S) = \frac{1}{4} \sum_{j \ne i} \Bigl( \frac{K_{ij}^2}{\gamma} + \frac{K_{ij}}{t} \Bigr) = \varpi_i.
\]
By the Cameron--Martin formula, we can remove the factor $\e^{\lambda S}$ from the expectation if we multiply by $\e^{\lambda^2 \varpi_i / 2}$ and replace $H_j$ and $J_{ij}$ by
\[
  H_j + \frac{\lambda}{2} K_{ij} \sigma_j^1 \qquad \text{and} \qquad J_{ij} - \frac{\lambda}{2} K_{ij} \sigma_i^1 \sigma_j^1
\]
for all $j \ne i$.

This replacement does not change $H_i$, and it increases the Hamiltonian at a configuration $\sigma$ by
\[
  \frac{\lambda}{2} \bigl( 1 - \sigma_i^1 \sigma_i \bigr) \sum_{j \ne i} K_{ij} \sigma_j^1 \sigma_j
  = \lambda \one_{\{\sigma_i \ne \sigma_i^1\}} \sum_{j \ne i} K_{ij} \sigma_j^1 \sigma_j.
\]
The right side is zero for $\sigma = \sigma^1$ and equal to $\lambda \iota_a R_i^{1a}$ for $\sigma = \sigma^a$ with $a \ge 2$. The partition function is multiplied by $\varrho$, and the product of the weights $G(\sigma^a)$ is therefore multiplied by $\varrho^{-n} \prod_{a = 2}^n \e^{\lambda \iota_a R_i^{1a}}$. The identity \eqref{e:shift} now follows by summing over $\sigma^1, \dots, \sigma^n$.

To prove the last claim, we apply \eqref{e:shift} with $n = 1$, $F = \psi = 1$, and $2 \lambda$ in place of $\lambda$. The right side is then bounded by a constant, since $\varpi_i \le C$ and the corresponding variable $\varrho$ is at least $\e^{-2 |\lambda| C_0}$.
\end{proof}

We now introduce a function of the first local field that makes it unlikely for two replicas to disagree at $i$. For $h \ge 1$, let $\Psi_h$ be the multiple of the function $x \mapsto (1 - |x - h|)_+$ on $\R$ such that $\E[\Psi_h(H_i)] = 1$. We set $\kappa = \e^{-2h}$ and
\[
  \Theta_i = \E\br{\Psi_h(-\Xi_{i, 1}^1)}.
\]
In the proof of \zcref{l:approx_gg}, this expectation will appear as a common factor of the terms of first order in $\kappa$, and we will divide by it at the end.
When $\Psi_h(\Xi_{i, 1}^1) \ne 0$, the field $H_i$ is within distance $1$ of $h \sigma_i^1$. The next lemma shows that each replica that disagrees with $\sigma^1$ at $i$ then costs a factor of order $\kappa$.

\begin{lemma}\label{l:rare}
There exists a constant $C > 0$ (independent of $h$) such that for all $h \ge 1$ and $i \in V$,
\[
  C^{-1} \kappa \le \Theta_i \le C \kappa, \qquad
  \E\br{\Psi_h(\Xi_{i, 1}^1) \, \iota_2} \le C \kappa,
\]
and
\[
  \E\br{\Psi_h(\Xi_{i, 1}^1) \, \iota_2 \iota_3} \le C \kappa^2, \qquad
  \E\br{\Psi_h(-\Xi_{i, 1}^1) \, (1 - \iota_2)} \le C \kappa^2.
\]
\end{lemma}

\begin{proof}
Let $\tau$ be the configuration with $\tau_i = -1$ and $\tau_j = 1$ for $j \ne i$. Recalling the gauge transformation $\Tgauge_\tau$ from \zcref{s:gauge_cond}, we observe that the map $(\omega, \sigma^1, \sigma^2, \dots) \mapsto (\Tgauge_\tau \omega, \tau \sigma^1, \tau \sigma^2, \dots)$ preserves the joint law under $\E\br{\cdot}$. It negates $H_i$, the couplings $g_{ij}$ incident to $i$, and the spins at $i$, and it leaves $\Xi_i^1$ and the indicators $\iota_a$ unchanged. The expectations in the lemma are therefore equal to twice their restrictions to the event $\{\sigma_i^1 = 1\}$, and also to twice their restrictions to $\{\sigma_i^1 = -1\}$.

Let $p$ be the probability of $\{\sigma_i = -1\}$ under $G$. Using the first event for the functions of $\Xi_{i, 1}^1$ and the second for the functions of $-\Xi_{i, 1}^1$, we have
\begin{gather*}
  \Theta_i = 2 \E[\Psi_h(H_i) \, p], \qquad
  \E\br{\Psi_h(\Xi_{i, 1}^1) \, \iota_2} = 2 \E[\Psi_h(H_i) \, p (1 - p)], \\
  \E\br{\Psi_h(\Xi_{i, 1}^1) \, \iota_2 \iota_3} = 2 \E[\Psi_h(H_i) \, p^2 (1 - p)], \qquad
  \E\br{\Psi_h(-\Xi_{i, 1}^1) \, (1 - \iota_2)} = 2 \E[\Psi_h(H_i) \, p^2].
\end{gather*}
It suffices to bound $\E[\Psi_h(H_i) \, p]$ from above and below, and $\E[\Psi_h(H_i) \, p^2]$ from above.

Recall that $\HH_K(\sigma) = \HH_K^{(i)}(\sigma) + \sigma_i (H_i + Y_i(\sigma))$. Summing the Gibbs weights over the spins in $V \setminus \{i\}$, we obtain
\[
  p = \frac{\e^{-2 H_i} X}{1 + \e^{-2 H_i} X}, \qquad
  X = \frac{\br{\e^{-Y_i}}^{(i)}}{\br{\e^{Y_i}}^{(i)}},
\]
where $X$ is independent of $H_i$. We have $|H_i - h| \le 1$ when $\Psi_h(H_i) \ne 0$, and in this case
\[
  \e^{-2} \kappa \le \e^{-2 H_i} \le \e^2 \kappa, \qquad p \le \e^2 \kappa X.
\]

For the upper bounds, it remains to show that $\E[X^2] \le C$. The Cauchy--Schwarz inequality gives $\br{\e^{Y_i}}^{(i)} \br{\e^{-Y_i}}^{(i)} \ge 1$, and therefore
\[
  \E[X^2] \le \E\Bigl[ \bigl( \br{\e^{-Y_i}}^{(i)} \bigr)^4 \Bigr]
  = \E\Bigl\langle \exp\Bigl( -\sum_{a = 1}^4 Y_i(\sigma^a) \Bigr) \Bigr\rangle^{(i)}
  \le \e^{8 t C_0}.
\]
In the last inequality, we used the fact that the exponent is a centered Gaussian of variance at most $16 t C_0$ conditionally on the cavity disorder and the cavity replicas, which do not involve the couplings $J_{ij}$.

To prove the lower bound, observe that changing the signs of all couplings $g_{ij}$ with $j \ne i$ preserves the law of the disorder and replaces $X$ by $X^{-1}$. This implies that $X \ge 1$ with probability at least $1/2$. When $X \ge 1$ and $\Psi_h(H_i) \ne 0$, we have
\[
  p \ge \frac{\e^{-2} \kappa}{1 + \e^{-2} \kappa} \ge \frac{\kappa}{2 \e^2}.
\]
Using the independence of $X$ and $H_i$ and the fact that $\E[\Psi_h(H_i)] = 1$, we conclude that $\Theta_i \ge \kappa / (2 \e^2)$.
\end{proof}

\begin{lemma}\label{l:approx_gg}
Suppose that \eqref{e:K} holds. For every $n \ge 1$ and every Lipschitz function $F$ on $[-C_0, C_0]^{\binom{n}{2}}$,
\begin{equation}\label{e:plusminus}
  \LL_i(F) \simeq \LL_i^{(i)}(F).
\end{equation}
For a continuous function $f$ on $[-C_0, C_0]$ and $a \in \N$, write $f_a = f(R^{1a})$. For every $n \ge 2$, every Lipschitz function $F$ on $[-C_0, C_0]^{\binom{n}{2}}$, and every continuous function $f$ on $[-C_0, C_0]$,
\begin{equation}\label{e:approx_gg}
  n \LL_i(F f_{n + 1}) \simeq \LL_i(F) \LL_i(f_2) + \sum_{a = 2}^n \LL_i(F f_a).
\end{equation}
If \eqref{e:twoprofiles} holds, then for every continuous function $f$ on $[-C_0, C_0]$,
\begin{equation}\label{e:stabletwo}
  \LL_i(f_2) \simeq \widetilde\LL_i(f_2).
\end{equation}
\end{lemma}

\begin{proof}
Fix $h \ge 1$. In this proof, the constants $C$ may also depend on $F$, but they do not depend on $h$. We write $\Psi_h = \Psi_h(\Xi_{i, 1}^1)$ inside expectations.

We begin with \eqref{e:plusminus}, where we may assume that $n \ge 2$ (since $F$ is constant when $n = 1$). Let $G_\circ$ be the conditional law under $G$ of the spins on $V \setminus \{i\}$, given that $\sigma_i = 1$, and let $\br{\cdot}_\circ$ denote expectation under $G_\circ$ and its products. Recall that the cavity field $Y_i(\sigma)$ is the sum of $J_{ij} \sigma_j$ over $j \ne i$. This shows that $G_\circ$ is the Gibbs measure of the cavity system at $i$ with each field $H_j$ replaced by $H_j' = H_j + J_{ij}$. In particular, $G_\circ$ is independent of $H_i$.

By the symmetry used in the proof of \zcref{l:rare}, we have
\[
  \E\br{F_i \Psi_h} = 2 \E\Br{F_i \Psi_h(H_i) \one_{\{\sigma_i^1 = 1\}}}.
\]
\zcref[S]{l:rare} shows that we may restrict the right side to the event that $\sigma_i^a = 1$ for all $a \le n$, with an error of at most $C \kappa$. Given the disorder, this event has probability $(1 - p)^n$, where $p$ is the probability of $\{\sigma_i = -1\}$ under $G$, and the restrictions of the replicas to $V \setminus \{i\}$ are then independent samples from $G_\circ$. Using $\E[\Psi_h(H_i)] = 1$ and the bound on $\Theta_i = 2 \E[\Psi_h(H_i) \, p]$ from \zcref{l:rare}, we find
\[
  \big| \E\br{F_i \Psi_h} - 2 \E\br{F_i}_\circ \big| \le C \kappa, \qquad
  \big| \E\br{\Psi_h} - 2 \big| \le C \kappa,
\]
where the second bound is the case $F = 1$ of the first. \zcref[S]{l:factor} implies that $\E\br{F_i \Psi_h} \simeq \LL_i(F) \, \E\br{\Psi_h}$. Combining these relations, and letting $N \to \infty$ and then $h \to \infty$, we obtain $\E\br{F_i}_\circ \simeq \LL_i(F)$.

To compare $\E\br{F_i}_\circ$ with $\LL_i^{(i)}(F) = \E\br{F_i}^{(i)}$, note that the fields $H_j' \sim \mathcal N(0, \gamma + t K_{ij})$ are independent of one another and of the cavity couplings. Using $c - \log(1 + c) \le c^2 / 2$ for $c \ge 0$, we find that the relative entropy of the law of $(H_j')_{j \ne i}$ with respect to that of $(H_j)_{j \ne i}$ is
\[
  \frac{1}{2} \sum_{j \ne i} \Bigl( \frac{t K_{ij}}{\gamma} - \log\Bigl( 1 + \frac{t K_{ij}}{\gamma} \Bigr) \Bigr) \le \frac{t^2 b_i}{4 \gamma^2}.
\]
Pinsker's inequality yields $|\E\br{F_i}_\circ - \LL_i^{(i)}(F)| \le C b_i^{1/2}$, and the average of $b_i^{1/2}$ over $i \in V$ is bounded by $b(K)^{1/2}$, which tends to zero by \eqref{e:K}. This completes the proof of \eqref{e:plusminus}.

Next, we prove \eqref{e:approx_gg} and \eqref{e:stabletwo} for the functions $f(q) = \e^{\lambda q} - 1$, where $\lambda \in \R$ is also the parameter in \zcref{l:shift}. For $n \ge 1$ and a Lipschitz function $F$ on $[-C_0, C_0]^{\binom{n}{2}}$, we set
\[
  E_i(F) = \E\Br{F_i \Psi_h \bigl( \e^{\lambda S - \lambda^2 \varpi_i / 2} - 1 \bigr)}
  = \E\Bigl\langle F_i \Psi_h \Bigl( \varrho^{-n} \prod_{a = 2}^n \e^{\lambda \iota_a R_i^{1a}} - 1 \Bigr) \Bigr\rangle,
\]
where the second equality is \zcref{l:shift}.

We compute $E_i(F)$ in two ways, by expanding the last expression to first order in $\kappa$ and by applying \zcref{l:factor} to the first one. We begin with the expansion. By the definition of $f$, we have $\e^{\lambda \iota_a R_i^{1a}} = 1 + \iota_a f(R_i^{1a})$, and $\varrho - 1$ is the average of $\iota_{n + 1} f(R_i^{1, n + 1})$ over $\sigma^{n + 1}$. We expand the product above in these variables. After $(\varrho - 1)^2$ is written as an average over two additional replicas, every term of second or higher order is bounded by a constant times an average of $\iota_a \iota_b$ with $a \ne b$. These terms contribute at most $C \kappa^2$ by \zcref{l:rare}, and we obtain
\begin{equation}\label{e:firstorder}
  \Big| E_i(F) - \sum_{a = 2}^n \E\br{F_i \Psi_h \iota_a f(R_i^{1a})} + n \E\br{F_i \Psi_h \iota_{n + 1} f(R_i^{1, n + 1})} \Big| \le C \kappa^2.
\end{equation}

Let $2 \le a \le n + 1$. Recall that $\Xi_{i, 1}^1 = H_i \sigma_i^1$, which is equal to $-H_i \sigma_i^a$ when $\iota_a = 1$. We therefore have
\[
  \E\br{F_i \Psi_h \iota_a f(R_i^{1a})} = \E\br{F_i \Psi_h(-H_i \sigma_i^a) \, \iota_a f(R_i^{1a})}.
\]
Exchanging the replicas $1$ and $a$ in \zcref{l:rare}, we see that the factor $\iota_a$ can be removed from the right side with an error of at most $C \kappa^2$. The remaining expectation contains a Lipschitz function of the first local field, computed with $\sigma^a$ in place of $\sigma^1$, and a Lipschitz function of the overlaps of $n + 1$ replicas. Using \zcref{l:factor} and the exchangeability of the replicas, we have
\[
  \E\br{F_i \Psi_h(-H_i \sigma_i^a) f(R_i^{1a})} \simeq \Theta_i \LL_i(F f_a).
\]
Inserting this into \eqref{e:firstorder}, we find
\begin{equation}\label{e:Eexpand}
  \limsup_{N \to \infty} \frac{1}{N} \sum_{i \in V} \Big| E_i(F) - \Theta_i \Bigl( \sum_{a = 2}^n \LL_i(F f_a) - n \LL_i(F f_{n + 1}) \Bigr) \Big| \le C \kappa^2.
\end{equation}

For the second computation, we show that
\begin{equation}\label{e:Efactor}
  E_i(F) \simeq \LL_i(F) E_i(1).
\end{equation}
This is trivial for $n = 1$. For $n \ge 2$, it would follow from \zcref{l:factor} if $\e^{\lambda S}$ were replaced by $\min(\e^{\lambda S}, A)$ for a constant $A > 0$, since $\Psi_h \min(\e^{\lambda S}, A)$ is the same Lipschitz function of $\Xi_i^1$ for all $i \in V$, and $\e^{-\lambda^2 \varpi_i / 2} \le 1$. The error from this replacement is bounded by $A^{-1} \E\br{\e^{2 \lambda S}}$ times a constant depending on $h$, and \zcref{l:shift} shows that it tends to zero as $A \to \infty$, uniformly in $i$ and $N$. This proves \eqref{e:Efactor}.

Let $n \ge 2$. Applying \eqref{e:Eexpand} to $F$ and to the constant function $1$ (with $n = 1$), and using \eqref{e:Efactor}, we find
\[
  \limsup_{N \to \infty} \frac{1}{N} \sum_{i \in V} \Theta_i \Big| n \LL_i(F f_{n + 1}) - \LL_i(F) \LL_i(f_2) - \sum_{a = 2}^n \LL_i(F f_a) \Big| \le C \kappa^2.
\]
Recall that $\Theta_i \ge C^{-1} \kappa$ by \zcref{l:rare}. If we omit the factor $\Theta_i$, the same bound therefore holds with $C \kappa$ on the right side, and the left side is then independent of $h$. Letting $h \to \infty$, we obtain \eqref{e:approx_gg}.

To prove \eqref{e:stabletwo}, suppose that \eqref{e:twoprofiles} holds. Then \zcref{l:stable} implies that $\Theta_i \simeq \widetilde\Theta_i$, and the truncation used for \eqref{e:Efactor} shows that $E_i(1) \simeq \widetilde E_i(1)$. Here we also used that $\varpi_i \simeq 1 / (4t) \simeq \widetilde\varpi_i$, by \eqref{e:K} for the two profiles. Applying \eqref{e:Eexpand} with $F = 1$ and $n = 1$ to $K$ and to $\widetilde K$, we have
\[
  \limsup_{N \to \infty} \frac{1}{N} \sum_{i \in V} \Theta_i \big| \LL_i(f_2) - \widetilde\LL_i(f_2) \big| \le C \kappa^2,
\]
and \eqref{e:stabletwo} follows in the same way as \eqref{e:approx_gg}.

Finally, both sides of \eqref{e:approx_gg} and of \eqref{e:stabletwo} are linear in $f$ and bounded by a constant multiple of $\sup |f|$, and they are equal when $f$ is constant. The linear combinations of the functions $q \mapsto \e^{\lambda q}$, $\lambda \in \R$, are dense in the continuous functions on $[-C_0, C_0]$ with the supremum norm, by the Stone--Weierstrass theorem. This extends \eqref{e:approx_gg} and \eqref{e:stabletwo} to all continuous $f$.
\end{proof}

\subsection{The law at a uniform vertex}\label{s:uniformvertex}

Let $\M([-C_0, C_0]^{\N \times \N})$ be the space of Borel probability measures on $[-C_0, C_0]^{\N \times \N}$ with the weak topology, which is compact and metrizable. It contains the laws $\LL_i$ and $\LL_i^{(i)}$.

\begin{proposition}\label{p:class}
Suppose that \eqref{e:K} holds, and let $i$ be a uniformly random vertex of $V$. Every subsequence has a further subsequence along which the random pair $(\LL_i, \LL_i^{(i)})$ converges in distribution. For every such limit $(\Lambda_\infty, \Lambda_\infty^{\mathrm c})$, there exists a random $\zeta \in \M$ such that $\Lambda_\infty = \Lambda_\infty^{\mathrm c} = \RPC(\zeta)$ almost surely.
\end{proposition}

\begin{proof}
The first claim follows from Prokhorov's theorem. Let $(\Lambda_\infty, \Lambda_\infty^{\mathrm c})$ be a limit along a subsequence. We will use the following fact twice. Let $\Upsilon \ge 0$ be a continuous function on $\M([-C_0, C_0]^{\N \times \N})^2$ such that the average of $\Upsilon(\LL_i, \LL_i^{(i)})$ over $i \in V$ tends to zero. Then
\begin{equation}\label{e:limitzero}
  \Upsilon(\Lambda_\infty, \Lambda_\infty^{\mathrm c}) = 0 \qquad \text{almost surely},
\end{equation}
since $\E[\Upsilon(\Lambda_\infty, \Lambda_\infty^{\mathrm c})]$ is the limit of these averages along the subsequence.

The laws of Gram--de Finetti arrays form a closed set, since the Gram--de Finetti conditions are preserved by weak limits. This set contains $\LL_i$ and $\LL_i^{(i)}$, and by the portmanteau theorem, it almost surely contains $\Lambda_\infty$ and $\Lambda_\infty^{\mathrm c}$. The function $(\Lambda, \Lambda') \mapsto \Lambda(|R^{11} - 1|) + \Lambda'(|R^{11} - 1|)$ is continuous and takes the value $2 |r_i - 1|$ at $(\LL_i, \LL_i^{(i)})$. As the average of $|r_i - 1|$ over $i \in V$ is at most $\delta(K)^{1/2} \to 0$, \eqref{e:limitzero} implies that $R^{11} = 1$ almost surely under $\Lambda_\infty$ and $\Lambda_\infty^{\mathrm c}$, and all diagonal entries are $1$ by exchangeability.

Next, let $n \ge 2$, and consider polynomials $F$ and $f$ with rational coefficients in $\binom{n}{2}$ variables and in one variable, respectively. The functions
\[
  (\Lambda, \Lambda') \mapsto |\Lambda(F) - \Lambda'(F)|, \qquad
  (\Lambda, \Lambda') \mapsto \Big| n \Lambda(F f_{n + 1}) - \Lambda(F) \Lambda(f_2) - \sum_{a = 2}^n \Lambda(F f_a) \Big|
\]
are continuous, and \zcref{l:approx_gg} shows that their averages at $(\LL_i, \LL_i^{(i)})$ over $i \in V$ tend to zero. Since there are countably many such functions, \eqref{e:limitzero} implies that almost surely all of them vanish at $(\Lambda_\infty, \Lambda_\infty^{\mathrm c})$.

By the Weierstrass approximation theorem, $\Lambda_\infty(F) = \Lambda_\infty^{\mathrm c}(F)$ for all $n$ and all continuous $F$, and $\Lambda_\infty$ satisfies \eqref{e:gg} for all continuous $F$ and $f$. Since the arrays are symmetric with all diagonal entries equal to $1$, the first identity implies $\Lambda_\infty = \Lambda_\infty^{\mathrm c}$. A monotone class argument extends \eqref{e:gg} to all bounded measurable $F$ and $f$. We conclude from \zcref{t:classification} that $\Lambda_\infty = \Lambda_\infty^{\mathrm c} = \RPC(\zeta)$ almost surely, where $\zeta$ is the law of $R^{12}$ under $\Lambda_\infty$, which is a random element of $\M$ since it depends continuously on $\Lambda_\infty$.
\end{proof}

\section{The free energy and identification of the cascade}\label{s:free}

In this section, we carry out the cavity argument described in \zcref{s:strategy} and prove \zcref{t:matrix}.

Throughout this section, except in the last step of the proof of \zcref{t:matrix}, we fix $t, \gamma > 0$ and write $P = P(t, \gamma)$. We write $r_i(K')$, $b_i(K')$, $b(K')$, $\delta(K')$, $\LL_i(K')$, and $\LL_i^{(i)}(K')$ for the quantities of \zcref{s:matrix} computed for a variance profile $K'$ on another vertex set, such as the profiles $K_m$ of \zcref{s:deletion}, with averages normalized by the size of the vertex set of $K'$. We also write $\Phi(t K') = \E \log Z_{K'}$ for the function $\Phi$ of \zcref{s:concavity} on this vertex set, evaluated at the bond variances $s_{\{i, j\}} = t K'_{ij}$. For the empty vertex set, we set $\Phi = 0$, since the empty system has partition function $1$.

\subsection{Removing one vertex}\label{s:onestep}

Let $K$ be a variance profile on $V$. When we remove a vertex $i \in V$, we increase the bond variances between its neighbors to make up for the bonds that are lost. We define a variance profile $K^{[i]}$ on $V \setminus \{i\}$ by
\begin{equation}\label{e:reconnect}
  K^{[i]}_{jk} = K_{jk} + K_{ij} K_{ik}, \qquad j \ne k.
\end{equation}
Its row sum at $j$ is $r_j - K_{ij} + K_{ij} (r_i - K_{ij})$. If the row sums of $K$ are at most $1$, then so are the row sums of $K^{[i]}$.

For the law $\Lambda$ of a Gram--de Finetti array with bounded diagonal entries, we set
\[
  \A(\Lambda) = \I(\Lambda) - \frac{t}{4} \Lambda\bigl( (R^{11})^2 - (R^{12})^2 \bigr).
\]
\zcref[S]{l:cavity_func} implies that $\A$ is bounded and continuous on the laws of Gram--de Finetti arrays with entries in $[-1, 1]$, with $\A \ge \log 2 - t / 4$. Since $\RPC(\zeta)$ has diagonal entries equal to $1$ and $R^{12}$ has law $\zeta$ under $\RPC(\zeta)$, the definition \eqref{e:parisi} gives
\begin{equation}\label{e:Arpc}
  \A(\RPC(\zeta)) = \PP_{t, \gamma}(\zeta) \qquad \text{for all } \zeta \in \M.
\end{equation}

\begin{lemma}\label{l:onestep}
Let $K$ be a variance profile on $V$. For all $i \in V$,
\begin{equation}\label{e:onestep}
  \Phi(t K) - \Phi(t K^{[i]}) \ge \A(\LL_i^{(i)}).
\end{equation}
\end{lemma}

\begin{proof}
Let $K^{(i)}$ be the restriction of $K$ to $V \setminus \{i\}$. We have $\Phi(t K) - \Phi(t K^{(i)}) = \I(\LL_i^{(i)})$ by \eqref{e:Ii_eval}. Next, we pass from $K^{(i)}$ to $K^{[i]}$, which increases the variance of the bond $\{j, k\}$ by $t K_{ij} K_{ik}$. The function $\Phi$ is concave by \zcref{l:concavity} and lies below its tangent plane at $t K^{(i)}$. Using \eqref{e:derivs}, we find
\[
  \Phi(t K^{[i]}) - \Phi(t K^{(i)})
  \le \frac{t}{4} \sum_{j \ne k} K_{ij} K_{ik} \Bigl( 1 - \E\Bigl[ \bigl( \br{\sigma_j \sigma_k}^{(i)} \bigr)^2 \Bigr] \Bigr)
  = \frac{t}{4} \Bigl( r_i^2 - \E\Br{(R_i^{12})^2}^{(i)} \Bigr),
\]
where the first sum is over ordered pairs of distinct vertices in $V \setminus \{i\}$. In the last equality, we expanded $r_i^2$ and $(R_i^{12})^2$ as double sums and used the fact that the terms with $j = k$ cancel. Recalling that $R_i^{11} = r_i$ and subtracting this bound from the previous identity, we obtain \eqref{e:onestep}.
\end{proof}

\subsection{Removing the vertices one at a time}\label{s:deletion}

In this subsection, we consider variance profiles $K$ on $V$ such that $r_i \le 1$ for all $i \in V$. We choose a uniformly random ordering of $V$, independently of the disorder, and for $0 \le m \le N$, we let $V_m$ be the set of its first $m$ vertices. We use $\E$ also for the expectation over the ordering. Set $K_N = K$. For $1 \le m \le N$, we define $K_{m - 1} = K_m^{[i]}$, where $i$ is the vertex of $V_m \setminus V_{m - 1}$. Then $K_m$ is a variance profile on $V_m$ whose row sums are at most $1$.

For a variance profile $K'$ on $m \ge 1$ vertices, let $\overline{\A}(K')$ be the average of $\A(\LL_i^{(i)}(K'))$ over its vertices $i$. The profile $K_m$ is determined by the last $N - m$ vertices of the ordering, and given these, the vertex of $V_m \setminus V_{m - 1}$ is uniformly distributed on $V_m$. Applying \zcref{l:onestep} to $K_m$ and summing over $m$, we find
\begin{equation}\label{e:telescope}
  p_K(t, \gamma) = \frac{1}{N} \sum_{m = 1}^N \E\bigl[ \Phi(t K_m) - \Phi(t K_{m - 1}) \bigr]
  \ge \frac{1}{N} \sum_{m = 1}^N \E \, \overline{\A}(K_m).
\end{equation}

The next lemma shows that when $m$ is comparable to $N$, the profiles $K_m$ satisfy the hypotheses of \zcref{t:matrix} on average over the ordering if $K$ does.

\begin{lemma}\label{l:reduced}
Suppose that $r_i \le 1$ for all $i \in V$. Then for all $1 \le m \le N$,
\begin{equation}\label{e:reduced}
  \E b(K_m) \le \Bigl( \frac{N}{m} \Bigr)^2 b(K), \qquad
  \E \delta(K_m) \le \frac{N}{m} \, \delta(K)^{1/2} + \Bigl( \frac{N}{m} \Bigr)^3 b(K).
\end{equation}
\end{lemma}

\begin{proof}
We first consider the removal of one uniformly random vertex $i$ from $V$. Expanding the squares, we have
\[
  \sum_{j \ne k} \bigl( K^{[i]}_{jk} \bigr)^2
  = \sum_{j \ne k} \bigl( K_{jk} + K_{ij} K_{ik} \bigr)^2
  \le \sum_{j, k \in V} K_{jk}^2 - 2 b_i + 2 (K^3)_{ii} + b_i^2,
\]
where the first two sums are over ordered pairs of distinct vertices in $V \setminus \{i\}$. We now average over $i$. The first term on the right side is $N b(K)$, and the average of $b_i$ is $b(K)$. Since the row sums of $K$ are at most $1$, we have $b_i \le 1$ and $\norm{K}_\op \le 1$, which implies that
\[
  \frac{1}{N} \sum_{i \in V} b_i^2 \le b(K), \qquad
  \frac{1}{N} \Tr(K^3) \le \frac{1}{N} \Tr(K^2) = b(K).
\]
Therefore, the expectation of the left side is at most $(N + 1) \, b(K)$.

Given $K_m$, the vertex of $V_m \setminus V_{m - 1}$ is uniformly distributed on $V_m$. We can therefore apply the previous bound to $K_m$ and find that $(m - 1) \, \E b(K_{m - 1}) \le (m + 1) \, \E b(K_m)$ for all $2 \le m \le N$. Iterating this inequality yields
\[
  \E b(K_m) \le \frac{N (N + 1)}{m (m + 1)} \, b(K) \le \Bigl( \frac{N}{m} \Bigr)^2 b(K).
\]

To bound $\delta(K_m)$, let $\ell_m$ be the sum of $1 - r_j(K_m)$ over $j \in V_m$, and let $i$ be the vertex of $V_m \setminus V_{m - 1}$. Using the formula for the row sums after \eqref{e:reconnect}, we have
\[
  \ell_{m - 1} = \ell_m - \bigl( 1 - r_i(K_m) \bigr)^2 + b_i(K_m) \le \ell_m + b_i(K_m).
\]
Taking expectations, we find $\E \ell_{m - 1} \le \E \ell_m + \E b(K_m)$. We also have $\delta(K_m) \le \ell_m / m$, since the row sums of $K_m$ are in $[0, 1]$. It follows that
\[
  \E \delta(K_m) \le \frac{1}{m} \Bigl( \ell_N + \sum_{m' = m + 1}^N \E b(K_{m'}) \Bigr)
  \le \frac{N}{m} \, \delta(K)^{1/2} + \Bigl( \frac{N}{m} \Bigr)^3 b(K),
\]
where we used the Cauchy--Schwarz inequality to bound $\ell_N$.
\end{proof}

\begin{lemma}\label{l:liminf}
Suppose that \eqref{e:K} holds with $C_0 = 1$.
\begin{enumerate}
\item[(a)] We have $\liminf_{N \to \infty} \overline{\A}(K) \ge P$. If $\lim_{N \to \infty} \overline{\A}(K) = P$, then for a uniformly random vertex $i$ of $V$, the pair $(\LL_i, \LL_i^{(i)})$ converges in distribution to $(\RPC(\mu_{t, \gamma}), \RPC(\mu_{t, \gamma}))$.
\item[(b)] We have
\begin{equation}\label{e:uniform_lower}
  \lim_{N \to \infty} \frac{1}{N} \sum_{m = 1}^N \E \bigl( P - \overline{\A}(K_m) \bigr)_+ = 0.
\end{equation}
\end{enumerate}
\end{lemma}

\begin{proof}
For (a), let $i$ be a uniformly random vertex of $V$, so that $\overline{\A}(K) = \E \A(\LL_i^{(i)})$, where $\E$ is the expectation over $i$. By \zcref{p:class}, every subsequence has a further subsequence along which $(\LL_i, \LL_i^{(i)})$ converges in distribution to $(\RPC(\zeta), \RPC(\zeta))$ for a random $\zeta \in \M$. Since $\A$ is bounded and continuous, \eqref{e:Arpc} implies that
\[
  \overline{\A}(K) \to \E \A(\RPC(\zeta)) = \E \PP_{t, \gamma}(\zeta) \ge P
\]
along this subsequence, which proves the first claim. If $\overline{\A}(K) \to P$, then the nonnegative random variable $\PP_{t, \gamma}(\zeta) - P$ has mean zero. Since $\mu_{t, \gamma}$ is the unique minimizer of $\PP_{t, \gamma}$, we have $\zeta = \mu_{t, \gamma}$ almost surely. The limit is then the same along all of these subsequences, which proves the second claim.

For (b), fix $\vartheta \in (0, 1)$ and $\eps > 0$. By (a), there exists $\delta_0 > 0$ such that $\overline{\A}(K') \ge P - \eps$ for every variance profile $K'$ on at least $\delta_0^{-1}$ vertices with row sums at most $1$ and $b(K') + \delta(K') \le \delta_0$, since otherwise (a) would fail along a sequence of such profiles with $\delta_0 \to 0$. We apply this to $K_m$. Since $\overline{\A}(K_m) \ge \log 2 - t / 4$, Markov's inequality implies that for all large $N$,
\[
  \max_{\vartheta N \le m \le N} \E \bigl( P - \overline{\A}(K_m) \bigr)_+
  \le \eps + \frac{1}{\delta_0} \Bigl( |P - \log 2| + \frac{t}{4} \Bigr) \max_{\vartheta N \le m \le N} \E \bigl[ b(K_m) + \delta(K_m) \bigr].
\]
The last maximum tends to zero by \eqref{e:K} and \eqref{e:reduced}. For $m < \vartheta N$, we have $\E (P - \overline{\A}(K_m))_+ \le |P - \log 2| + t / 4$. Averaging over $m$, and letting $N \to \infty$ and then $\eps, \vartheta \to 0$, we obtain \eqref{e:uniform_lower}.
\end{proof}

\subsection{Proof of \texorpdfstring{\zcref{t:matrix}}{the theorem for variance profiles}}\label{s:identify}

\begin{proof}
Suppose that \eqref{e:K} holds, and assume first that $\gamma > 0$ and that $r_i \le 1$ for all $i \in V$. In this case, we will prove \eqref{e:pressuregoal} and construct a profile $\widetilde K$ close to $K$ for which we can identify the limiting law of $R_i^{12}$. We then remove the assumption on the row sums, prove \eqref{e:arraygoal} by comparing $K$ with $\widetilde K$, and compute the limits of $M_1$ and $M_2$. The case $\gamma = 0$ is treated at the end.

We begin by showing that $\overline{\A}(K_m)$ is close to $P$ on average over $m$. Using the identity $|x| = x + 2 (-x)_+$ with $x = \overline{\A}(K_m) - P$ and \eqref{e:telescope}, we find
\[
  \frac{1}{N} \sum_{m = 1}^N \E |\overline{\A}(K_m) - P|
  \le p_K(t, \gamma) - P + \frac{2}{N} \sum_{m = 1}^N \E \bigl( P - \overline{\A}(K_m) \bigr)_+.
\]
The last term tends to zero by \eqref{e:uniform_lower}, and we have $p_K(t, \gamma) - P \le t / (4 N)$ by \eqref{e:upper} and the bound $\bar r \le 1$. We conclude that
\begin{equation}\label{e:average}
  \lim_{N \to \infty} p_K(t, \gamma) = P, \qquad
  \lim_{N \to \infty} \frac{1}{N} \sum_{m = 1}^N \E |\overline{\A}(K_m) - P| = 0.
\end{equation}

We next show that $\overline{\A}(K_m)$ is close to $P$ for some $m = (1 - o(1)) N$ and some ordering of $V$. By \eqref{e:average} and \eqref{e:reduced}, there exists a sequence $\alpha_N > 0$ with $\alpha_N \to 0$ such that
\[
  \frac{1}{N} \sum_{N / 2 \le m \le N} \E\bigl[ |\overline{\A}(K_m) - P| + b(K_m) + \delta(K_m) \bigr] \le \alpha_N^2.
\]
There are at least $\alpha_N N$ integers $m$ with $(1 - \alpha_N) N \le m \le N$, and for one of them, the expectation on the left side is at most $\alpha_N$ (if $N$ is large enough that $\alpha_N \le 1/2$). Therefore, there exist $m \ge (1 - \alpha_N) N$ and an ordering of $V$ such that $|\overline{\A}(K_m) - P| + b(K_m) + \delta(K_m) \le \alpha_N$. From now on, we fix such a choice for each $N$, so that $V_m$ and $K_m$ are deterministic. Then $K_m$ satisfies \eqref{e:K} with $C_0 = 1$, and $\overline{\A}(K_m) \to P$.

We now return to $K$. Let $\widetilde K$ be the extension of $K_m$ by zeros to $V$. The removal of a vertex $i$ from a profile with row sums at most $1$ changes its entries by at most $2 r_i + r_i^2 \le 3$ in total, and we have
\[
  \sum_{j, k \in V} |K_{jk} - \widetilde K_{jk}| \le 3 (N - m) = o(N).
\]
The vertices of $V \setminus V_m$ are isolated in $\widetilde K$, which implies that $\widetilde\LL_i = \LL_i(K_m)$ for all $i \in V_m$. We also have
\[
  b(\widetilde K) \le b(K_m) \to 0, \qquad \delta(\widetilde K) \le \delta(K_m) + \frac{N - m}{N} \to 0.
\]
Let $\mu = \mu_{t, \gamma}$, let $f$ be a continuous function on $[-C_0, C_0]$, and recall that $f_2 = f(R^{12})$. Since $m / N \to 1$, applying \zcref{l:liminf}(a) to $K_m$ gives
\begin{equation}\label{e:tildelimit}
  \widetilde\LL_i(f_2) \simeq \int f \, \dd\mu,
\end{equation}
where $\simeq$ is defined in \zcref{s:identities}.

We next remove the assumption that $r_i \le 1$. For a general profile $K$ satisfying \eqref{e:K}, we define
\[
  \widehat K_{ij} = \frac{K_{ij}}{\max(1, r_i, r_j)}.
\]
The row sums of $\widehat K$ are at most $1$, and we have $b(\widehat K) \le b(K)$ and
\[
  \sum_{i, j \in V} |K_{ij} - \widehat K_{ij}| \le 2 \sum_{i \in V} r_i (r_i - 1)_+ \le 2 C_0 N \delta(K)^{1/2} = o(N).
\]
This implies that $\delta(\widehat K) \to 0$, since the row sums of $K$ and $\widehat K$ are bounded, and that ${p_K(t, \gamma) - p_{\widehat K}(t, \gamma) \to 0}$, by \eqref{e:derivs}. We can now apply the argument above to $\widehat K$. This proves \eqref{e:pressuregoal} for $\gamma > 0$, and it provides a profile $\widetilde K$ on $V$ that satisfies \eqref{e:K} with $C_0 = 1$, \eqref{e:tildelimit}, and
\[
  \sum_{i, j \in V} |K_{ij} - \widetilde K_{ij}| = o(N).
\]

Recall that $\Delta_{ij} = \sqrt{t \widetilde K_{ij}} - \sqrt{t K_{ij}}$ in \zcref{s:factor}. Since $(\sqrt{x} - \sqrt{y})^2 \le |x - y|$ for $x, y \ge 0$, the previous bound implies that $\norm{\Delta}_2^2 = o(N)$, and hence \eqref{e:twoprofiles} holds. Combining \eqref{e:stabletwo} and \eqref{e:tildelimit}, we have
\[
  \LL_i(f_2) \simeq \widetilde\LL_i(f_2) \simeq \int f \, \dd\mu.
\]

Now let $i$ be a uniformly random vertex of $V$, and consider a subsequence along which $(\LL_i, \LL_i^{(i)})$ converges in distribution to $(\RPC(\zeta), \RPC(\zeta))$, with $\zeta$ as in \zcref{p:class}. The previous display implies that $\int f \, \dd\zeta = \int f \, \dd\mu$ almost surely for every continuous $f$, and therefore $\zeta = \mu$ almost surely. Every subsequence has a further subsequence of this kind, and it follows that $(\LL_i, \LL_i^{(i)})$ converges in distribution to the deterministic pair $(\RPC(\mu), \RPC(\mu))$. For $n$ and $F$ as in \eqref{e:arraygoal}, the map $\Lambda \mapsto |\Lambda(F) - \RPC(\mu)(F)|$ is bounded and continuous, and \eqref{e:arraygoal} follows. Taking $F = (R^{12})^2$ and recalling \eqref{e:Ms}, we also have $M_2 \to m_2(\mu)$.

It remains to show that $M_1 \to m_2(\mu)$. We first consider the profile $K_{ij} = N^{-1} \one_{\{i \ne j\}}$ of the SK model. Every local overlap $R_i^{12}$ is then within $N^{-1}$ of the global overlap, and \eqref{e:Ms} gives $M_1 - M_2 = O(N^{-1})$. Since $M_2 \to m_2(\mu)$, this proves the claim for this profile.

It now suffices to show that the limit of $M_1$ exists and is the same for all sequences of profiles satisfying \eqref{e:K}. By \eqref{e:derivs} and \eqref{e:Ms}, we have
\[
  \partial_t \, p_K(t, \gamma) = \frac{1}{4 N} \sum_{i, j \in V} K_{ij} (1 - Q_{ij}) = \frac{\bar r - M_1}{4}.
\]
The function $p_K(\cdot, \gamma)$ is concave by \zcref{l:concavity}. It is also convex as a function of $\sqrt{t}$, since $Z_K$ is a sum of exponentials of affine functions of $\sqrt{t}$. These properties pass to the limit $P(\cdot, \gamma)$ in \eqref{e:pressuregoal}. The first implies that the right derivative of $P(\cdot, \gamma)$ is at most its left derivative at each $t > 0$, and the second implies the reverse inequality. It follows that $P(\cdot, \gamma)$ is differentiable on $(0, \infty)$. Since the functions $p_K(\cdot, \gamma)$ are concave and converge to $P(\cdot, \gamma)$, their derivatives then converge to $\partial_t P(\cdot, \gamma)$. Recalling that $\bar r \to 1$, we see that $M_1$ converges to $1 - 4 \, \partial_t P(t, \gamma)$ for all such sequences, which proves \eqref{e:momentgoal} and completes the proof when $\gamma > 0$.

It remains to prove \eqref{e:pressuregoal} at zero field variance. Fix $\gamma > 0$ and let $H \sim \mathcal N(0, \gamma)$. The derivative of $\log Z_K$ in each field $H_i$ is the Gibbs mean $\br{\sigma_i} \in [-1, 1]$, and integrating from $0$ to $(H_i)_{i \in V}$ and averaging gives $|p_K(t, \gamma) - p_K(t, 0)| \le \E |H|$.

For the Parisi functional, note that adding an independent copy of $H$ to the variables $Z_a$ in \eqref{e:I_limit_rep} for zero field variance gives the corresponding variables for field variance $\gamma$. This changes the logarithm in \eqref{e:I_limit_rep} by at most $|H|$, and \eqref{e:parisi} yields $|\PP_{t, \gamma}(\zeta) - \PP_{t, 0}(\zeta)| \le \E |H|$ for all $\zeta \in \M$. The same bound therefore holds for $|P(t, \gamma) - P(t, 0)|$. Combining these bounds with \eqref{e:pressuregoal} for $\gamma > 0$, we find that $\limsup_{N \to \infty} |p_K(t, 0) - P(t, 0)| \le 2 \E |H| \le 2 \sqrt{\gamma}$. Letting $\gamma \to 0$ completes the proof.
\end{proof}

\section{Spatial variation and the main results}\label{s:torus}

In this section, we return to the Edwards--Anderson model \eqref{e:ea} and prove the results stated in \zcref{s:intro}.

Throughout this section, we fix $t, \gamma > 0$, and on the vertex set $V = \T_L^d$ with $L \ge 3$ we take the variance profile $K_{xy} = (2d)^{-1} \one_{\{x \sim y\}}$. Then $N = L^d$, the Hamiltonian \eqref{e:matrix} is the Hamiltonian \eqref{e:ea}, and the local overlap $R_x^{ab}$ of \eqref{e:local_R} is the neighborhood overlap of \eqref{e:windows}. We write $Q_{xy}$, $M_1$, $M_2$, and $D_{xy}$ for the quantities of \eqref{e:Ms} and \eqref{e:transdef} for this profile. We have $r_x = 1$ and $b(K) = 1 / (2d)$, so \eqref{e:K} holds with $C_0 = 1$, and \zcref{t:matrix} applies along every sequence $L = L(d) \ge 3$ as $d \to \infty$. A quantity depending on $d$ and $L$ that has the same limit along every such sequence converges to this limit uniformly over $L \ge 3$. For instance, \eqref{e:momentgoal} implies that
\begin{equation}\label{e:unif_moments}
  \lim_{d \to \infty} \sup_{L \ge 3} |M_1 - M_2| = 0.
\end{equation}
We write $o(1)$ for a quantity whose absolute value is bounded by a nonnegative sequence $(a_d)_{d \ge 1}$ depending only on $t$ and $\gamma$ (in particular, independent of $L \ge 3$, the sites, the windows, and the replica indices) such that $\lim_{d \to \infty} a_d = 0$.

We will use that the joint law of the disorder and the replicas is invariant under permutations of the replica indices and under the automorphisms of $\T_L^d$ (translations, permutations of the coordinates, and reflections $x_i \mapsto -x_i$), which preserve $K$ and the law of the disorder. The automorphisms act transitively on the ordered pairs of neighbors. Let $e_1 = (1, 0, \dots, 0)$.

\begin{lemma}\label{l:nbhd}
As $d \to \infty$, we have $R_x \wconv \Ra$ uniformly over $L \ge 3$ and $x \in \T_L^d$, where $\Ra$ has law $\RPC(\mu)$.
\end{lemma}

\begin{proof}
Let $L = L(d) \ge 3$. By the invariance under translations, the law $\LL_x$ of $R_x$ is the same at all sites $x$. Using \zcref{t:matrix}, we find that $\LL_0(F) \to \RPC(\mu)(F)$ along this sequence for every continuous function $F$ of a finite block of an array with entries in $[-1, 1]$, and the convergence is uniform over $L \ge 3$ by the observation before \eqref{e:unif_moments}.
\end{proof}

\subsection{Replacing a site by its neighborhood}\label{s:spatial}

We begin by showing that $u_x^{ab}$ can be replaced by $R_x^{ab}$ in expectations involving two sites.

\begin{lemma}\label{l:mixed}
For all $d \ge 1$ and $L \ge 3$, the quantity $D_{xy}$ in \eqref{e:transdef} takes the same value at all pairs of neighbors $x \sim y$, and
\begin{equation}\label{e:edgedefect}
  D_{0 e_1} = 2 (M_1 - M_2) + \frac{1 - M_1}{d}.
\end{equation}
In particular, $\lim_{d \to \infty} \sup_{L \ge 3} D_{0 e_1} = 0$. Further, for all distinct sites $x, z \in \T_L^d$ and all $a, b, a', b' \in \N$, we have
\begin{equation}\label{e:mixed}
  \E\br{(u_x^{ab} - R_x^{ab}) u_z^{a'b'}} = o(1), \qquad
  \E\br{(u_x^{ab} - R_x^{ab}) R_z^{a'b'}} = o(1).
\end{equation}
\end{lemma}

\begin{proof}
The automorphisms of $\T_L^d$ preserve $K$ and $Q$, which implies that $Q_{xy}$, $(K Q)_{xy}$, and $D_{xy}$ each take the same value at all pairs of neighbors $x \sim y$, and that $(K Q)_{xx}$ is the same for all $x$. By \eqref{e:Ms}, we have $(K Q)_{xx} = M_1$, and hence also $Q_{xy} = M_1$ for all $x \sim y$.

Let $x \sim y$. We extend the sum in \eqref{e:transdef} to all $j \in V$. Because $K_{xx} = K_{yy} = 0$ and $Q_{xx} = Q_{yy} = 1$, the two added terms $j = x$ and $j = y$ contribute $-2 K_{xy} (1 - Q_{xy})$, and we obtain
\[
  D_{xy} = (K Q)_{xx} + (K Q)_{yy} - (K Q)_{xy} - (K Q)_{yx} + 2 K_{xy} (1 - Q_{xy})
  = 2 M_1 - 2 (K Q)_{xy} + \frac{1 - M_1}{d}.
\]
Since $(K Q)_{xy}$ takes the same value at all neighbors $y$ of $x$, and $K_{xy} = (2d)^{-1}$ for these $y$, this value is
\[
  \sum_{y} (K Q)_{xy} K_{yx} = (K Q K)_{xx} = \frac{1}{N} \Tr(K^2 Q) = M_2,
\]
where we used the invariance under translations in the second equality. This proves \eqref{e:edgedefect}. Since $0 \le M_1 \le 1$, the second assertion follows from \eqref{e:edgedefect} and \eqref{e:unif_moments}.

For \eqref{e:mixed}, the exchangeability of the replicas allows us to assume that $a, b, a', b' \in \{1, 2, 3, 4\}$. Let $y \ne z$ be a neighbor of $x$ and $\pi$ the transposition of $x$ and $y$. The function $U = u_x^{ab} u_z^{a'b'}$ of the replicas $\sigma^1, \dots, \sigma^4$ satisfies $U^\pi = u_y^{ab} u_z^{a'b'}$, since $\pi$ fixes $z$, and $\norm{U}_\infty = 1$. By \eqref{e:edgecontrol} with $n = 4$, we have
\[
  \big| \E\br{u_x^{ab} u_z^{a'b'}} - \E\br{u_y^{ab} u_z^{a'b'}} \big| \le 4 \sqrt{3 t D_{0 e_1}}.
\]

Averaging the last bound over the $2d$ neighbors $y$ of $x$, we find
\[
  \big| \E\br{(u_x^{ab} - R_x^{ab}) u_z^{a'b'}} \big| \le 4 \sqrt{3 t D_{0 e_1}} + \frac{1}{d},
\]
where the term $1 / d$ bounds the contribution of the neighbor $y = z$ if $z \sim x$.

Next, we apply the last bound with a neighbor $y' \ne x$ of $z$ in place of $z$ and average over $y'$. If $x \sim z$, the neighbor $y' = x$ contributes at most $1 / d$, since $|u_x^{ab} - R_x^{ab}| \le 2$. We obtain
\[
  \big| \E\br{(u_x^{ab} - R_x^{ab}) R_z^{a'b'}} \big| \le 4 \sqrt{3 t D_{0 e_1}} + \frac{2}{d}.
\]
Both bounds are $o(1)$, since $D_{0 e_1} \to 0$ uniformly over $L \ge 3$.
\end{proof}

Next, we compare the neighborhood overlaps at nearby sites. For $d \ge 1$, set
\[
  \eps_d = \sup_{L \ge 3} \E\Br{(R_0^{12} - R_{e_1}^{12})^2}.
\]

\begin{lemma}\label{l:twosite}
For all distinct sites $x, z \in \T_L^d$ and all $a, b, a', b' \in \N$, we have
\begin{equation}\label{e:twosite_R}
  \E\br{u_x^{ab} u_z^{a'b'}} - \E\br{R_x^{ab} R_z^{a'b'}} = o(1).
\end{equation}
Further, $\lim_{d \to \infty} \eps_d = 0$, and for all sites $x, z \in \T_L^d$ and all $a, b \in \N$,
\begin{equation}\label{e:path}
  \E\Br{(R_x^{ab} - R_z^{ab})^2} \le |x - z|_2^4 \, \eps_d.
\end{equation}
\end{lemma}

\begin{proof}
The left side of \eqref{e:twosite_R} is equal to $\E\br{(u_x^{ab} - R_x^{ab}) u_z^{a'b'}} + \E\br{(u_z^{a'b'} - R_z^{a'b'}) R_x^{ab}}$, and both terms are $o(1)$ by \eqref{e:mixed}.

Next, note that $\E\br{(R_x^{12})^2} = M_2$ for all $x$, by \eqref{e:Ms} and the invariance under translations. By \eqref{e:twosite_R}, we have
\[
  \E\Br{(R_0^{12} - R_{e_1}^{12})^2}
  = 2 M_2 - 2 \E\br{R_0^{12} R_{e_1}^{12}}
  = 2 M_2 - 2 \E\br{u_0^{12} u_{e_1}^{12}} + o(1)
  = 2 (M_2 - M_1) + o(1),
\]
where we used \eqref{e:Ms} and edge transitivity to identify $\E\br{u_0^{12} u_{e_1}^{12}} = Q_{0 e_1} = M_1$ in the last step. Then \eqref{e:unif_moments} implies that $\eps_d \to 0$.

The left side of \eqref{e:path} vanishes if $a = b$. If $a \ne b$ and $y \sim y'$, then $\E\br{(R_y^{ab} - R_{y'}^{ab})^2} \le \eps_d$ by the invariance under automorphisms and the exchangeability of the replicas. Let $w = (w_1, \dots, w_d) \in \Z^d$ be a shortest integer representative of $z - x$. Because each $w_i$ is an integer, we have $|w_i| \le w_i^2$, so $x$ and $z$ are joined by a path of $\sum_{i = 1}^d |w_i| \le \sum_{i = 1}^d w_i^2 = |x - z|_2^2$ nearest-neighbor steps. Applying the $L^2$ triangle inequality along this path and squaring yields \eqref{e:path}.
\end{proof}

\begin{lemma}\label{l:window}
For all nonempty windows $A \subset \T_L^d$, all sites $x \in \T_L^d$, all $a, b \in \N$, and all $\rho > 0$ such that $\max_{y \in A} |x - y|_2 \le \rho$, we have
\begin{equation}\label{e:window_site}
  \E\Br{(W_A^{ab} - R_x^{ab})^2} \le \frac{8}{|A|} + o(1) + 2 \rho^4 \eps_d.
\end{equation}
\end{lemma}

\begin{proof}
We may assume that $(a, b) = (1, 2)$, by the exchangeability of the replicas and since the left side vanishes if $a = b$. Let $\bar R_A = |A|^{-1} \sum_{y \in A} R_y$. Expanding the square, we have
\[
  \E\Br{(W_A^{12} - \bar R_A^{12})^2}
  = \frac{1}{|A|^2} \sum_{y, z \in A} \E\Br{(u_y^{12} - R_y^{12}) (u_z^{12} - R_z^{12})}
  \le \frac{4}{|A|} + o(1),
\]
since the $|A|$ terms with $y = z$ are bounded by $4$, and the terms with $y \ne z$ are $o(1)$ by \eqref{e:mixed}. Using the convexity of the square together with this bound and \eqref{e:path}, we obtain
\[
  \E\Br{(W_A^{12} - R_x^{12})^2}
  \le 2 \E\Br{(W_A^{12} - \bar R_A^{12})^2} + 2 \E\Br{(\bar R_A^{12} - R_x^{12})^2}
  \le \frac{8}{|A|} + o(1) + 2 \rho^4 \eps_d. \qedhere
\]
\end{proof}

\begin{proof}[Proof of \zcref{t:windows}]
The last assertion of the theorem is \zcref{l:nbhd}. Let $L = L(d) \ge 3$, and let $A_1, \dots, A_k \subset \T_L^d$ be windows satisfying \eqref{e:window_hyp}. Let $\rho$ be the supremum in \eqref{e:window_hyp}, and pick a site $x = x(d)$ of $\bigcup_\ell A_\ell$, so that $|x - y|_2 \le \rho$ for all $y \in \bigcup_\ell A_\ell$. By \eqref{e:window_site}, the differences $W_{A_\ell}^{ab} - R_x^{ab}$ converge to zero in $L^2$ for all $1 \le \ell \le k$ and $a, b \in \N$, since $\min_\ell |A_\ell| \to \infty$ and $\eps_d \to 0$. Since $(R_x, \dots, R_x) \wconv (\Ra, \dots, \Ra)$ by \zcref{l:nbhd}, this proves \eqref{e:joint}.
\end{proof}

\subsection{Passing to periodic limits}\label{s:volumefirst}

We now construct the periodic limits and transfer the results of \zcref{s:spatial} from tori to $\Z^d$. Fix $d \ge 1$. For $L \ge 3$ and $x \in \Z^d$, let $[x]_L$ denote the image of $x$ in $\T_L^d$, and set $[A]_L = \{[x]_L : x \in A\}$ for $A \subset \Z^d$. Since $L \ge 3$, the images of two nearest neighbors in $\Z^d$ are nearest neighbors in $\T_L^d$. The periodic extension of the disorder of $\T_L^d$ consists of the couplings and fields
\[
  g_{xy}^{(L)} = g_{[x]_L [y]_L}, \qquad H_x^{(L)} = H_{[x]_L},
\]
indexed by the nearest-neighbor pairs $\{x, y\}$ and the sites $x$ of $\Z^d$, and the periodic extension $G^{(L)}$ of the Gibbs measure $G$ is the law of the configuration $(\sigma_{[x]_L})_{x \in \Z^d}$ when $\sigma$ has law $G$. Let $\Pprob_L$ denote the joint law of $(g^{(L)}, H^{(L)}, G^{(L)})$, with the product topology on the disorder and the weak topology on the Borel probability measures on $\{-1, 1\}^{\Z^d}$. The periodic limits of \zcref{s:intro} are the weak limits of $\Pprob_L$ along sequences of side lengths tending to infinity.

\begin{lemma}\label{l:periodic}
Fix $d \ge 1$.
\begin{enumerate}
\item[(a)] The laws $\Pprob_L$ for $L \ge 3$ are tight, so that every sequence of side lengths tending to infinity has a subsequence along which $\Pprob_L$ converges weakly.
\item[(b)] Let $(g, H, \Gamma)$ be distributed according to a periodic limit. Then the couplings $g_{xy}$ and the fields $H_x$ are independent with laws $\mathcal{N}(0, 1)$ and $\mathcal{N}(0, \gamma)$, and $\Gamma$ is almost surely a Gibbs measure for $(g, H)$.
\item[(c)] Let $(g, H, \Gamma)$ be distributed according to a periodic limit taken along a sequence $L_j \to \infty$, let $n \ge 1$ be an integer, let $A \subset \Z^d$ be finite, and let $U$ be a function of the spins of $n$ replicas at the sites of $A$. Then $\E[\Gamma^{\otimes n}(U)]$, where $\Gamma^{\otimes n}(U)$ denotes the integral of $U$ with respect to $\Gamma^{\otimes n}$, is the limit as $j \to \infty$ of the joint expectation on $\T_{L_j}^d$ of the same function of the spins at the sites $[x]_{L_j}$ with $x \in A$. Moreover, if $L > 2 \diam(A)$, then the map $x \mapsto [x]_L$ is injective on $A$, and $|[x]_L - [y]_L|_2 = |x - y|_2$ for all $x, y \in A$.
\end{enumerate}
\end{lemma}

\begin{proof}
We begin with parts~(a) and~(c). The coordinates of the periodic disorder have the laws $\mathcal{N}(0, 1)$ and $\mathcal{N}(0, \gamma)$ for all $L$, and the space of Borel probability measures on the compact space $\{-1, 1\}^{\Z^d}$ is compact in the weak topology. Therefore, the laws $\Pprob_L$ are tight, and Prokhorov's theorem gives the second assertion of part~(a). The first assertion of part~(c) follows from the weak convergence of $\Pprob_{L_j}$, since $(G^{(L)})^{\otimes n}(U)$ is the Gibbs average on $\T_L^d$ of the function $U$ of the spins at the sites $[x]_L$ with $x \in A$, and $\Gamma \mapsto \Gamma^{\otimes n}(U)$ is bounded and continuous in the weak topology. The second assertion holds since the coordinates of $x - y$ are smaller than $L / 2$ in absolute value for $x, y \in A$, so that $x - y$ is a shortest integer representative of $[x]_L - [y]_L$.

We turn to part~(b). Every finite set of sites of $\Z^d$ is mapped injectively by $x \mapsto [x]_L$ for all large $L$, and the corresponding couplings and fields of the periodic disorder are then independent with laws $\mathcal{N}(0, 1)$ and $\mathcal{N}(0, \gamma)$. The claim about the law of $(g, H)$ follows by passing to the limit.

It remains to show that $\Gamma$ is almost surely a Gibbs measure for $(g, H)$. Recall from \cite{Georgii} that this means that
\[
  \int U(\sigma) \, \Gamma(\dd\sigma) = \int \br{U}_{A, \sigma} \, \Gamma(\dd\sigma)
\]
for all finite sets $A \subset \Z^d$ and all functions $U$ of the spins at finitely many sites, where $\br{U}_{A, \sigma}$ is the average of $U$ over the spins in $A$ under the Gibbs measure on $A$ with disorder $(g, H)$ and boundary condition $\sigma$. Fix $A$ and $U$. For all large $L$, the identity holds for $G^{(L)}$ and the disorder $(g^{(L)}, H^{(L)})$ by the definition of $G$. Further, both sides are continuous functions of $(g, H, \Gamma)$, since $\br{U}_{A, \sigma}$ depends only on finitely many spins, couplings, and fields and is continuous in the disorder. By the portmanteau theorem, the identity holds almost surely under the periodic limit. By linearity, it suffices to consider the countably many pairs $(A, U)$ such that $U$ is the indicator function of a configuration on a finite set, and the claim follows (compare \cite{AW,NS}).
\end{proof}

\begin{proof}[Proof of \zcref{t:infinite}]
Let $A_1, \dots, A_k \subset \Z^d$ be windows satisfying \eqref{e:window_hyp}, and fix a continuous function $F$ of a finite block of $(W_{A_1}, \dots, W_{A_k})$, which is a function of the spins of finitely many replicas at the sites of $\bigcup_\ell A_\ell$. By \zcref{l:periodic}(c), there exists a side length $L_d > 2 \diam(\bigcup_\ell A_\ell)$ such that the joint expectations of $F(W_{A_1}, \dots, W_{A_k})$ under the periodic limit and of $F(W_{[A_1]_{L_d}}, \dots, W_{[A_k]_{L_d}})$ on $\T_{L_d}^d$ differ by at most $1 / d$. Further, the windows $[A_\ell]_{L_d}$ have sizes $|A_\ell|$, and their union has the same diameter as $\bigcup_\ell A_\ell$. Applying \zcref{t:windows} to these windows, we find that the second expectation converges to $\E[F(\Ra, \dots, \Ra)]$, which proves \eqref{e:joint}. For the last assertion, take the set of neighbors of $x$ as the only window. The convergence is uniform since the site and the periodic limit are arbitrary in each dimension.
\end{proof}

\subsection{The conditional overlap distribution}\label{s:cond_law}

Let $\M([-1, 1])$ denote the compact metric space of Borel probability measures $\nu$ on $[-1, 1]$ with the weak topology, and write $\nu(f) = \int f \, \dd \nu$.

\begin{lemma}\label{l:momrpc}
Let $\Ra$ be an array with law $\RPC(\mu)$, let $f \colon [-1, 1] \to \R$ be continuous, and write $F_{ab} = f(\Ra^{ab})$. Then
\begin{equation}\label{e:momrpc}
  \E[F_{12} F_{13}] = \frac{\mu(f^2) + \mu(f)^2}{2}, \qquad
  \E[F_{12} F_{34}] = \frac{\mu(f^2) + 2 \mu(f)^2}{3}.
\end{equation}
\end{lemma}

\begin{proof}
By \zcref{t:classification}, the array $\Ra$ satisfies the Ghirlanda--Guerra identities \eqref{e:gg}, its law is invariant under permutations of the replica indices, and $\law(\Ra^{12}) = \mu$. Applying \eqref{e:gg} with $n = 2$ and $F = F_{12}$, and with $n = 3$ and $F = F_{23}$, and using the invariance under permutations, we find
\[
  2 \, \E[F_{12} F_{13}] = \mu(f)^2 + \mu(f^2), \qquad
  3 \, \E[F_{12} F_{34}] = \mu(f)^2 + 2 \, \E[F_{12} F_{13}],
\]
which proves \eqref{e:momrpc}.
\end{proof}

\begin{proof}[Proof of \zcref{c:quenched}]
We begin with the joint convergence. Consider the functions $\prod_{j = 1}^r \nu_{\ell_j}(f_j)$ of $(\nu_1, \dots, \nu_k)$ on the compact space $\M([-1, 1])^k$, for all $r \ge 1$, all $\ell_1, \dots, \ell_r \in \{1, \dots, k\}$, and all continuous $f_1, \dots, f_r$. These functions are continuous, and together with the constants they span an algebra that separates points. By the Stone--Weierstrass theorem, this algebra is dense in the continuous functions on $\M([-1, 1])^k$. In particular, \eqref{e:qmu} determines the law of $\Qa_\mu$, and it suffices to show that the expectations of these functions at $(\nu_{A_1}, \dots, \nu_{A_k})$ converge to their expectations at $(\Qa_\mu, \dots, \Qa_\mu)$. Using the conditional independence noted before \zcref{c:quenched}, \zcref{t:windows,t:infinite}, and \eqref{e:qmu}, we have
\[
  \E\Bigl[ \prod_{j = 1}^r \nu_{A_{\ell_j}}(f_j) \Bigr]
  = \E\Bigl\langle \prod_{j = 1}^r f_j\bigl(W_{A_{\ell_j}}^{2j - 1, 2j}\bigr) \Bigr\rangle
  \longrightarrow \E\Bigl[ \prod_{j = 1}^r f_j\bigl(\Ra^{2j - 1, 2j}\bigr) \Bigr]
  = \E\Bigl[ \prod_{j = 1}^r \Qa_\mu(f_j) \Bigr],
\]
which proves the joint convergence.

We next prove the support identity \eqref{e:support}. Let $I \subset [-1, 1]$ be an interval. If $\mu(I) = 0$, then \eqref{e:qmu} with $r = 1$ gives $\E[\Qa_\mu(I)] = 0$, and therefore $\Qa_\mu(I) = 0$ almost surely.

Suppose now that $\mu(I) > 0$, and let $B_j$ be the event that $\Ra^{2\ell - 1, 2\ell} \notin I$ for all $1 \le \ell < j$. For $j \ge 2$, we apply \eqref{e:gg} to $\Ra$ with $n = 2j - 1$, $F = \one_{B_j}$, and $f = \one_I$, after exchanging the replica indices $1$ and $2j - 1$. The sum on the right side of \eqref{e:gg} is nonnegative, and we obtain
\[
  \E[\one_{B_{j + 1}}] = \E[\one_{B_j}] - \E\bigl[\one_{B_j} \one_I(\Ra^{2j - 1, 2j})\bigr] \le \Bigl(1 - \frac{\mu(I)}{2j - 1}\Bigr) \E[\one_{B_j}].
\]
This bound also holds for $j = 1$, since $\E[\one_{B_1}] = 1$ and $\law(\Ra^{12}) = \mu$. Using \eqref{e:qmu} with $f_j = \one_{[-1, 1] \setminus I}$ for $1 \le j \le r$, we conclude that
\[
  \E\bigl[(1 - \Qa_\mu(I))^r\bigr] = \E[\one_{B_{r + 1}}]
  \le \prod_{j = 1}^r \Bigl(1 - \frac{\mu(I)}{2j - 1}\Bigr),
\]
which tends to zero as $r \to \infty$, since the series $\sum_j (2j - 1)^{-1}$ diverges. Since $(1 - \Qa_\mu(I))^r$ decreases to $\one_{\{\Qa_\mu(I) = 0\}}$ as $r \to \infty$, dominated convergence shows that $\Qa_\mu(I) > 0$ almost surely. Applying these two conclusions to the intersections with $[-1, 1]$ of the countably many open intervals with rational endpoints, we obtain \eqref{e:support}.

Finally, to establish the variance decomposition \eqref{e:split}, let $F_{ab}$ be as in \zcref{l:momrpc}, and set $X = f(W_A^{12})$. The replicas are conditionally independent given the Gibbs measure, and therefore $\br{X}^2 = \br{f(W_A^{12}) f(W_A^{34})}$. Using \eqref{e:joint} and \eqref{e:momrpc}, we obtain
\[
  \lim_{d \to \infty} \E\br{X} = \mu(f), \qquad
  \lim_{d \to \infty} \E\bigl[\br{X}^2\bigr] = \E[F_{12} F_{34}] = \frac{\mu(f^2) + 2 \mu(f)^2}{3}, \qquad
  \lim_{d \to \infty} \E\br{X^2} = \mu(f^2).
\]
Since $\Var_\mu(f) = \mu(f^2) - \mu(f)^2$, subtracting these limits gives \eqref{e:split}.
\end{proof}

\begin{proof}[Proof of \zcref{c:bands}]
Each interval $I_j$ is open and has positive $\mu$-measure, so that it meets $\supp \mu$, and \eqref{e:support} implies that $\min_{1 \le j \le n} \Qa_\mu(I_j) > 0$ almost surely. Recall that the law of $\Qa_\mu$ is determined by $\mu = \mu_{t, \gamma}$. Therefore, there exists $c > 0$, depending only on $t$, $\gamma$, $\eps$, and the intervals, such that
\[
  \Pprob\Bigl( \min_{1 \le j \le n} \Qa_\mu(I_j) > c \Bigr) > 1 - \eps.
\]
The set of $\nu \in \M([-1, 1])$ such that $\nu(I_j) > c$ for all $1 \le j \le n$ is open in the weak topology. The convergence of $\nu_A$ to $\Qa_\mu$ in distribution from \zcref{c:quenched} and the portmanteau theorem now imply \eqref{e:bands} for all sufficiently large $d$.
\end{proof}

\subsection{Spin correlations and the de Almeida--Thouless criterion}\label{s:corr_at}

\begin{proof}[Proof of \zcref{t:spins}]
We first consider the tori $\T_L^d$. Let $x, y \in \T_L^d$ be distinct sites with $|x - y|_2 \le \rho$, and $a, b, a', b' \in \N$. Using \eqref{e:twosite_R}, the Cauchy--Schwarz inequality with $|R_x^{ab}| \le 1$, and \eqref{e:path}, we find
\[
  \big| \E\br{u_x^{ab} u_y^{a'b'}} - \E\br{R_x^{ab} R_x^{a'b'}} \big|
  \le o(1) + \big| \E\Br{R_x^{ab} (R_y^{a'b'} - R_x^{a'b'})} \big|
  \le o(1) + \rho^2 \eps_d^{1/2}.
\]
The right side tends to zero by \zcref{l:twosite}, and $\E\br{R_x^{ab} R_x^{a'b'}} \to \E[\Ra^{ab} \Ra^{a'b'}]$ uniformly over $L \ge 3$ and $x$ by \zcref{l:nbhd}. Therefore,
\begin{equation}\label{e:twosite}
  \lim_{d \to \infty} \sup_{L \ge 3} \sup_{x, y} \big| \E\br{u_x^{ab} u_y^{a'b'}} - \E[\Ra^{ab} \Ra^{a'b'}] \big| = 0,
\end{equation}
where the second supremum is over the distinct sites $x, y \in \T_L^d$ with $|x - y|_2 \le \rho$.

Observe that $\br{\sigma_x \sigma_y}^2 = \br{u_x^{12} u_y^{12}}$ and $\E[(\Ra^{12})^2] = m_2$, so that the first limit in \eqref{e:pairs} is a case of \eqref{e:twosite}. For the second limit, recall that a product of Gibbs means is an average over independent replicas. This gives
\[
  c_{xy}^2
  = \br{\sigma_x \sigma_y}^2 - 2 \br{\sigma_x \sigma_y} \br{\sigma_x} \br{\sigma_y} + \br{\sigma_x}^2 \br{\sigma_y}^2
  = \Br{u_x^{12} (u_y^{12} - 2 u_y^{13} + u_y^{34})}.
\]
By \eqref{e:twosite}, the expectation of the right side converges to $\E[\Ra^{12} (\Ra^{12} - 2 \Ra^{13} + \Ra^{34})]$, and by \zcref{l:momrpc} with $f(q) = q$, this limit is equal to
\[
  m_2 - (m_2 + m_1^2) + \frac{m_2 + 2 m_1^2}{3} = \frac{v}{3}.
\]
Since the convergence in \eqref{e:twosite} is uniform over $L \ge 3$ and over the sites $x$ and $y$, this proves \eqref{e:pairs} on the tori. By \zcref{l:periodic}(c), the expectations in \eqref{e:pairs} for a periodic limit are limits of the same expectations on tori, at two distinct sites at the same distance, which completes the proof of \eqref{e:pairs}.

Finally, suppose that $v > 0$, let $p > 0$, and fix an integer $m > p$. For all $d \ge m$, the points $z \in \{0, 1\}^d$ with exactly $m$ coordinates equal to $1$ are $\binom{d}{m}$ distinct nonzero sites of $\Z^d$, and of $\T_L^d$ for all $L \ge 3$, with $|z|_2 = \sqrt{m}$ in either lattice. By \eqref{e:pairs} with $\rho = \sqrt{m}$, there exists $d_0 \ge m$ such that $\E[c_{0z}^2] \ge v / 6$ for all such sites $z$, all $d \ge d_0$, and all $L \ge 3$, and also for the Gibbs measures $\Gamma$ of all periodic limits on $\Z^d$. Keeping only the terms from these sites, we find that the sums in \eqref{e:chi} and \eqref{e:infchi} are at least $(v / 6) \binom{d}{m} \ge (v / 6) (d / m)^m$ for $d \ge d_0$. Since $m > p$, this completes the proof.
\end{proof}

\begin{proof}[Proof of \zcref{c:at}]
Chen's theorem \cite{ChenAT} establishes that $v > 0$ when \eqref{e:at} holds, and that $\mu$ is a point mass otherwise. The optimality conditions for the Parisi functional given there show that the location of this point mass solves \eqref{e:q}, and hence $\mu = \delta_q$. In the first case, the limits in \eqref{e:split} for the identity function $f$, for which $\Var_\mu(f) = v$, are $v / 3$ and $2 v / 3$.

In the second case, we have $\Ra^{12} = q$ almost surely. Since the overlaps are bounded, the convergence of the window overlaps in $L^2$ follows from \eqref{e:joint}. Further, \zcref{l:nbhd} implies that $\E\br{(R_0^{12} - q)^2} = o(1)$. The global overlap $W_{\T_L^d}^{12}$ is the average of $R_x^{12}$ over $x \in \T_L^d$, since each site has $2d$ neighbors. Using the convexity of the square and the invariance of the law of $R_x$ under translations, we obtain
\[
  \E\Br{(W_{\T_L^d}^{12} - q)^2} \le \E\Br{(R_0^{12} - q)^2} = o(1),
\]
which completes the proof.
\end{proof}

\bibliographystyle{amsplain}
\bibliography{refs}
\end{document}